\documentclass[11pt]{amsart}
\usepackage[utf8]{inputenc}
\usepackage{amsmath,amssymb,amsthm,mathtools}
\usepackage{enumerate}
\usepackage[margin=2.6cm]{geometry}
\usepackage[colorlinks=true,linkcolor=blue,citecolor=red]{hyperref}

\newtheorem{theorem}{Theorem}[section]
\newtheorem{lemma}[theorem]{Lemma}
\newtheorem{proposition}[theorem]{Proposition}
\newtheorem{corollary}[theorem]{Corollary}
\theoremstyle{definition}
\newtheorem{definition}[theorem]{Definition}
\theoremstyle{remark}
\newtheorem{remark}[theorem]{Remark}

\numberwithin{equation}{section}

\newcommand{\R}{\mathbb{R}}
\newcommand{\Z}{\mathbb{Z}}
\newcommand{\J}{\mathcal{J}}
\newcommand{\D}{\mathcal{D}}
\newcommand{\G}{\mathcal{G}}
\newcommand{\Q}{\mathcal{Q}}
\newcommand{\E}{\mathcal{E}}
\newcommand{\dd}{\,\mathrm{d}}
\newcommand{\eps}{\varepsilon}
\newcommand{\Nn}{\mathcal{N}^{\mathrm{nod}}}
\newcommand{\Jn}{\mathcal{J}^{\mathrm{nod}}}
\newcommand{\Mn}{M^{\mathrm{nod}}}
\newcommand{\Qn}{Q^{\mathrm{nod}}}

\title[Nodal action ground states for Choquard equations]{On the mass of nodal action ground states\\ for autonomous and nonautonomous Choquard equations}
\author[T. Oitaben Santos]{Teresa Oitaben Santos}
\address[Teresa Oitaben Santos]{Univ.\ Polytechnique Hauts-de-France, INSA Hauts-de-France, CERAMATHS, F-59313 Valenciennes, France \newline\indent and Université Marie et Louis Pasteur, CNRS, LmB (UMR 6623), F-25000 Besançon, France}
\email{teresa.oitaben{\_}santos@umlp.fr}

\date{}

\begin{document}

\begin{abstract}
We study the mass, that is, the squared $L^2$-norm, of nodal action ground states of the Choquard equations $-\Delta u+\lambda u=(I_\alpha*F(x,u))f(x,u)$ in $\R^N$,
autonomous or not, where the frequency $\lambda>0$ is a parameter. Following the approach
introduced by De Coster, Dovetta, Galant and Serra, and developed in an abstract framework
for action ground states and for nodal action ground states of local equations, we relate the set
of masses of nodal action ground states to the Dini derivatives of the nodal action ground state
level. Under a classical monotonicity condition and a superquadratic behaviour of the nonlinearity near zero, which reduce to $p>2$ for pure powers, the nodal level is always continuous. Moreover, nodal action ground states exist for autonomous nonlinearities, not necessarily even, and for nonlinearities which decay at infinity, while radial ones exist under radial symmetry. No Poho\v{z}aev identity is used. As a consequence, we obtain sign-changing normalized solutions for nonhomogeneous and nonautonomous problems, in which the frequency cannot be scaled out. We illustrate the method with two applications: a sharp threshold for small masses, in the mass subcritical range, induced by decaying weights; and an
explicit scaling law for the maximal mass in the case of competing powers.
\end{abstract}

\maketitle
\tableofcontents

%=====================================================================
\section{Introduction and main results}\label{sec:intro}
%=====================================================================

Choquard-type equations arise, among other contexts, in the description of
the polaron and in models of self-gravitating matter; see \cite{MVS2}. In the
model case
\[
-\Delta u+\lambda u=(I_\alpha*|u|^p)|u|^{p-2}u\qquad\text{in }\R^N,
\]
where $I_\alpha$ is the Riesz potential of order $\alpha\in(0,N)$, solutions
are the profiles of standing waves $e^{i\lambda t}u(x)$ of a nonlocal
Schr\"odinger equation whose flow preserves the \emph{mass} $\|u\|_{L^2}^2$. It is therefore
natural to prescribe the mass, and to ask which masses are attained by a given
class of solutions.

In this paper, we address this question for sign-changing solutions of the
nonlocal equations
\begin{equation}\label{eq:EL}
-\Delta u+\lambda u=(I_\alpha*F(x,u))f(x,u)\qquad\text{in }\R^N,
\end{equation}
and, as a particular case of central importance,
\begin{equation}\label{eq:ELaut}
-\Delta u+\lambda u=(I_\alpha*F(u))f(u)\qquad\text{in }\R^N,
\end{equation}
where $N\ge1$, $f:\R^N\times\R\to\R$ is a superlinear nonlinearity,
$F(x,s)=\int_0^sf(x,t)\dd t$, and $\lambda>0$ is a parameter. More precisely,
we look for sign-changing solutions of \eqref{eq:EL} with
$\|u\|_{L^2}^2=\mu$ for a given $\mu>0$, the frequency $\lambda$ being then an
unknown of the problem, and we focus on those which are \emph{nodal action
ground states} (NAGS), namely minimizers of the action functional associated
with \eqref{eq:EL} on the nodal Nehari set (see Definition \ref{def:NAGS}). 

Our purpose is not only to obtain sign-changing solutions with a prescribed mass: it is to describe the set of
all $\mu>0$ which are the mass of a NAGS. The standard approaches to solutions with a prescribed mass often rely on the Poho\v{z}aev identity, which imposes restrictive assumptions, in particular on
the $x$-dependence of the nonlinearity, and they do not provide, in general, solutions which change sign; the method developed here avoids both limitations.

\emph{Normalized solutions and the Poho\v{z}aev identity.} The search for solutions with a prescribed mass, the so-called normalized solutions, has
attracted considerable interest. The standard approach consists in looking for critical points of the energy
$E(u)=\frac12\|\nabla u\|_{L^2}^2-\frac12\int_{\R^N}(I_\alpha*F(x,u))F(x,u)\dd x$ on the constraint $\{\|u\|_{L^2}^2=\mu\}$, the frequency $\lambda$ appearing as a
Lagrange multiplier. For Choquard equations, in the mass subcritical case, the energy is bounded from below on the constraint and normalized
solutions are obtained as global minimizers \cite{Lie,Lio80,Li,CL,Ye,CT}; in the mass critical case, which corresponds to the exponent $p_c:=1+\frac{2+\alpha}N$,
existence depends on a threshold value of the mass \cite{Ye}; in the mass
supercritical case, the energy is unbounded from below on the constraint, and normalized solutions are obtained by minimax methods or by minimization
on the Poho\v{z}aev set \cite{Luo,LiYe,BLL,YCT}, see also \cite{LYZ} for the relation between normalized solutions and ground states, and
\cite{J97,BS17,So,DST} in the local case. These methods rely on the dilations $u\mapsto t^{N/2}u(t\,\cdot)$ and on the Poho\v{z}aev identity, which are
available when the equation is autonomous and set on the whole space. For nonautonomous problems, the Poho\v{z}aev identity involves
$x\cdot\nabla_xF(x,u)$, and it requires the differentiability of $F$ with respect to $x$ and conditions on its gradient: in \cite{LuW}, for instance,
the weight tends to a positive constant at infinity, and conditions on its gradient are used in the supercritical case. See also \cite{MW,CYZ} for weights, and \cite{GJ,TW,LF,LS,LZX,MHW,ZYC,MYS,TW2} for problems with a potential. Moreover, in constrained approaches, the sign of the Lagrange
multiplier has to be established separately. To the best of our knowledge, normalized solutions of Choquard equations have
not been studied for general Carath\'eodory nonlinearities $F(x,s)$.

\emph{Sign-changing normalized solutions.} For sign-changing solutions, much
less is known, and most of the available results either concern positive
solutions or give no information on the sign. As explained in \cite{DDGS}, the
difficulty already appears at the variational level: even in the mass
subcritical case, no proper variational framework involving the energy is
available. Indeed, the infimum of the energy over the functions of mass $\mu$
with $u^+\ne0$ and $u^-\ne0$ coincides with its infimum over the whole
constraint and is never attained, while prescribing separately the masses of
$u^+$ and $u^-$ does not appear to lead to a tractable problem.

In the local case, sign-changing normalized solutions have been obtained by
imposing symmetries which force the solutions to change sign \cite{JL19}.
Multiple sign-changing normalized solutions have also been obtained for the
Br\'ezis--Nirenberg problem on bounded domains \cite{SZ25} and for
$L^2$-supercritical nonlinear Schr\"odinger equations on compact metric graphs
\cite{JS26}, and solutions with a prescribed Morse index, not necessarily
positive, on bounded domains \cite{PV17}. In these works, it is not known
whether the solutions are NAGS.

For Choquard equations in $\R^N$, the case of pure powers is special, since the
frequency can be scaled out: if $u$ solves $-\Delta u+u=(I_\alpha*|u|^p)|u|^{p-2}u$,
then $\lambda^{\frac{2+\alpha}{4(p-1)}}u(\sqrt\lambda\,\cdot)$ solves the same
equation with frequency $\lambda$. Its mass is an explicit power of $\lambda$
times the mass of $u$, and this power is nonconstant if and only if
$p\ne p_c$. Hence, for such $p$, the sign-changing solutions
obtained at fixed frequency in \cite[Theorems 1 and 2]{GVS} provide
sign-changing solutions of every mass. Beyond pure powers, Xia and Zhang
\cite{XZ} considered even autonomous nonlinearities such that
$rF(s)\le f(s)s\le pF(s)$ with $p_c<r\le p<\frac{N+\alpha}{N-2}$, under an
additional monotonicity condition. For every mass, they obtained sign-changing
normalized solutions which are antisymmetric with respect to a given finite
Coxeter group, and which minimize the energy among the solutions with the same
mass and the same symmetries. There, the change of sign is forced by the
symmetry and, to the best of our knowledge, it is not known whether these
solutions are NAGS. Multiple
radial normalized solutions were obtained in \cite{BLL} by a genus argument and,
in a mass subcritical setting, in \cite{CGT22}, but they are not characterized
by their sign or by a nodal minimality property.

To the best of our knowledge, three questions remain open for Choquard
equations in $\R^N$: the existence of sign-changing normalized solutions for
nonautonomous nonlinearities; their existence for autonomous nonlinearities
other than pure powers and those covered by \cite{XZ}; and, beyond pure powers,
the description of the set of masses of NAGS. We address these questions under assumption (f4) below. The description of the set of masses covers the mass subcritical and mixed regimes.

\emph{The approach.} Our starting point is the route opened by De Coster, Dovetta, Galant and Serra \cite{DDGS} for the model problem
$-\Delta u+\lambda u=|u|^{p-2}u$ in $H^1_0(\Omega)$, $\Omega\subset\R^N$ bounded. Instead of working on the constraint, they consider, for fixed $\lambda$, the
action ground states and the nodal action ground states, that is, the minimizers of the action on the Nehari set and on the nodal Nehari set, an idea
which goes back to Castro, Cossio and Neuberger \cite{CCN} for sign-changing solutions, see also \cite{BW03,BWW}, and they study how the masses of
these states vary with $\lambda$. Since ground states need not be unique and nothing is known about the regularity of their dependence on $\lambda$, the
mass cannot be tracked along a smooth curve of solutions, as is usual in stability theory \cite{GSS}, see also \cite{Song22,HS22}. The originality of \cite{DDGS} lies in bypassing
this obstruction: building upon the observation that the derivative of the ground state level with respect to $\lambda$ is, up to the factor
$\frac12$, the mass \cite{DST}, the authors combine the use of Dini derivatives with a property of Darboux type to show that the set of masses is an
interval, which they characterize. In particular, they obtain sign-changing normalized solutions on arbitrary bounded domains, a problem which was in
general open, for every mass in the mass subcritical regime and for a bounded interval of masses starting at $0$ in the critical and supercritical
regimes. This approach requires no Poho\v{z}aev identity and no assumption related to the mass critical exponent, the Lagrange multiplier is a
parameter whose admissible range is known a priori, and the sign of the solutions is built into the variational characterization.

The ideas of \cite{DDGS} were developed in an abstract framework, for action ground states of semilinear equations $Lu+\lambda u=f(x,u)$, in
\cite{DGJO}. There, the information on the set of masses is derived from two properties only, the existence of action ground states and the
continuity of the ground state level on an interval of frequencies, and the asymptotic behaviour of the level as $\lambda$ tends to the endpoints of
its range determines whether the set of masses is an interval starting at $0$, a half-line, or the whole half-line $(0,+\infty)$. The results apply
in a unified way to Schr\"odinger equations on $\R^N$, on large domains and on metric graphs, and to a fourth order equation. The nodal counterpart
for local equations is developed in \cite{N}, see also \cite{GW26} for indefinite problems, \cite{DG26} for metric graphs, and \cite{CGT26}
for related ideas.

\emph{Choquard equations and the nonlocal coupling.} At fixed frequency, ground states of $-\Delta u+u=(I_\alpha*|u|^p)|u|^{p-2}u$ exist exactly for
$\frac{N+\alpha}N<p<\frac{N+\alpha}{N-2}$ and are positive, radial and decaying \cite{MVS13}; they are unique for $N=3$, $\alpha=2$, $p=2$ \cite{Lie}. For
general nonlinearities of Berestycki--Lions type, ground states exist \cite{MVS15,BVS}, and nonautonomous problems are discussed in
\cite{Lio80,Ack,MVS2}. Concerning sign-changing solutions, positive and multiple sign-changing solutions in symmetric exterior domains were obtained in \cite{CS}. Ghimenti and Van Schaftingen
\cite{GVS} proved that least action nodal solutions exist in the whole space for $p\in(2,\frac{N+\alpha}{N-2})$, while, for $p<2$, the nodal level coincides with the ground state
level and is not achieved. The quadratic case $p=2$ is treated in \cite{GMVS}, least energy nodal solutions are odd with respect to a hyperplane for $\alpha$ close to $0$ or to $N$
\cite{RVS}, and radial solutions with any prescribed number of sign changes are constructed in \cite{HYY} for $N=3$, $\alpha=2$ and $p\in(\frac52,5)$. For $N\ge2$ and general even nonlinearities, saddle
solutions with Coxeter symmetries, of least action in their symmetry class, are constructed in \cite{Xia} by a mountain pass argument and the
Poho\v{z}aev identity, see also \cite{XW} for pure powers. It is also proved in \cite{Xia} that, if moreover $F$ is subcritical, $f(s)/|s|$ is
increasing, $f(s)/s\to0$ as $s\to0$ and $F(s)/s^2\to+\infty$ as $|s|\to+\infty$, there exists a solution which minimizes the action among all nodal solutions \cite[Theorem 1.4]{Xia}. Confining potentials are considered in \cite{VSX,YeN}. In all these works, the frequency is fixed.

The purpose of the present work is to develop the approach of \cite{DDGS,DGJO,N} for NAGS of \eqref{eq:EL} and
\eqref{eq:ELaut}. The main new difficulty is that the nonlocal term couples the positive and the negative parts of a function, through the positive
cross term $\int(I_\alpha*F(x,u^+))F(x,u^-)$: the action of $u$ is no longer the sum of the actions of $u^+$ and $u^-$, and the arguments of the local case
\cite{N}, which reduce everything to one-sign functions, do not apply. We introduce a structural condition, (f4) below, which reduces to $p>2$ for pure
powers and is therefore natural in view of \cite{GVS}, and under which this coupling can be handled. Under (f4), the nodal level is always continuous,
without any compactness assumption, and the autonomous and the nonautonomous problems can be treated simultaneously: they share the structural part
of the theory, and differ in the mechanisms of compactness and in the behaviour of the nodal level as $\lambda\to0^+$. The main interest of our results lies in the cases where the frequency cannot be scaled out, namely nonhomogeneous nonlinearities and nonautonomous problems,
without any symmetry or regularity assumption on the $x$-dependence when the nonlinearity decays at infinity.

The closest work to ours is \cite{Wang26}, where the approach of \cite{DDGS} is
considered for a Kirchhoff--Choquard equation with a mass supercritical pure power
$p>2$ on a bounded domain of $\R^N$, $N\ge3$, the case without Kirchhoff term being
included. The action is minimized on a truncated
nodal Nehari set, on which the $L^2$-norms of the positive and negative parts are
bounded from below, under a uniform non-singularity condition on the constraint, which
is an assumption when the Kirchhoff term is present. It is stated there that the
one-sided derivatives of the truncated level are given by the extremal masses of its
minimizers, and that the set of masses contains an interval when the derivative of this
level is continuous. Here, the equation is set in the whole space, the nonlinearity need
not be a power and may depend on $x$, and the mass subcritical and mixed regimes are
covered. Under (f4), the strict concavity of the fibering map (Proposition
\ref{prop:fiber}), combined with a degree argument (Proposition \ref{prop:critical}),
makes any truncation and any non-degeneracy assumption unnecessary. Moreover, no regularity of the nodal level beyond its continuity, which always
holds (Theorem \ref{thm:cont}), is needed, and the set of masses is described
through the behaviour of this level at $0$ and at infinity. In particular, the case of the whole space, which is postponed to future work in
\cite{Wang26} even for radial functions, is covered here for $\lambda>0$ when there is
no Kirchhoff term, by Theorem \ref{thm:existence}-(2) and (3). For pure powers, the
existence of least action nodal solutions in $\R^N$ was already proved in \cite{GVS}.

The approach of \cite{DDGS} has also been adapted recently in \cite{RWZ} to a
Kirchhoff equation with a pure power $p>4$, Sobolev subcritical, on a bounded
domain of $\R^N$, $N\le3$, where the positive and negative parts are coupled
through the gradient term. The one-sided derivatives of the nodal level are
computed there and, for $p<2+\frac8N$, which is the mass subcritical range for the
Kirchhoff equation, least energy normalized nodal solutions are shown to be nodal
action ground states above a mass threshold. In the same range, the masses of the
nodal action ground states whose frequency lies in a suitable closed half-line are shown to
form a closed half-line $[\mu,+\infty)$ with $\mu>0$. The equations considered in \cite{RWZ}
and here have no common case, and in \cite{RWZ} compactness follows from the
boundedness of the domain.

\medskip\noindent\textbf{Main contributions.} The scheme relating the set of
masses to the Dini derivatives of the nodal level is that of
\cite{DDGS,DGJO,N}. The new ingredients are the following.
\begin{enumerate}[(i)]
\item A two-dimensional concavity argument that handles the nonlocal coupling
for general nonlinearities (Proposition \ref{prop:fiber}), extending the one of
\cite{GVS} for pure powers.
\item The continuity of the nodal level without any compactness assumption
(Theorem \ref{thm:cont}).
\item The existence of NAGS in $\R^N$ for autonomous nonlinearities that need be
neither powers nor even (Theorem \ref{thm:existence}-(3)).
\item Two applications (Section \ref{sec:someapplications}): a sharp threshold
for small masses, in the mass subcritical range, induced by decaying weights;
and a scaling law for the maximal mass in the case of competing powers.
\end{enumerate}
Moreover, no Ambrosetti--Rabinowitz condition with an exponent larger than $2$
is required; see Remark \ref{rem:aut}-(4).

\medskip\noindent\textbf{Framework and assumptions.}
Throughout the paper, $2^*:=\frac{2N}{N-2}$ if $N\ge3$ and, if $N\in\{1,2\}$, we set $2^*:=+\infty$ and $\frac{N+\alpha}{N-2}:=+\infty$.
Let $X:=H^1(\R^N)$ with its usual norm $\|u\|^2=\|\nabla u\|_{L^2}^2+\|u\|_{L^2}^2$, and $X_r := \{ u \in X : u \text{ is radial} \}$. For $\lambda>0$, let
\[
\|u\|_\lambda^2:=\|\nabla u\|_{L^2}^2+\lambda\|u\|_{L^2}^2,\qquad (u,v)_\lambda:=\int_{\R^N}\big(\nabla u\cdot\nabla v+\lambda uv\big)\dd x,
\]
so that
\begin{equation}\label{eq:normeq}
\min\{1,\lambda\}\|u\|^2\le\|u\|_\lambda^2\le\max\{1,\lambda\}\|u\|^2\qquad\text{for all }u\in X.
\end{equation}
Let $\alpha\in(0,N)$ and set $s:=\frac{2N}{N+\alpha}\in(1,2)$. Recall that $I_{\alpha}$ is the Riesz potential of order $\alpha$,
\begin{equation*}
    I_\alpha(x)=A_\alpha|x|^{-(N-\alpha)}, \quad A_\alpha=\frac{\Gamma(\frac{N-\alpha}2)}{\Gamma(\frac\alpha2)\pi^{N/2}2^\alpha}.
\end{equation*}
We consider the bilinear form
\[
B(g,h):=\int_{\R^N}(I_\alpha*g)h\dd x=\iint_{\R^N\times\R^N}I_\alpha(x-y)g(x)h(y)\dd x\dd y,\qquad g,h\in L^s(\R^N),
\]
which is well defined and bounded on $L^s(\R^N)$ by the Hardy--Littlewood--Sobolev inequality (Lemma \ref{lem:HLS}). We write $F(u)=F(\cdot,u(\cdot))$,
$f(u)=f(\cdot,u(\cdot))$, and define, for $u\in X$,
\[
\D(u):=B(F(u),F(u)),\qquad\G(u):=B(F(u),f(u)u),\qquad\G^\pm(u):=B(F(u),f(u^\pm)u^\pm),
\]
so that $\G=\G^++\G^-$. We shall assume:
\begin{enumerate}
\item[\bf{(f1)}] $f:\R^N\times\R\to\R$ is a Carath\'eodory function, that is, for a.e.\ $x\in\R^N$, $f(x,\cdot)$ is continuous on $\R$ and, for all $s\in\R$,
$f(\cdot,s)$ is measurable on $\R^N$;
\item[\bf{(f2)}] there exist $a_1>0$ and $\frac{N+\alpha}N<q_1\le q_2<\frac{N+\alpha}{N-2}$ such that, for a.e.\ $x\in\R^N$ and all
$s\in\R$,
\[
|f(x,s)|\le a_1\big(|s|^{q_1-1}+|s|^{q_2-1}\big);
\]
\item[\bf{(f3)}] for a.e.\ $x\in\R^N$ and all $s\ne0$, $f(x,s)s>0$;
\item[\bf{(f4)}] for a.e.\ $x\in\R^N$, the function $\displaystyle s\mapsto\frac{f(x,s)}{|s|}$ is non-decreasing on $(-\infty,0)$ and on $(0,+\infty)$,
and (f2) holds with $q_1>2$.
\end{enumerate}
Condition (f4), which we call
the \emph{nodal convexity condition}, combines the classical monotonicity of $f(x,s)/|s|$ with a superquadratic behaviour of $F$ near $s=0$, uniform in $x$.
The monotonicity is equivalent to the convexity of $[0,+\infty)\ni T\mapsto F(x,\sqrt T\,s)$ for a.e.\ $x\in\R^N$ and all $s\ne0$, since for $T>0$, we have
$\frac{\dd}{\dd T}F(x,\sqrt T\,s)=\frac{f(x,\sqrt T\,s)s}{2\sqrt T},$
and it implies that $2F(x,s)\le f(x,s)s$ (Lemma \ref{lem:F6}-(3)).
Whenever (f1)--(f4) are assumed, we fix $\rho\ge2$ such that
\begin{equation}\label{eq:AR}
\rho F(x,s)\le f(x,s)s\qquad\text{for a.e.\ }x\in\R^N\text{ and all }s\in\R.
\end{equation}
The choice $\rho=2$ is always possible; a larger $\rho$, when available, only improves the constants.

\begin{remark}\label{rem:aut}
\begin{enumerate}[(1)]
\item When $f$ does not depend on $x$, (f1) means that $f\in\mathcal C(\R,\R)$, and (f2)--(f4) are conditions on a function of one variable. In the nonautonomous case, the essential point is that the constants
$a_1,q_1,q_2$ do not depend on $x$. No regularity with respect to $x$ is required.
\item The pure power $F(s)=\frac1p|s|^p$ satisfies (f1)--(f4) if and only if $2<p<\frac{N+\alpha}{N-2}$, and \eqref{eq:AR} then holds with $\rho=p$; this requires $\alpha>N-4$.
More generally, $F(x,s)=\sum_{i=1}^ka_i(x)\frac{|s|^{r_i}}{r_i}$ with the coefficients $a_i\in L^\infty(\R^N)$, $a_i\ge0$, $\sum_ia_i>0$ a.e., and
$2<\rho:=\min_ir_i\le\max_ir_i<\frac{N+\alpha}{N-2}$, satisfies (f1)--(f4) and \eqref{eq:AR}, since $|f(x,s)|/|s|=\sum_ia_i(x)|s|^{r_i-2}$. Other examples
are $F(x,s)=a(x)|s|^p\log(1+|s|)$ with $2<p<\frac{N+\alpha}{N-2}$ and $a\in L^\infty(\R^N)$, $a>0$ a.e.\ (with $\rho=p$, $q_1=p$ and any $q_2\in(p,\frac{N+\alpha}{N-2})$ in (f2)), and the non-odd nonlinearity
$F(s)=\frac{a_+}p(s^+)^p+\frac{a_-}q|s^-|^q$ with $a_\pm>0$ and $2<p,q<\frac{N+\alpha}{N-2}$ (with $\rho=\min\{p,q\}$).
\item Condition (f4) excludes the quadratic case $F(s)=\frac12|s|^2$, and in particular the classical Choquard--Pekar equation, which corresponds to
$N=3$, $\alpha=2$ and $p=2$. In this case, $f(s)/|s|$ is non-decreasing, but (f2) does not hold with $q_1>2$. The argument which prevents the maximum of the
fibering map from being reached on the boundary (see the proof of Proposition \ref{prop:fiber}-(2)) then fails, since $F(\sqrt T\,u^+)=TF(u^+)$ is not $o(T)$ as
$T\to0^+$. For $p=2$ and fixed frequency, least action nodal solutions are obtained in
\cite{GMVS} by letting $p\searrow2$. In this homogeneous case, the scaling recalled above shows that, when $\alpha\ne N-2$, these solutions provide sign-changing solutions of every mass. 
\item Condition (f4) requires a superquadratic behaviour of $F$ only near $0$, and allows $F$ to be quadratic at infinity. For instance, if $2<q\le4$ and
$q<\frac{N+\alpha}{N-2}$, then
\[
F(s)=\frac{|s|^q}{1+|s|^{q-2}}
\]
satisfies (f1)--(f4) with $q_1=q_2=q$, although $F(s)\sim|s|^2$ as $|s|\to+\infty$. In particular, no Ambrosetti--Rabinowitz condition with an exponent larger
than $2$ is needed. If moreover $q<p_c$, Theorem \ref{thm:aut} gives $\Mn=(0,+\infty)$ for this nonlinearity, and also $\Mn_r=(0,+\infty)$ if $N\ge2$.
\end{enumerate}
\end{remark}

For $\lambda>0$, we define the \textit{action functional} $J_{\lambda}:X \to \R$ associated with \eqref{eq:EL} by
\[
J_\lambda(u)=\frac12\|u\|_\lambda^2-\frac12\D(u),
\]
which is of class $\mathcal C^1$ under (f1)--(f2) (Proposition \ref{prop:C1}), with $J'_\lambda(u)[u^\pm]=\|u^\pm\|_\lambda^2-\G^\pm(u)$. Its critical points are the weak
solutions of \eqref{eq:EL}. Here $u^+:=\max\{u,0\}$ and $u^-:=\min\{u,0\}$. Recall that, for $u\in X$, $u^\pm\in X$ and $\nabla u^+=\chi_{\{u>0\}}\nabla u$ a.e.\
\cite[Lemma 7.6]{GT}, so that, for every $\lambda>0$,
\begin{equation}\label{eq:X2}
(u^+,u^-)_\lambda=0\qquad\text{and}\qquad\|u\|_\lambda^2=\|u^+\|_\lambda^2+\|u^-\|_\lambda^2,
\end{equation}
and that $u\mapsto u^+$ is continuous from $X$ into $X$ \cite{MaMi}. The same holds in $X_r$.

The \emph{nodal Nehari set} is
\[
\Nn_\lambda:=\big\{u\in X:\ u^\pm\ne0, \ J'_\lambda(u)[u^+]=0=J'_\lambda(u)[u^-]\big\}=\big\{u\in X:\ u^\pm\ne0,\ \|u^\pm\|_\lambda^2=\G^\pm(u)\big\}.
\]
Every sign-changing critical point of $J_\lambda$ belongs to $\Nn_\lambda$. Because of the coupling, $u\in\Nn_\lambda$ does not imply that $J'_\lambda(u^\pm)[u^\pm]=0$ (see Remark \ref{rem:coupling}).

\begin{definition}\label{def:NAGS}
Let $\lambda>0$.
\begin{enumerate}[(1)]
\item We call $u\in\Nn_\lambda$ a \emph{nodal action ground state} (NAGS) for $\lambda$ if $ \displaystyle J_\lambda(u)=\inf_{v\in\Nn_\lambda}J_\lambda(v)$.
\item We define the \emph{nodal action ground state level} $\Jn:(0,+\infty)\to\R$ by
\[
\Jn(\lambda):=\inf_{u\in\Nn_\lambda}J_\lambda(u).
\]
\item In the radial setting, we call \emph{radial NAGS} for $\lambda$ the minimizers of $J_\lambda$ on $\Nn_\lambda\cap X_r$, and we set
$\displaystyle \Jn_r(\lambda):=\inf_{u\in\Nn_\lambda\cap X_r}J_\lambda(u)\ge\Jn(\lambda)$.
\end{enumerate}
\end{definition}

Under (f1)--(f4), every NAGS for $\lambda$ is a sign-changing weak solution of \eqref{eq:EL}, and so is every radial NAGS when $f(Ax,s)=f(x,s)$ for all
$A\in O(N)$ (Proposition \ref{prop:critical}). We study the sets of masses
\begin{gather*}
\Mn:=\{\|u\|_{L^2}^2:\ u\text{ is a NAGS for some }\lambda>0\},\\
\Mn_r:=\{\|u\|_{L^2}^2:\ u\text{ is a radial NAGS for some }\lambda>0\}.
\end{gather*}
Every $\mu\in\Mn$ is the mass of a sign-changing solution of \eqref{eq:EL}, which is in addition a NAGS, and whose Lagrange multiplier $\lambda$ is positive.

\medskip\noindent\textbf{Statement of the main results.}
As in \cite{DGJO,N}, two properties play a central role: the existence of NAGS and the continuity of the nodal level. For an open interval $I\subset(0,+\infty)$, we say
that (H1$^{\mathrm{nod}}$) holds on $I$ if, for every $\lambda\in I$, there exists a NAGS for $\lambda$, and simply that (H1$^{\mathrm{nod}}$) holds if $I=(0,+\infty)$. We use the
same terminology in the radial setting, with radial NAGS. The second property always holds under our assumptions:

\begin{theorem}\label{thm:cont}
Assume (f1)--(f4). Then, $\Jn$ and $\Jn_r$ are continuous on $(0,+\infty)$.
\end{theorem}

For $\lambda>0$, we denote by $D_+\Jn(\lambda)$ and $D_-\Jn(\lambda)$ the lower right and lower left Dini derivatives of $\Jn$ at $\lambda$:
\[
D_+\Jn(\lambda):=\liminf_{\eps\to0^+}\frac{\Jn(\lambda+\eps)-\Jn(\lambda)}{\eps},\qquad  D_-\Jn(\lambda):=\liminf_{\eps\to0^-}\frac{\Jn(\lambda+\eps)-\Jn(\lambda)}{\eps}.
\]

The next three theorems are the analogues of results of \cite{DDGS,DGJO,N}. Their proofs are included in Section \ref{sec:masses} for completeness.

\begin{theorem}\label{thm:masses}
Assume (f1)--(f4). Let $0\le a<b<c\le+\infty$ be such that (H1$^{\mathrm{nod}}$) holds on $(a,c)$ and
\[
\underline\mu:=2\inf_{(a,b]}D_+\Jn<\overline\mu:=2\sup_{(b,c)}D_-\Jn.
\]
Then, $(\underline\mu,\overline\mu)\subset\Mn$. More precisely, for every $\mu\in(\underline\mu,\overline\mu)$, there exists $\tilde\lambda\in(a,c)$ such that $\Jn$ is differentiable
at $\tilde\lambda$, $(\Jn)'(\tilde\lambda)=\frac\mu2$, and every NAGS for $\tilde\lambda$ has mass $\mu$.
\end{theorem}

In practice, checking the assumptions of Theorem \ref{thm:masses} relies on the asymptotic behaviour of $\Jn$. We consider the conditions
\[
(A_0^{\mathrm{nod}})\quad\liminf_{\lambda\to0^+}\frac{\Jn(\lambda)}\lambda=0,\qquad\qquad(A_\infty^{\mathrm{nod}})\quad\limsup_{\lambda\to+\infty}\frac{\Jn(\lambda)}\lambda=+\infty .
\]
As $\Jn$ is non-decreasing and positive, the limit $\displaystyle \Jn(0):=\lim_{\lambda\to0^+}\Jn(\lambda)\geq0$ exists. Observe that ($A_0^{\mathrm{nod}}$) implies $\Jn(0)=0$.

\begin{theorem}\label{thm:A0}
Assume (f1)--(f4), (H1$^{\mathrm{nod}}$) and $(A_0^{\mathrm{nod}})$. Then, there exists
\[
\mu^*\ge2\sup_{\lambda>0}\frac{\Jn(\lambda)}\lambda>0,
\]
(with possibly $\mu^*=+\infty$) such that $(0,\mu^*)\subset\Mn\subset(0,\mu^*]$. In particular, if $(A_\infty^{\mathrm{nod}})$ is satisfied, then $\Mn=(0,+\infty)$.
\end{theorem}

\begin{theorem}\label{thm:Ainf}
Assume (f1)--(f4), (H1$^{\mathrm{nod}}$) and $(A_\infty^{\mathrm{nod}})$. Then, there exists
\[
0\le\mu_*\le2\inf_{\lambda>0}\frac{\Jn(\lambda)-\Jn(0)}\lambda,
\]
such that $(\mu_*,+\infty)\subset\Mn\subset[\mu_*,+\infty)$.
\end{theorem}

\begin{corollary}\label{cor:all}
Assume (f1)--(f4), (H1$^{\mathrm{nod}}$), $(A_0^{\mathrm{nod}})$ and $(A_\infty^{\mathrm{nod}})$. Then, $\Mn=(0,+\infty)$. In other words, for every $\mu>0$, there exist $\lambda>0$ and a sign-changing
solution $u$ of \eqref{eq:EL} with $\|u\|_{L^2}^2=\mu$, which is a NAGS for $\lambda$.
\end{corollary}

Theorems \ref{thm:masses}--\ref{thm:Ainf} and Corollary \ref{cor:all} hold verbatim in the radial setting, with $\Jn_r$, radial NAGS and $\Mn_r$, except that, in Corollary \ref{cor:all}, condition (f6) below is needed to ensure that radial NAGS are solutions of \eqref{eq:EL}. This
will always be understood. Beyond their stated assumptions, these results only rely on (H1$^{\mathrm{nod}}$) and on the continuity of $\Jn$, and not on any compactness assumption. The existence of NAGS is
the point where the autonomous and the nonautonomous problems differ. We consider the following properties:
\begin{enumerate}
\item[(f5)] there exist $R_0>0$, $\frac{N+\alpha}N<p_1\le p_2<\frac{N+\alpha}{N-2}$ and $r\in L^\infty(\R^N)$ with
$\lim_{|x|\to\infty}r(x)=0$ such that, for a.e.\ $x \in \R^N$ with $|x|\ge R_0$ and all $s\in\R$,
\[
|f(x,s)|\le r(x)\big(|s|^{p_1-1}+|s|^{p_2-1}\big);
\]
\item[(f6)] $N\ge2$ and $f(Ax,s)=f(x,s)$ for all $A\in O(N)$, a.e.\ $x\in\R^N$ and all $s\in\R$.
\end{enumerate}
Condition (f5) (decay at infinity) only concerns nonautonomous nonlinearities. Condition (f6) (radial symmetry) holds for every autonomous
nonlinearity when $N\ge2$.

\begin{theorem}\label{thm:existence}
Assume (f1)--(f4).
\begin{enumerate}[(1)]
\item If (f5) holds, then, for every $\lambda>0$, every minimizing sequence for $\Jn(\lambda)$ is relatively compact in $X$. In particular (H1$^{\mathrm{nod}}$) holds.
\item If (f6) holds, then, for every $\lambda>0$, every minimizing sequence for $\Jn_r(\lambda)$ in $\Nn_\lambda\cap X_r$ is relatively compact in $X$. In particular
(H1$^{\mathrm{nod}}$) holds in the radial setting. This applies to every autonomous $f$ when $N\ge2$.
\item If $f$ does not depend on $x$, then, for every $\lambda>0$, every minimizing sequence for $\Jn(\lambda)$ is relatively compact in $X$ up to translations. In particular
(H1$^{\mathrm{nod}}$) holds.
\end{enumerate}
\end{theorem}

In case (3), the main difficulty is to exclude that the positive and the negative parts of a minimizing sequence drift apart. As in \cite{GVS} for pure powers, this
follows from a strict inequality between $\Jn(\lambda)$ and the sum of the one-sign levels (Lemma \ref{lem:strict}). If $N\ge2$, $F$ is even, $f(s)/|s|$ is increasing and $F(s)/s^2\to+\infty$ as
$|s|\to+\infty$, then, after scaling, \cite[Theorem 1.4]{Xia} provides, for
every $\lambda>0$, a solution minimizing the action among all nodal solutions.
The minimization is performed there over the set of nodal solutions and not
over $\Nn_\lambda$, so that it does not show that $\Jn(\lambda)$ is attained.
Since every nodal solution belongs to $\Nn_\lambda$ and every NAGS is a nodal
solution (Proposition \ref{prop:critical}), Theorem \ref{thm:existence}-(3)
shows that, under the common assumptions, the two notions coincide. Here, $F$
is assumed neither to be even nor to be superquadratic at infinity, and the
compactness of the minimizing sequences is the property needed to study the masses.
Radial NAGS are, in general, different from NAGS: for pure powers, least action nodal solutions are odd with respect to a hyperplane, hence not
radial, when $\alpha$ is close to $0$ or to $N$ \cite{RVS}.

Combining these results with estimates of $\Jn$ at $0$ and at infinity (Section \ref{sec:limits}), we obtain information on the sets of masses. Recall that $p_c=1+\frac{2+\alpha}N$ is the \emph{mass critical exponent}. We
also use the exponents
\[
\vartheta_q:=\frac{N+\alpha-q(N-2)}{2(q-1)},\qquad p_c(d):=1+\frac{2+\alpha-2d}N,
\]
so that $\vartheta_q>1$ if and only if $q<p_c$. Here, $p_c(d)$ is the modification
of $p_c$ in the presence of a weight $(1+|x|)^{-d}$. We consider the following conditions, in which the lower bounds are written in terms of $|s|$, since the test functions used below change
sign:
\begin{enumerate}
\item[(G1)] there exist $d\in\big[0,1-\frac{N-\alpha}2\big)$, $q_0\in(2,p_c(d))$ and $c_0,\delta>0$ such that, for a.e.\ $x\in\R^N$ and all $0<|s|<\delta$,
\[
F(x,s)\ge c_0(1+|x|)^{-d}|s|^{q_0};
\]
\item[(G2)] there exist $r<p_c$ and $C>0$ such that, for a.e.\ $x\in\R^N$ and all $|s|\ge1$, $F(x,s)\le C|s|^r$;
\item[(G3)] there exist $q_\infty\in(p_c,\frac{N+\alpha}{N-2})$, $x_0\in\R^N$ and $r_0,c_\infty,T>0$ such that, for a.e.\ $x\in B_{r_0}(x_0)$ and all $|s|>T$,
\[
F(x,s)\ge c_\infty|s|^{q_\infty}.
\]
\end{enumerate}
Condition (G1) is a mass subcritical lower bound on $F$ near $0$, which may decay at infinity in $x$, (G2) is a mass subcritical upper bound on $F$ for large
$|s|$, and (G3) is a mass supercritical lower bound on $F$ for large $|s|$, on some ball.

Each of the conditions (G1) and (G2) requires $\alpha>N-2$ (see Remark \ref{rem:G}-(1)). This restriction, which is always satisfied when $N\in\{1,2\}$ and
reads $\alpha>1$ when $N=3$, is therefore implicit in Theorems \ref{thm:aut} and \ref{thm:final}.

\begin{theorem}\label{thm:aut}
Assume that $f$ does not depend on $x$ and satisfies (f1)--(f4). If (G1) with $d=0$ and (G2) hold, then $\Mn=(0,+\infty)$. If (G1) with $d=0$ and (G3) hold, then
$\Mn=(0,\mu^*]$ for some $\mu^*\in(0,+\infty)$. If $N\ge2$, the same holds for $\Mn_r$, with a possibly different number $\mu^*$.
\end{theorem}

\begin{theorem}\label{thm:final}
Assume (f1)--(f4), and that one of the following holds:
\begin{enumerate}[(a)]
\item (f5): in this case, we set $\mathcal M:=\Mn$;
\item (f6): in this case, we set $\mathcal M:=\Mn_r$, and we take $x_0=0$ in (G3).
\end{enumerate}
Then:
\begin{enumerate}[(1)]
\item if (G1) and (G2) hold, then $\mathcal M=(0,+\infty)$: for every $\mu>0$, there exist $\lambda>0$ and a sign-changing solution of \eqref{eq:EL} with mass $\mu$, which is a
NAGS (resp.\ a radial NAGS) for $\lambda$;
\item if (G2) holds, then there exists $\mu_*\ge0$ such that $(\mu_*,+\infty)\subset\mathcal M\subset[\mu_*,+\infty)$;
\item if (G1) holds, then there exists $\mu^*\ge2\sup_{\lambda>0}\Jn(\lambda)/\lambda>0$ (with $\Jn_r$ in case (b)) such that $(0,\mu^*)\subset\mathcal M\subset(0,\mu^*]$;
\item if (G1) and (G3) hold, then the number $\mu^*$ of (3) satisfies
\[
0<2\sup_{\lambda>0}\frac{\Jn(\lambda)}\lambda\le\mu^*\le\frac{2\rho}{\rho-1}\sup_{\lambda>0}\frac{\Jn(\lambda)}\lambda<+\infty,
\]
(with $\Jn_r$ in case (b)), where $\rho$ is given by \eqref{eq:AR}, and $\mathcal M=(0,\mu^*]$.
\end{enumerate}
\end{theorem}

In (2), $\mu_*=0$ is possible: this is the case if (G1) also holds, by (1). Theorem \ref{thm:weighted} gives examples with $\mu_*>0$, and examples in which $\mu_*\in\mathcal M$. For autonomous nonlinearities in the purely mass supercritical regime, such as $F(s)=\frac{|s|^{q_1}}{q_1}+\frac{|s|^{q_2}}{q_2}$ with $p_c<q_1<q_2$, neither (G1) nor (G2) holds, and Theorems \ref{thm:aut} and \ref{thm:final} do not describe the set of masses, although NAGS exist for every $\lambda>0$, by Theorem \ref{thm:existence}-(3). For autonomous even nonlinearities, sign-changing normalized solutions of every mass
are obtained in this regime in \cite{XZ}, under additional assumptions and by a
different method.

\begin{remark}[Examples]\label{rem:examples}
\begin{enumerate}[(1)]
\item \emph{Autonomous double powers.} Let $N\ge2$ and $F(s)=\frac{|s|^{q_1}}{q_1}+\frac{|s|^{q_2}}{q_2}$ with $2<q_1\le q_2<\frac{N+\alpha}{N-2}$. Then (f1)--(f4) and \eqref{eq:AR} hold with $\rho=q_1$. If $q_2<p_c$, then $\Mn=\Mn_r=(0,+\infty)$; if $q_1<p_c<q_2$, then $\Mn=(0,\mu^*]$ and $\Mn_r=(0,\mu^*_r]$ with $\mu^*_r<+\infty$ and $\mu^*<+\infty$, the nodal counterpart of the qualitative difference pointed out in \cite{So} for combined nonlinearities. These cases require $\alpha>N-2$.
\item \emph{Autonomous asymmetric powers.} Let $N \geq 2$ and $F(s)=\frac1p(s^+)^p+\frac1q|s^-|^q$ with $2<p<q<\frac{N+\alpha}{N-2}$, so that $f$ is not odd. Since the lower
bounds in (G1) and (G3) must hold for both signs of $s$, (G1) holds with $d=0$ and $q_0=q$ if $q<p_c$, and (G3) with $q_\infty=p$ if $p>p_c$: near $0$
the negative part, and near infinity the positive part, gives the relevant exponent. For instance, if $q<p_c$, then $\Mn=\Mn_r=(0,+\infty)$. If $p<p_c<q$, none of the conditions (G1)--(G3) holds: (G1) and (G2) fail for $s<0$, and (G3) fails for $s>0$. Theorem \ref{thm:aut} does not apply, but we show in Proposition \ref{prop:asym} that $\Mn=[\mu_*,+\infty)$ and $\Mn_r=[\mu_{*,r},+\infty)$ for some $\mu_*,\mu_{*,r}>0$: small masses are lost.
\item \emph{Decaying weights.} Let $F(x,s)=\frac{a(x)}q|s|^q$ with $2<q<\frac{N+\alpha}{N-2}$, $c(1+|x|)^{-d}\le a(x)\le C$ a.e., $a(x)\to0$ as $|x|\to\infty$, and
$0<d<1+\frac\alpha2$. Then (f1)--(f5) hold, and \eqref{eq:AR} holds with $\rho=q$. If $q<p_c(d)$, then $\Mn=(0,+\infty)$, with NAGS in the whole space. This requires $2<p_c(d)$,
that is, $\alpha>N-2+2d$. If $p_c(d)\le q<p_c$, Theorem \ref{thm:final}-(2) gives $(\mu_*,+\infty)\subset\Mn$ for some $\mu_*\ge0$. If, in addition, $a$
decays exactly like $(1+|x|)^{-d}$, and $d\le\frac\alpha2$, we show in Theorem \ref{thm:weighted} that $\mu_*>0$. Compare with the
case $a\equiv1$, for which $\Mn=(0,+\infty)$ for every $q\ne p_c$, by Theorem \ref{thm:existence}-(3) (see also \cite[Theorem 2]{GVS}) and the scaling invariance of the problem. 
\item \emph{Radial weights.} Let $N\ge2$ and $F(x,s)=a(|x|)\big(\frac{|s|^{q_1}}{q_1}+\frac{|s|^{q_2}}{q_2}\big)$ with $0<c\le a\le C$ and $2<q_1\le q_2<\frac{N+\alpha}{N-2}$. Then (f6)
holds, and the discussion of (1) applies to $\Mn_r$.
\end{enumerate}
\end{remark}

Let us point out the main features of these results. First, no Poho\v{z}aev identity is used, which would involve $x\cdot\nabla_xF(x,u)$ in the
nonautonomous case, so that no regularity of $F$ with respect to $x$ is required. Second, both the positivity of the Lagrange multiplier and the change of sign of
the solutions are built into the construction, whereas in constrained approaches
the sign of the multiplier has to be established separately. Third, small masses can be reached in two ways: under (G1), every sufficiently small mass is the mass of a NAGS, by Theorem \ref{thm:final}-(3), while, under (G3), the masses of NAGS for $\lambda$ tend to $0$ as $\lambda\to+\infty$, by \eqref{eq:F8} and Proposition \ref{prop:upper}-(2). If neither (G1) nor (G3) holds, a gap $(0,\mu_*)$ in the set of masses may appear, see Theorem \ref{thm:weighted} and Proposition \ref{prop:asym}. Finally, Theorem \ref{thm:final} gives the nodal counterparts of the one-sign results on the masses: every mass in the mass subcritical
regime, in agreement with \cite{Ye,CT,LuW}, and a closed interval $(0,\mu^*]$ in the mixed regime, with the same structure as in \cite{DDGS}. 

\medskip\noindent\textbf{Applications.}
In Section \ref{sec:someapplications}, we discuss two applications, chosen to illustrate features of the method which are difficult to reach by
constrained approaches. The set of masses is read off from the behaviour of the scalar function $\lambda\mapsto\Jn(\lambda)$, which can be estimated with
explicit sign-changing test functions, with functional inequalities, with comparison principles and with scaling arguments, without studying the
geometry of the energy on the $L^2$-sphere.
\begin{enumerate}[(1)]
\item \emph{Decaying weights (Theorem \ref{thm:weighted}).} Let
$F(x,s)=a(x)\frac{|s|^q}q$ with $q>2$, where the weight $a$ is only assumed to be
measurable and to decay at infinity like $(1+|x|)^{-d}$, with
$0<d\le\frac\alpha2$. In the range $q\le p_c$, the exponent $p_c(d)$ is a sharp
threshold for small masses. If $q<p_c(d)$, every mass is reached by NAGS. If
$p_c(d)\le q\le p_c$, no nontrivial solution with $\lambda\ge0$, of any sign, has
small mass. If $p_c(d)<q<p_c$ and $N\le3$, the masses of NAGS form a closed
half-line $[\mu_*,+\infty)$ with $\mu_*>0$. For instance, if $N=3$, $\alpha=2$
and $d=\frac14$, then $p_c(d)=\frac{13}6$ and $p_c=\frac73$: every mass is
reached if $2<q<\frac{13}6$, whereas small masses are lost if
$\frac{13}6\le q\le\frac73$. Such a gap also occurs without any weight, for asymmetric powers (Proposition \ref{prop:asym}).
\item \emph{Competing powers (Theorem \ref{thm:competing}).} Let $N\ge2$,
$\alpha\in(N-2,N)$ and
\[
F(x,s)=a_1(x)\frac{|s|^{q_1}}{q_1}+\kappa a_2(x)\frac{|s|^{q_2}}{q_2},\qquad
2<q_1<p_c<q_2<\frac{N+\alpha}{N-2},\quad\kappa>0,
\]
where the weights $a_1,a_2$ are radial and bounded from above and from below by
positive constants. Then, the set of masses of radial NAGS is exactly an interval
$(0,\mu^*(\kappa)]$, and $\mu^*(\kappa)$ is bounded from above and from below by
positive constants, independent of $\kappa$, times $\kappa^{-\gamma}$, where
\[
\gamma=\frac{2N(p_c-q_1)}{(2+\alpha)(q_2-q_1)}>0.
\]
If $a_1\equiv a_2\equiv1$, both the set of masses of NAGS and that of radial NAGS
are intervals of the form $(0,C\kappa^{-\gamma}]$, with constants $C>0$
independent of $\kappa$ and possibly different in the two cases.
\end{enumerate}

The paper is organized as follows. Section \ref{sec:prelim} collects preliminaries on the Riesz potential and the consequences of (f1)--(f4). Section
\ref{sec:structure} is devoted to the structure of the nodal Nehari set and to the criticality of NAGS. In Section \ref{sec:masses} we prove Theorems
\ref{thm:masses}--\ref{thm:Ainf}. Section \ref{sec:existence} deals with the continuity of $\Jn$ and with the existence of NAGS (Theorems \ref{thm:cont}
and \ref{thm:existence}). Section \ref{sec:limits} studies the behaviour of $\Jn$ at $0$ and at infinity, and contains the proofs
of Theorems \ref{thm:aut} and \ref{thm:final}. Finally, Section \ref{sec:someapplications} is devoted to the applications.

%=====================================================================
\section{Preliminaries on the nonlinear and nonlocal terms}\label{sec:prelim}
%=====================================================================
The basic tool to handle the nonlocal term is the following classical inequality.

\begin{lemma}[Hardy--Littlewood--Sobolev inequality, {\cite[Theorem 4.3]{LL}}]\label{lem:HLS}
Let $\beta\in(0,N)$ and $r,t>1$ with $\frac1r+\frac1t=1+\frac\beta N$. There exists $C=C(N,\beta,r)>0$ such that, for all $g\in L^r(\R^N)$ and
$h\in L^t(\R^N)$,
\[
\Big|\iint_{\R^N\times\R^N}\frac{g(x)h(y)}{|x-y|^{N-\beta}}\dd x\dd y\Big|\le C\|g\|_{L^r}\|h\|_{L^t}.
\]
Equivalently, if $1<r<\frac N\beta$, the map $g\mapsto I_\beta*g$ is bounded from $L^r(\R^N)$ into $L^{\frac{Nr}{N-\beta r}}(\R^N)$.
\end{lemma}

Taking $\beta=\alpha$ and $r=t=s$ (note that $\frac2s=1+\frac\alpha N$), there is $C_{\mathrm{HLS}}>0$ such that
\begin{equation}\label{eq:HLS}
|B(g,h)|\le C_{\mathrm{HLS}}\|g\|_{L^s}\|h\|_{L^s}\qquad\text{for all }g,h\in L^s(\R^N),
\end{equation}
so that $B$ is a bounded symmetric bilinear form on $L^s(\R^N)$ (symmetry follows from Fubini); and taking $\beta=\frac\alpha2$ and $r=s$ (note that $\frac1s-\frac\alpha{2N}=\frac12$),
$g\mapsto I_{\alpha/2}*g$ is bounded from $L^s(\R^N)$ into $L^2(\R^N)$. The following lemma establishes several properties of this bilinear form that will be useful in what follows.

\begin{lemma}\label{lem:riesz}
Let $\Q(g):=B(g,g)$ for $g\in L^s(\R^N)$. Then,
\begin{enumerate}[(1)]
\item $\Q(g)=\|I_{\alpha/2}*g\|_{L^2}^2\ge0$, with equality only if $g=0$; hence $B$ is a scalar product on $L^s(\R^N)$ and
$B(g,h)\le\Q(g)^{1/2}\Q(h)^{1/2}$;
\item $\Q$ is convex on $L^s(\R^N)$;
\item if $0\le g_1\le g_2$ a.e., then $\Q(g_1)\le\Q(g_2)$; if $g,h\ge0$ a.e.\ are nonzero, then $B(g,h)>0$.
\end{enumerate}
\end{lemma}

\begin{proof}
(1) By the semigroup property $I_\alpha=I_{\alpha/2}*I_{\alpha/2}$ \cite[Section 2]{MVS2}, Fubini's theorem gives $B(g,g)=\int_{\R^N}(I_{\alpha/2}*g)^2\dd x$; Fubini's
theorem applies because the same computation with $|g|$ gives $B(|g|,|g|)<+\infty$ by \eqref{eq:HLS}, and $I_{\alpha/2}*g\in L^2(\R^N)$ by Lemma \ref{lem:HLS}. If
$I_{\alpha/2}*g=0$, then $I_\alpha*g=I_{\alpha/2}*(I_{\alpha/2}*g)=0$ and $g=0$, for instance by Fourier transform. Hence $B$ is a scalar product on $L^s(\R^N)$,
and the Cauchy--Schwarz inequality follows.

(2) For $\theta\in[0,1]$, $\Q(\theta g+(1-\theta)h)=\theta\Q(g)+(1-\theta)\Q(h)-\theta(1-\theta)\Q(g-h)$ and $\Q(g-h)\ge0$.

(3) $\Q(g_2)-\Q(g_1)=B(g_2-g_1,g_2+g_1)\ge0$, since $I_\alpha>0$ and both arguments are nonnegative. The second claim also follows from $I_\alpha>0$, since
the integrand of $B(g,h)$ is positive on $\{g>0\}\times\{h>0\}$, which has positive measure.
\end{proof}

We collect now some consequences of (f1)--(f4) on $f$ and $F$, and on the nonlocal quantities $\D$ and $\G$.

\begin{lemma}\label{lem:F6}
Assume (f1)--(f4). Then, for a.e.\ $x\in\R^N$, we have
\begin{enumerate}[(1)]
\item for every $s\ne0$, the function $[0,+\infty)\to\R:T\mapsto F(x,\sqrt T\,s)$ is convex and strictly increasing;
\item for every $s\in\R$, $F(x,\tau s)\le\tau^\rho F(x,s)$ for $\tau\in[0,1]$ and $F(x,\tau s)\ge\tau^\rho F(x,s)$ for $\tau\ge1$. In particular, $F(x,s)>0$ for
$s\ne0$ and
\[
F(x,s)\ge\min\{F(x,1),F(x,-1)\}|s|^\rho\quad\text{for }|s|\ge1;
\]
\item for every $s\in\R$, $2F(x,s)\le f(x,s)s$;
\item for every $s\in\R$ and $T\in[0,1]$, $F(x,\sqrt T\,s)\le a_1T^{q_1/2}\big(|s|^{q_1}+|s|^{q_2}\big)$.
\end{enumerate}
Moreover, for every $u,w\in X$:
\begin{enumerate}[(1)]
\setcounter{enumi}{4}
\item $\rho\D(u)\le\G(u)$ and $\D(u)\ge0$, with $\D(u)>0$ if $u\ne0$;
\item $\D(\tau w)\le\tau^{2\rho}\D(w)$ for $\tau\in[0,1]$, and $\D(\tau w)\ge\tau^{2\rho}\D(w)$ for $\tau\ge1$.
\end{enumerate}
\end{lemma}

\begin{proof}
(1) Let $s\ne0$ and $g(T):=F(x,\sqrt T\,s)$ for $T\ge0$. Then, $g$ is continuous on $[0,+\infty)$ and, for $T>0$,
\[
g'(T)=\frac{f(x,\sqrt T\,s)s}{2\sqrt T}=\frac{s^2}2\,\frac{|f(x,\sqrt T\,s)|}{|\sqrt T\,s|},
\]
where we used (f3). By (f3), $g'>0$ and, by (f4) and (f3), $g'$ is non-decreasing on $(0,+\infty)$.

(3) Let $s\ne0$ and $g$ be as in (1). By convexity, $0=g(0)\ge g(1)-g'(1)=F(x,s)-\frac12f(x,s)s$.

(2) Let $s\ne0$. By (1), $F(x,s)=g(1)>g(0)=0$. By \eqref{eq:AR}, for $\tau>0$,
\[
\frac{\dd}{\dd\tau}\big(\tau^{-\rho}F(x,\tau s)\big)=\tau^{-\rho-1}\big(f(x,\tau s)\tau s-\rho F(x,\tau s)\big)\ge0,
\]
and comparing with the value at $\tau=1$ gives the two inequalities. For $|s|\ge1$, we apply the second one to $\frac s{|s|}$, with $\tau=|s|$.

(4) By (f2), $F(x,\sigma)\le a_1(|\sigma|^{q_1}+|\sigma|^{q_2})$ for every $\sigma\in\R$. We take $\sigma=\sqrt T\,s$ and use $T^{q_2/2}\le T^{q_1/2}$.

(5) By \eqref{eq:AR} and (2), $f(u)u\ge\rho F(u)\ge0$ a.e. Since $I_\alpha*F(u)\ge0$,
\[
\G(u)=\int_{\R^N}(I_\alpha*F(u))f(u)u\dd x\ge\rho\int_{\R^N}(I_\alpha*F(u))F(u)\dd x=\rho\D(u)\ge0,
\]
and $\D(u)=\Q(F(u))>0$ if $u\ne0$ by (2) and Lemma \ref{lem:riesz}-(1).

(6) For $\tau\in[0,1]$, (2) and Lemma \ref{lem:riesz}-(3) give $\D(\tau w)=\Q(F(\tau w))\le\Q(\tau^\rho F(w))=\tau^{2\rho}\D(w)$. For $\tau\ge1$, the inequalities are
reversed.
\end{proof}

\begin{remark}\label{rem:conv}
\begin{enumerate}[(1)]
\item Since $2<q_1\le q_2<\frac{N+\alpha}{N-2}$, (f4) forces $\frac{N+\alpha}{N-2}>2$, that is $\alpha>N-4$, a restriction only when $N\ge5$. This is exactly the range
$\alpha\in((N-4)_+,N)$ of \cite{GVS,GMVS,VSX}.
\item We do not assume that $F(x,s)/|s|^2\to+\infty$ as $|s|\to+\infty$, a condition which is usual for action ground states. Since $\D$ is quadratic in $F$, the
inequality $2F(x,s)\le f(x,s)s$ of Lemma \ref{lem:F6}-(3) already gives $\D(\tau w)\ge\tau^4\D(w)$ for $\tau\ge1$, and plays the role of an Ambrosetti--Rabinowitz
condition.
\end{enumerate}
\end{remark}

The next lemma gives the regularity of the Nemytskii operators associated with $F$ and $f$. It is used in the proof of Proposition \ref{prop:C1}, with
$\Omega=\R^N$, and in the compactness arguments of Section \ref{sec:existence}, where $\Omega$ is also a ball.
\begin{lemma}\label{lem:nemytskii}
Assume (f1)--(f2). Let $\Omega\subset\R^N$ be open and $Y(\Omega):=L^{sq_1}(\Omega)\cap L^{sq_2}(\Omega)$. Then, $u\mapsto F(u)$ is of class $\mathcal C^1$ from
$Y(\Omega)$ into $L^s(\Omega)$, with derivative $v\mapsto f(u)v$, and $u\mapsto f(u)u$ is continuous from $Y(\Omega)$ into $L^s(\Omega)$.
\end{lemma}

\begin{proof}
Let $u_n\to u$ in $Y(\Omega)$. Up to a subsequence, $u_n\to u$ a.e.\ and $|u_n|,|u|\le g$ a.e.\ for some $g\in Y(\Omega)$. By (f2), $h_n:=|f(u_n)-f(u)|$ satisfies
$h_n\le4a_1g^{q_1-1}$ on $\{g\le1\}$ and $h_n\le4a_1g^{q_2-1}$ on $\{g>1\}$. As $h_n\to0$ a.e.\ by (f1), dominated convergence and H\"older's inequality give, for
all $v\in Y(\Omega)$,
\[
\|h_nv\|_{L^s}\le\|h_n\chi_{\{g\le1\}}\|_{L^{\frac{sq_1}{q_1-1}}}\|v\|_{L^{sq_1}}+\|h_n\chi_{\{g>1\}}\|_{L^{\frac{sq_2}{q_2-1}}}\|v\|_{L^{sq_2}}
=o(1)\|v\|_{Y(\Omega)}.
\]
Since the limit does not depend on the subsequence, $u\mapsto f(u)$ is continuous from $Y(\Omega)$ into the space of bounded linear operators from $Y(\Omega)$ into
$L^s(\Omega)$, acting by multiplication. The claim on $F$ follows from $F(u+v)-F(u)-f(u)v=\int_0^1\big(f(u+\theta v)-f(u)\big)v\dd\theta$, and the claim on $f(u)u$
from $f(u_n)u_n-f(u)u=(f(u_n)-f(u))u_n+f(u)(u_n-u)$.
\end{proof}

The following result establishes the regularity of the nonlocal terms and the action functional.
\begin{proposition}\label{prop:C1}
Assume (f1)--(f2). Then, 
$\D\in\mathcal C^1(X,\R)$, with $$\D'(u)[v]=2\int_{\R^N}(I_\alpha*F(u))f(u)v\dd x \quad \text{for } u,v \in X,$$ 
and there exist $C,C_0>0$ such that, for
all $u\in X$,
\begin{equation}\label{eq:Ls}
\|F(u)\|_{L^s}+\|f(u)u\|_{L^s}\le2a_1\big(\|u\|_{L^{sq_1}}^{q_1}+\|u\|_{L^{sq_2}}^{q_2}\big)\le C\big(\|u\|^{q_1}+\|u\|^{q_2}\big),
\end{equation}
and
\begin{equation}\label{eq:growthD}
|\D(u)|+|\G(u)|\le C_0\big(\|u\|^{2q_1}+\|u\|^{2q_2}\big).
\end{equation}
Consequently, for every $\lambda>0$, $J_\lambda\in\mathcal C^1(X,\R)$, with
\begin{equation}\label{eq:Jprime}
J'_\lambda(u)[v]=(u,v)_\lambda-\int_{\R^N}(I_\alpha*F(u))f(u)v\dd x\qquad(u,v\in X),
\end{equation}
$J'_\lambda$ is bounded on bounded subsets of $X$, and the critical points of $J_\lambda$ are the weak solutions of \eqref{eq:EL}.
\end{proposition}

\begin{proof}
By (f2), we have $|F(x,s)|+|f(x,s)s|\le2a_1h(s)$, where $h(s):=|s|^{q_1}+|s|^{q_2}$. Then, using the Minkowski inequality, we obtain the first inequality in \eqref{eq:Ls}. The second one follows from the
continuous embedding $X\hookrightarrow L^{sq_i}(\R^N)$, as $sq_i\in(2,2^*)$. Let $Y:=L^{sq_1}(\R^N)\cap L^{sq_2}(\R^N)$. By Lemma \ref{lem:nemytskii}, $u\mapsto F(u)$ is of class $\mathcal C^1$ from $Y$ into $L^s(\R^N)$, with derivative $v\mapsto f(u)v$. As $B$ is a bounded
bilinear form on $L^s(\R^N)$, by \eqref{eq:HLS}, $\D(u)=B(F(u),F(u))$ is of class $\mathcal C^1$ on $Y$, hence on $X$, with $\D'(u)[v]=2B(F(u),f(u)v)$.
Inequality \eqref{eq:growthD} follows from \eqref{eq:HLS} and \eqref{eq:Ls}, and the boundedness of $J'_\lambda$ on bounded sets from the same estimates.
\end{proof}

%=====================================================================
\section{The nodal Nehari set}\label{sec:structure}
%=====================================================================

Let us prove that, under our assumptions, the nodal Nehari set has good properties. All the statements and proofs in this section remain valid verbatim in $X_r$, since the maps $u\mapsto u^\pm$ leave $X_r$ invariant, except that Proposition \ref{prop:critical} requires (f6) in this case.

The following result describes the decomposition of the action functional.
\begin{lemma}\label{lem:decomp}
Assume (f1)--(f4). Let $\lambda>0$, $u\in X$ and $t,s\ge0$, and set $w:=tu^++su^-$. Then,
\[
\|w\|_\lambda^2=t^2\|u^+\|_\lambda^2+s^2\|u^-\|_\lambda^2,\qquad F(w)=F(tu^+)+F(su^-)\ \text{a.e.},
\]
\[
\D(w)=\D(tu^+)+\D(su^-)+2B\big(F(tu^+),F(su^-)\big)\ \ge\ \D(tu^+)+\D(su^-),
\]
and therefore $J_\lambda(w)\le J_\lambda(tu^+)+J_\lambda(su^-)$, with strict inequality if $tu^+\ne0$ and $su^-\ne0$. Moreover $J'_\lambda(w)[w^\pm]=\|w^\pm\|_\lambda^2-\G^\pm(w)$,
and $\|u\|_\lambda^2=\G(u)$ for every $u\in\Nn_\lambda$.
\end{lemma}

\begin{proof}
The first identities follow from \eqref{eq:X2}, from $F(x,0)=0$ and from the fact that, for a.e.\ $x \in \R^N$, one of the numbers $tu^+(x)$, $su^-(x)$ vanishes and
$w(x)$ is equal to the other one. The expansion of $\D(w)=\Q(F(tu^+)+F(su^-))$ follows from the bilinearity of $B$, and the cross term is nonnegative, and
positive if $tu^+\ne0$ and $su^-\ne0$, by Lemma \ref{lem:F6}-(2) and Lemma \ref{lem:riesz}-(3). Finally, $f(w)w^\pm=f(w^\pm)w^\pm$ a.e., which gives the
formula for $J'_\lambda(w)[w^\pm]$ by \eqref{eq:Jprime}, and, if $u\in\Nn_\lambda$, $\|u\|_\lambda^2-\G(u)=J'_\lambda(u)[u^+]+J'_\lambda(u)[u^-]=0$.
\end{proof}

\begin{remark}\label{rem:coupling}
In the local case of \cite{N}, $J_\lambda(u)=J_\lambda(u^+)+J_\lambda(u^-)$ and $J'_\lambda(u)[u^\pm]=J'_\lambda(u^\pm)[u^\pm]$, so that the nodal Nehari set is the set of functions
whose positive and negative parts lie on the Nehari set, and everything reduces to one-dimensional fibers. Here
\[
\D(u)=\D(u^+)+\D(u^-)+2B\big(F(u^+),F(u^-)\big),\qquad\G^+(u)=\G(u^+)+B\big(F(u^-),f(u^+)u^+\big),
\]
and the cross terms are positive as soon as $u^\pm\ne0$. Hence $u\in\Nn_\lambda$ does not imply $J'_\lambda(u^\pm)[u^\pm]=0$; in fact $J'_\lambda(u^\pm)[u^\pm]>0$, one has
$J_\lambda(u)<J_\lambda(u^+)+J_\lambda(u^-)$, and the projection on $\Nn_\lambda$ is a genuinely two-dimensional problem.
\end{remark}

For $\lambda>0$ and $u\in X$ with $u^\pm\ne0$, we consider, on the closed quadrant $\Sigma:=[0,+\infty)^2$,
\[
\Phi_u^\lambda(t,s):=J_\lambda(tu^++su^-),\qquad\tilde\Phi_u^\lambda(T,S):=\Phi_u^\lambda\big(\sqrt T,\sqrt S\big).
\]
By Lemma \ref{lem:decomp},
\[
\tilde\Phi_u^\lambda(T,S)=\frac T2\|u^+\|_\lambda^2+\frac S2\|u^-\|_\lambda^2-\frac12\Q\big(g_u(T,S)\big),\quad\text{where}\quad
g_u(T,S):=F\big(\sqrt T\,u^+\big)+F\big(\sqrt S\,u^-\big).
\]
By Proposition \ref{prop:C1}, $J_\lambda\in\mathcal C^1(X,\R)$. Since $(t,s)\mapsto tu^++su^-$ is linear and continuous from $\R^2$ into $X$, $\Phi_u^\lambda$ is the
restriction to $\Sigma$ of a $\mathcal C^1$ function on $\R^2$. Hence $\tilde\Phi_u^\lambda$ is continuous on $\Sigma$ and of class $\mathcal C^1$ on $(0,+\infty)^2$, and, by
Lemma \ref{lem:decomp},
\begin{equation}\label{eq:dPhi}
t\,\partial_t\Phi_u^\lambda(t,s)=J'_\lambda(w)[w^+],\qquad s\,\partial_s\Phi_u^\lambda(t,s)=J'_\lambda(w)[w^-],\qquad w=tu^++su^-.
\end{equation}

We next establish some properties of the two-dimensional fibering map that will be useful in proving further properties of the nodal Nehari set.
\begin{proposition}\label{prop:fiber}
Assume (f1)--(f4). Let $\lambda>0$ and $u\in X$ with $u^\pm\ne0$. Then,
\begin{enumerate}[(1)]
\item $\tilde\Phi_u^\lambda$ is strictly concave on $\Sigma$, and $\Phi_u^\lambda(t,s)\to-\infty$ as $t+s\to+\infty$;
\item $\Phi_u^\lambda$ has a unique maximum point $(t_\lambda(u),s_\lambda(u))$ on $\Sigma$, and $(t_\lambda(u),s_\lambda(u))\in(0,+\infty)^2$;
\item for $(t,s)\in(0,+\infty)^2$, the following are equivalent: (a) $tu^++su^-\in\Nn_\lambda$; (b) $(t,s)$ is a critical point of $\Phi_u^\lambda$;
(c) $(t,s)=(t_\lambda(u),s_\lambda(u))$;
\item if $u\in\Nn_\lambda$, then $J_\lambda(tu^++su^-)<J_\lambda(u)$ for all $(t,s)\in\Sigma\setminus\{(1,1)\}$.
\end{enumerate}
\end{proposition}

\begin{proof}
(1) By Lemma \ref{lem:F6}-(1), for a.e.\ $x\in\R^N$, the functions
\[
T\mapsto F\big(x,\sqrt T\,u^+(x)\big)\qquad\text{and}\qquad S\mapsto F\big(x,\sqrt S\,u^-(x)\big)
\]
are convex and nonnegative on $[0,+\infty)$, and so is $g_u(\cdot)(x)$ on $\Sigma$. Let $P_0,P_1\in\Sigma$ with $P_0\ne P_1$, $\theta\in(0,1)$ and
$P_\theta:=\theta P_1+(1-\theta)P_0$. By Lemma \ref{lem:riesz}-(3) and the identity in the proof of Lemma \ref{lem:riesz}-(2), we have
\begin{align*}
\Q\big(g_u(P_\theta)\big)&\le\Q\big(\theta g_u(P_1)+(1-\theta)g_u(P_0)\big)\\
&=\theta\Q\big(g_u(P_1)\big)+(1-\theta)\Q\big(g_u(P_0)\big)-\theta(1-\theta)\Q\big(g_u(P_1)-g_u(P_0)\big).
\end{align*}
Write $P_i=(T_i,S_i)$ and assume, for instance, that $T_0\ne T_1$. On the set $\{u>0\}$, which has positive measure, $g_u(P_i)=F(\sqrt{T_i}\,u^+)$, and
$F(\sqrt{T_0}\,u^+)\ne F(\sqrt{T_1}\,u^+)$ a.e.\ by Lemma \ref{lem:F6}-(1). Hence, $g_u(P_1)\ne g_u(P_0)$ in $L^s(\R^N)$, and $\Q(g_u(P_1)-g_u(P_0))>0$ by Lemma
\ref{lem:riesz}-(1). The case $S_0\ne S_1$ is identical. Therefore, $\Q\circ g_u$ is strictly convex on $\Sigma$. Since
$(T,S)\mapsto\frac T2\|u^+\|_\lambda^2+\frac S2\|u^-\|_\lambda^2$ is linear, $\tilde\Phi_u^\lambda$ is strictly concave on $\Sigma$.

By Lemma \ref{lem:decomp}, $\Phi_u^\lambda(t,s)\le J_\lambda(tu^+)+J_\lambda(su^-)$. By Lemma \ref{lem:F6}-(5), $\D(u^{\pm})>0$, and, by Lemma \ref{lem:F6}-(6), for $\tau\ge1$,
\[
J_\lambda(\tau u^{\pm})\le\frac{\tau^2}2\|u^{\pm}\|_\lambda^2-\frac{\tau^{2\rho}}2\D(u^{\pm})\longrightarrow-\infty\qquad\text{as }\tau\to+\infty,
\]
since $2\rho\ge4$, while $J_\lambda(\tau u^{\pm})\le\frac12\|u^{\pm}\|_\lambda^2$ for $\tau\in[0,1]$. Hence $\tau\mapsto J_\lambda(\tau u^{\pm})$ is bounded from above on $[0,+\infty)$ and tends to $-\infty$ as
$\tau\to+\infty$, and $\Phi_u^\lambda(t,s)\to-\infty$ as $t+s\to+\infty$.

(2) By (1) and the continuity of $\Phi_u^\lambda$, $\Phi_u^\lambda$ attains its maximum on $\Sigma$, and, by the strict concavity of
$\tilde\Phi_u^\lambda$, the maximum point is unique. Assume by contradiction that, in the variables $(T,S)$, it is of the form $(0,S_0)$. For $T\in(0,1]$, Lemma
\ref{lem:F6}-(4) gives $0\le F(\sqrt T\,u^+)\le T^{q_1/2}h$ a.e., with $h:=a_1(|u^+|^{q_1}+|u^+|^{q_2})\in L^s(\R^N)$. Hence, by Lemma \ref{lem:riesz}-(3) and since
$T^{q_1}\le T^{q_1/2}$,
\[
\Q\big(g_u(T,S_0)\big)-\Q\big(g_u(0,S_0)\big)=\Q\big(F(\sqrt T\,u^+)\big)+2B\big(F(\sqrt T\,u^+),F(\sqrt{S_0}\,u^-)\big)\le C_uT^{q_1/2},
\]
with $C_u:=\Q(h)+2B(h,F(\sqrt{S_0}\,u^-))$. Therefore,
\[
\tilde\Phi_u^\lambda(T,S_0)-\tilde\Phi_u^\lambda(0,S_0)\ge\frac T2\|u^+\|_\lambda^2-\frac12C_uT^{q_1/2}>0
\]
for $T>0$ small enough, since $\frac{q_1}2>1$. This leads to a contradiction. The same argument also rules out maximum points with $S=0$.

(3) (a)$\iff$(b) follows from \eqref{eq:dPhi}.
(c)$\Rightarrow$(b) holds because the maximum point is interior. For (b)$\Rightarrow$(c), note that $(t,s)\mapsto (t^2,s^2)$ is a $\mathcal C^1$-diffeomorphism
of $(0,+\infty)^2$, so that $(t^2,s^2)$ is a critical point of the concave $\mathcal C^1$ function $\tilde\Phi_u^\lambda$ on the open convex set $(0,+\infty)^2$, hence a
global maximum point on $(0,+\infty)^2$, and on $\Sigma$ by continuity. By uniqueness, $(t,s)=(t_\lambda(u),s_\lambda(u))$. 

(4) If $u\in\Nn_\lambda$, then $(1,1)$ satisfies
(a), hence (c), and the claim is the uniqueness of the maximum point.
\end{proof}

\begin{remark}\label{rem:roleF6}
\begin{enumerate}[(1)]
\item In \cite{N}, the projection on the nodal Nehari set is the product of two one-dimensional projections, for which the monotonicity of $f(x,s)/|s|$ is
the natural condition. Here the cross term $B(F(tu^+),F(su^-))$ couples the two variables. The same monotonicity makes $F$ convex in each variable after the change of
variables $T=t^2$, $S=s^2$, and the positivity of the Riesz form (Lemma \ref{lem:riesz}) makes $\Q\circ g_u$ strictly convex. The nonlocal coupling only
requires the additional condition $q_1>2$, which prevents the maximum from being reached on $\partial\Sigma$. For pure powers, related concavity arguments are used in
\cite[Section 3.1]{GVS} and \cite[Lemma 4.1]{VSX}.
\item Some superquadraticity at $0$ is needed in our approach. If $f(x,s)\sim|s|^{p-2}s$ near $0$ with $p<2$, the cross term dominates the quadratic term near the
boundary $\{T=0\}$ of $\Sigma$, and the maximum of $\Phi_u^\lambda$ may lie on $\partial\Sigma$. Indeed, for pure powers with $p<2$, the nodal level coincides with the
action ground state level and is not achieved \cite[Theorem 3]{GVS}. For the quadratic case, see Remark \ref{rem:aut}-(3).
\end{enumerate}
\end{remark}

We are now in a position to state the following results concerning the nodal Nehari set.
\begin{corollary}\label{cor:proj}
Assume (f1)--(f4). For $\lambda>0$ and $u\in X$ with $u^\pm\ne0$, $\pi_\lambda(u):=t_\lambda(u)u^++s_\lambda(u)u^- \in \Nn_\lambda$ and
$J_\lambda(\pi_\lambda(u))=\max_{(t,s)\in\Sigma}J_\lambda(tu^++su^-)$. In particular $\Nn_\lambda\ne\emptyset$, and $t_\lambda(u)=s_\lambda(u)=1$ if and only if $u\in\Nn_\lambda$.
\end{corollary}

\begin{lemma}\label{lem:projcont}
Assume (f1)--(f4). Let $u\in X$ with $u^\pm\ne0$. Then, the functions $\lambda\mapsto(t_\lambda(u),s_\lambda(u))$ and $\lambda\mapsto J_\lambda(\pi_\lambda(u))$ are continuous on $(0,+\infty)$.
\end{lemma}

\begin{proof}
Let $\lambda_n\to\bar\lambda>0$, $\Lambda:=\sup_n\lambda_n$, $P_n:=(t_{\lambda_n}(u),s_{\lambda_n}(u))$ and $\bar P:=(t_{\bar\lambda}(u),s_{\bar\lambda}(u))$. Since
\[
\Phi_u^{\lambda_n}(t,s)=\Phi_u^{\bar\lambda}(t,s)+\frac{\lambda_n-\bar\lambda}2\big(t^2\|u^+\|_{L^2}^2+s^2\|u^-\|_{L^2}^2\big),
\]
$\Phi_u^{\lambda_n}\to\Phi_u^{\bar\lambda}$ uniformly on compact subsets of $\Sigma$, and $\Phi_u^{\lambda_n}\le\Phi_u^\Lambda$. By Proposition~\ref{prop:fiber}-(2), 
$\Phi_u^{\lambda_n}(P_n)\ge\Phi_u^{\lambda_n}(\bar P)$. As $\Phi_u^{\lambda_n}(\bar P)\to\Phi_u^{\bar\lambda}(\bar P)$ and $\Phi_u^\Lambda(t,s)\to-\infty$ as $t+s\to+\infty$, the sequence $\{P_n\}_n$ is bounded. If $P_*$ is
the limit of a subsequence $\{P_{n_k}\}_k$, then, for every $P\in\Sigma$,
$\Phi_u^{\bar\lambda}(P_*)=\lim_k\Phi_u^{\lambda_{n_k}}(P_{n_k})\ge\lim_k\Phi_u^{\lambda_{n_k}}(P)=\Phi_u^{\bar\lambda}(P)$. Hence $P_*=\bar P$ by uniqueness of the maximum point, and
$P_n\to\bar P$. The continuity of $\lambda\mapsto J_\lambda(\pi_\lambda(u))=\Phi_u^\lambda(t_\lambda(u),s_\lambda(u))$ follows.
\end{proof}

We have the following minimax characterization,
which is convenient to estimate $\Jn$ with test functions.
\begin{proposition}\label{prop:minimax}
Assume (f1)--(f4). For every $\lambda>0$,
\[
\Jn(\lambda)=\inf\Big\{\max_{(t,s)\in\Sigma}J_\lambda(tu^++su^-):\ u\in X,\ u^\pm\ne0\Big\}.
\]
\end{proposition}

\begin{proof}
For $u\in X$ with $u^\pm\ne0$, $\max_\Sigma J_\lambda(tu^++su^-)=J_\lambda(\pi_\lambda(u))\ge\Jn(\lambda)$ by Corollary \ref{cor:proj}. If $u\in\Nn_\lambda$, this maximum is equal to $J_\lambda(u)$
by Proposition \ref{prop:fiber}-(4).
\end{proof}

The next result is a consequence of \eqref{eq:AR}. It replaces the one-sign estimates used in
\cite{DGJO,N}, which are not available here since, for $u\in\Nn_\lambda$, $u^\pm$ do not belong to the Nehari set (Remark \ref{rem:coupling}).

\begin{proposition}\label{prop:apriori}
Assume (f1)--(f4). Let $\lambda>0$ and $\overline C:=\frac{2\rho}{\rho-1}\le4$, where $\rho\ge2$ is given by \eqref{eq:AR}. Then,
\begin{equation}\label{eq:F8}
\lambda\|u\|_{L^2}^2\le\|u\|_\lambda^2\le\overline C\,J_\lambda(u)\qquad\text{for all }u\in\Nn_\lambda.
\end{equation}
Moreover, for every compact set $K\subset(0,+\infty)$, with $m_K:=\min\{1,\min K\}$:
\begin{enumerate}[(1)]
\item there exists $\alpha_K>0$ such that $\|u\|_\lambda\ge\alpha_K$ for every $\lambda\in K$ and every $u\in\Nn_\lambda$; in particular $\Jn(\lambda)\ge\alpha_K^2/\overline C>0$ for every
$\lambda\in K$;
\item for every $M>0$, there exists $r_{K,M}>0$ such that, for every $\lambda\in K$ and every $u\in\Nn_\lambda$ with $\|u\|\le M$,
\[
\|u^\pm\|\ge r_{K,M}\qquad\text{and}\qquad\G^\pm(u)\ge m_Kr_{K,M}^2.
\]
\end{enumerate}
\end{proposition}

\begin{proof}
Let $u\in\Nn_\lambda$. By Lemma \ref{lem:decomp}, $\|u\|_\lambda^2=\G(u)$, and, by Lemma \ref{lem:F6}-(5), $\D(u)\le\frac1\rho\G(u)$. Hence,
\[
J_\lambda(u)=\frac12\|u\|_\lambda^2-\frac12\D(u)\ge\frac12\Big(1-\frac1\rho\Big)\|u\|_\lambda^2=\frac1{\overline C}\|u\|_\lambda^2,
\]
which, together with $\lambda\|u\|_{L^2}^2\le\|u\|_\lambda^2$, gives \eqref{eq:F8}.

(1) Let $\lambda\in K$ and $u\in\Nn_\lambda$. By \eqref{eq:normeq} and \eqref{eq:growthD},
\[
\|u\|_\lambda^2=\G(u)\le C_0\big(m_K^{-q_1}\|u\|_\lambda^{2q_1}+m_K^{-q_2}\|u\|_\lambda^{2q_2}\big),
\]
that is, $1\le C_0(m_K^{-q_1}\|u\|_\lambda^{2q_1-2}+m_K^{-q_2}\|u\|_\lambda^{2q_2-2})$. Since $q_1,q_2>1$, this gives a lower bound $\alpha_K>0$ on $\|u\|_\lambda$, and then, by
\eqref{eq:F8}, $J_\lambda(u)\ge\alpha_K^2/\overline C$. Taking the infimum over $u\in\Nn_\lambda$ gives the lower bound on $\Jn(\lambda)$.

(2) Let $\lambda\in K$ and $u\in\Nn_\lambda$ with $\|u\|\le M$. By \eqref{eq:HLS} and \eqref{eq:Ls},
\[
\G^+(u)=B\big(F(u),f(u^+)u^+\big)\le C_{\mathrm{HLS}}\|F(u)\|_{L^s}\|f(u^+)u^+\|_{L^s}\le C_M\big(\|u^+\|^{q_1}+\|u^+\|^{q_2}\big),
\]
with $C_M:=C_{\mathrm{HLS}}C^2(M^{q_1}+M^{q_2})$. Since $u\in\Nn_\lambda$, $m_K\|u^+\|^2\le\|u^+\|_\lambda^2=\G^+(u)$, so that $m_K\le C_M(\|u^+\|^{q_1-2}+\|u^+\|^{q_2-2})$. As
$q_2\ge q_1>2$ by (f4), this gives a lower bound $r_{K,M}>0$ on $\|u^+\|$, and then $\G^+(u)=\|u^+\|_\lambda^2\ge m_K\|u^+\|^2\ge m_Kr_{K,M}^2$. The same
holds for $u^-$.
\end{proof}

\begin{lemma}\label{lem:monotone}
Assume (f1)--(f4). The function $\Jn$ is positive and non-decreasing on $(0,+\infty)$. If $0<\lambda<\lambda'$ and a NAGS for $\lambda'$ exists, then $\Jn(\lambda)<\Jn(\lambda')$.
\end{lemma}

\begin{proof}
Positivity is Proposition \ref{prop:apriori}-(1). Let $0<\lambda<\lambda'$ and $u\in\Nn_{\lambda'}$, and consider $\pi_\lambda(u)\in\Nn_\lambda$. Since
$\pi_\lambda(u)\ne0$, we have $J_\lambda(\pi_{\lambda}(u))<J_{\lambda'}(\pi_{\lambda}(u))$. Hence, by Proposition \ref{prop:fiber}-(4) applied in
$\Nn_{\lambda'}$,
\begin{equation*}
\Jn(\lambda)\le J_\lambda(\pi_{\lambda}(u))<J_{\lambda'}(\pi_{\lambda}(u))\le J_{\lambda'}(u).
\end{equation*}
Taking the infimum over $u\in\Nn_{\lambda'}$ gives $\Jn(\lambda)\le\Jn(\lambda')$, and choosing for $u$ a NAGS for $\lambda'$ gives the strict inequality.
\end{proof}

The following result, which compares the nodal levels associated with two different nonlinearities, will be useful in the applications section.
\begin{lemma}\label{lem:comparison}
Let $f_1,f_2:\R^N\times\R\to\R$ satisfy (f1)--(f4), possibly with different constants, let $F_i(x,s):=\int_0^sf_i(x,t)\dd t$, and denote by $\Jn_i$
and $\Jn_{r,i}$ the nodal action ground state levels associated with $f_i$, $i\in\{1,2\}$. If $F_1(x,s)\le F_2(x,s)$ for a.e.\ $x\in\R^N$ and all
$s\in\R$, then $\Jn_1\ge\Jn_2$ and $\Jn_{r,1}\ge\Jn_{r,2}$ on $(0,+\infty)$.
\end{lemma}
\begin{proof}
For $i\in\{1,2\}$, let $\D_i$ and $J^i_\lambda$ be the functionals $\D$ and $J_\lambda$ associated with $f_i$. Let $w\in X$. By Lemma \ref{lem:F6}-(2),
applied to $F_1$, and by assumption, $0\le F_1(\cdot,w)\le F_2(\cdot,w)$ a.e., so that Lemma \ref{lem:riesz}-(3) gives $\D_1(w)\le\D_2(w)$, that is,
$J^1_\lambda(w)\ge J^2_\lambda(w)$ for every $\lambda>0$. Hence, for every $u\in X$ with $u^\pm\ne0$,
\[
\max_{(t,s)\in\Sigma}J^1_\lambda(tu^++su^-)\ge\max_{(t,s)\in\Sigma}J^2_\lambda(tu^++su^-),
\]
and the conclusion follows from Proposition \ref{prop:minimax}, which holds for both nonlinearities, in $X$ and in $X_r$.
\end{proof}

The following lemma will be used in the compactness arguments of Section \ref{sec:existence}.
\begin{lemma}\label{lem:weaksigns}
If $u_n\rightharpoonup u$ in $X$, then $u_n^\pm\rightharpoonup u^\pm$ in $X$.
\end{lemma}
\begin{proof}
The sequence $\{u_n^+\}_n$ is bounded since $\|u_n^+\|\leq\|u_n\|$. It is enough to prove that every subsequence of $\{u_n^+\}_n$ has a further subsequence converging weakly to $u^+$. Let $\{u_{n_k}\}_k$ be a subsequence. Up to a further subsequence, $u_{n_k}^+\rightharpoonup a$ in $X$ for some $a\in X$ and, up to a further subsequence, $u_{n_k}(x)\to u(x)$ and $u^+_{n_k}(x)\to a(x)$ for a.e.\ $x\in\R^N$. As $u_{n_k}^+(x)=\max\{u_{n_k}(x),0\}\to u^+(x)$, we get $a=u^+$. The proof for $u_n^-=u_n-u_n^+$ follows.
\end{proof}

We now prove that NAGS are critical points of $J_\lambda$. As in \cite{N}, we use a deformation argument, since the method of Szulkin and Weth is not
directly available: the map $u\mapsto u^\pm$ is not differentiable.

\begin{proposition}\label{prop:critical}
Assume (f1)--(f4). Let $\lambda>0$ and let $u$ be a NAGS for $\lambda$. Then $J'_\lambda(u)=0$; that is, $u$ is a sign-changing weak solution of \eqref{eq:EL}. If (f6) holds, the
same is true for radial NAGS.
\end{proposition}

\begin{proof}
We follow \cite[proof of Theorem 1.4]{N}; the only change is the computation of a degree, which relies on the concavity of $\tilde\Phi_u^\lambda$ instead of a
product structure. Let $c:=J_\lambda(u)=\Jn(\lambda)$ and assume by contradiction that $J'_\lambda(u)\ne0$. Then there exist $\delta_1,\kappa>0$ such that
$\|J'_\lambda(v)\|\ge\kappa$ whenever $\|v-u\|\le3\delta_1$.

Let $D:=[\frac12,\frac32]^2$, $P_0:=(1,1)$ and $\gamma_0(T,S):=\sqrt T\,u^++\sqrt S\,u^-$ for $(T,S)\in D$, so that $J_\lambda\circ\gamma_0=\tilde\Phi_u^\lambda$ on $D$ and
$\gamma_0(P_0)=u$. By Proposition \ref{prop:fiber}-(4), $J_\lambda(\gamma_0(P))<c$ for $P\in D\setminus\{P_0\}$, so that $m:=\max_{\partial D}J_\lambda\circ\gamma_0<c$.

\emph{Claim: there exists $\delta\in(0,\delta_1]$ such that $v^\pm\ne0$ whenever $\|v-\gamma_0(P)\|\le\delta$ for some $P\in D$.} Otherwise there exist $P_n\in D$ and
$v_n\in X$ with $\|v_n-\gamma_0(P_n)\|\to0$ and, say, $v_n^+=0$. Up to a subsequence, $P_n\to P=(T,S)\in D$ and $v_n\to\gamma_0(P)$. By the continuity of
$v\mapsto v^+$, $0=v_n^+\to\gamma_0(P)^+=\sqrt T\,u^+\ne0$, a contradiction.

\emph{Step 1: construction of a map $\gamma\in\mathcal C(D,X)$ with $\max_DJ_\lambda\circ\gamma<c$.} Let $\eps:=\min\{\frac{c-m}4,\frac{\kappa\delta}8\}$ and $S_\delta:=\{v\in X:\|v-u\|\le\delta\}$. The quantitative deformation lemma
\cite[Lemma 2.3]{W} provides $\eta\in\mathcal C([0,1]\times X,X)$ such that
\begin{itemize}
    \item[(i)] $\eta(1,v)=v$ if $J_\lambda(v)\notin[c-2\eps,c+2\eps]$;
    \item[(ii)] $J_\lambda(\eta(1,v))\le c-\eps$ if
$v\in S_\delta$ and $J_\lambda(v)\le c+\eps$;
    \item[(iii)] $\|\eta(1,v)-v\|\le\delta$ for all $v\in X$;
    \item[(iv)] $J_\lambda(\eta(1,v))\le J_\lambda(v)$ for all $v\in X$.
\end{itemize}
Let $\gamma:=\eta(1,\gamma_0(\cdot))$ on
$D$. If $\gamma_0(P)\in S_\delta$, (ii) gives $J_\lambda(\gamma(P))\le c-\eps$; otherwise $P\ne P_0$ and, by (iv), $J_\lambda(\gamma(P))\le J_\lambda(\gamma_0(P))<c$. By compactness of $D$,
$\max_DJ_\lambda\circ\gamma<c$.

\emph{Step 2: $\gamma(D)\cap\Nn_\lambda\ne\emptyset$.}  Define the continuous maps $\Psi_i:D\to\R^2$,
\begin{align*}
\Psi_0(P)&:=\big(J'_\lambda(\gamma_0(P))[\gamma_0(P)^+],\,J'_\lambda(\gamma_0(P))[\gamma_0(P)^-]\big),\\
\Psi_1(P)&:=\big(J'_\lambda(\gamma(P))[\gamma(P)^+],\,J'_\lambda(\gamma(P))[\gamma(P)^-]\big).
\end{align*}
By \eqref{eq:dPhi} and the chain rule,
\[
\Psi_0(T,S)=2\,\big(T\partial_T\tilde\Phi_u^\lambda(T,S),\,S\partial_S\tilde\Phi_u^\lambda(T,S)\big).
\]
We compute
$\deg(\Psi_0,\mathrm{int}\,D,0)$ by two homotopies.

(a) For $\theta\in[0,1]$, let $M_\theta(T,S):=\mathrm{diag}\big((1-\theta)+2\theta T,(1-\theta)+2\theta S \big )$, a positive definite matrix on $D$. Then,
$M_\theta\nabla\tilde\Phi_u^\lambda=0$ iff $\nabla\tilde\Phi_u^\lambda=0$ iff $P=P_0$ (Proposition \ref{prop:fiber}-(3)). That is, $M_\theta\nabla\tilde\Phi_u^\lambda$ does not
vanish on $\partial D$, and $\deg(\Psi_0,\mathrm{int}\,D,0)=\deg(\nabla\tilde\Phi_u^\lambda,\mathrm{int}\,D,0)$.

(b) For $\theta\in[0,1]$, let $H_\theta(P):=\theta\nabla\tilde\Phi_u^\lambda(P)+(1-\theta)(P_0-P)$. By concavity,
$\langle\nabla\tilde\Phi_u^\lambda(P),P_0-P\rangle\ge\tilde\Phi_u^\lambda(P_0)-\tilde\Phi_u^\lambda(P)>0$ for $P\in\partial D$, so
$\langle H_\theta(P),P_0-P\rangle>0$ on $\partial D$ and $H_\theta$ does not vanish there. Hence,
\[
\deg(\Psi_0, \mathrm{int}\,D,0) =
\deg(\nabla\tilde\Phi_u^\lambda,\mathrm{int}\,D,0)=\deg(P_0-\mathrm{Id},\mathrm{int}\,D,0)=\det(-\mathrm{Id}_{\R^2})=1.
\]

If $P\in\partial D$, then $J_\lambda(\gamma_0(P))\le m<c-2\eps$, hence $\gamma(P)=\gamma_0(P)$ by (i). Thus, $\Psi_1=\Psi_0$ on $\partial D$. Therefore,
$\deg(\Psi_1,\mathrm{int}\,D,0)=1$ and
there is $P\in\mathrm{int}\,D$ with $\Psi_1(P)=0$. By (iii) and the Claim, $v:=\gamma(P)$ satisfies $v^\pm\ne0$; hence
$v\in\Nn_\lambda$.

Steps 1 and 2 provide $v\in\Nn_\lambda$ with $J_\lambda(v)<\Jn(\lambda)$, a contradiction. Thus $J'_\lambda(u)=0$, and $u$ changes sign since $u^\pm\ne0$. In the
radial case, the same argument in $X_r$, where $J_\lambda$ is of class $\mathcal C^1$, $v\mapsto v^+$ is continuous and the deformation lemma applies, gives
$(J_\lambda|_{X_r})'(u)=0$; since $J_\lambda$ is invariant under the action of $O(N)$ by (f6), the principle of symmetric criticality \cite[Theorem 1.28]{W} gives
$J'_\lambda(u)=0$.
\end{proof}

%=====================================================================
\section{Information on the set $\Mn$}\label{sec:masses}
%=====================================================================

In this section, we prove Theorems \ref{thm:masses}, \ref{thm:A0} and \ref{thm:Ainf}, which are the analogues, in the present setting, of results of
\cite{DDGS,DGJO,N}. What is specific to the nonlocal case is Proposition \ref{prop:dini}, which relies on the two-dimensional projection on the nodal Nehari
set (Section \ref{sec:structure}), and the continuity of $\Jn$ (Theorem \ref{thm:cont}), which is proved in Section \ref{sec:existence} independently of the
present section. Once these two ingredients are available, the proofs follow the same scheme as in \cite{DDGS,DGJO,N}, and we include them for completeness.

\begin{proposition}\label{prop:dini}
Assume (f1)--(f4). For $\lambda>0$, let
\[
\Qn(\lambda):=\{\|u\|_{L^2}^2:\ u\text{ is a NAGS for }\lambda\}
\]
be the set of masses of NAGS for $\lambda$. If $\Qn(\lambda)\ne\emptyset$, then
\[
\limsup_{\eps\to0^+}\frac{\Jn(\lambda+\eps)-\Jn(\lambda)}{\eps}\le\frac12\inf\Qn(\lambda)\le\frac12\sup\Qn(\lambda)\le\liminf_{\eps\to0^-}\frac{\Jn(\lambda+\eps)-\Jn(\lambda)}{\eps}.
\]
\end{proposition}

\begin{proof}
Let $u$ be a NAGS for $\lambda$. For $\eps>-\lambda$, let $(t_\eps,s_\eps):=(t_{\lambda+\eps}(u),s_{\lambda+\eps}(u))$ and $\pi_{\lambda+\eps}(u)\in\Nn_{\lambda+\eps}$.
Since $u\in\Nn_\lambda$, Proposition \ref{prop:fiber}-(4) gives $J_\lambda(\pi_{\lambda+\eps}(u))\le J_\lambda(u)$. Hence, 
\begin{align*}
\Jn(\lambda+\eps)-\Jn(\lambda)&\le J_{\lambda+\eps}(\pi_{\lambda+\eps}(u))-J_\lambda(u) \\
&=J_\lambda(\pi_{\lambda+\eps}(u)) +\frac\eps2\|\pi_{\lambda+\eps}(u)\|_{L^2}^2 
-J_\lambda(u) \\
&\le\frac\eps2\big(t_\eps^2\|u^+\|_{L^2}^2+s_\eps^2\|u^-\|_{L^2}^2\big).
\end{align*}
By Lemma \ref{lem:projcont}, $(t_\eps,s_\eps)\to(1,1)$ as $\eps\to0$. Dividing by $\eps>0$ and by $\eps < 0$ we obtain 
\begin{equation*}
    \limsup_{\eps\to0^+}\frac{\Jn(\lambda+\eps)-\Jn(\lambda)}{\eps}\le \frac{1}{2}\|u\|^2_{L^2} \le\liminf_{\eps\to0^-}\frac{\Jn(\lambda+\eps)-\Jn(\lambda)}{\eps}.
\end{equation*}
As $u$ is an arbitrary NAGS for $\lambda$, the claim follows.
\end{proof}

Note that $\Mn=\bigcup_{\lambda>0}\Qn(\lambda)$ and that, at every $\lambda>0$ where $\Jn$ is differentiable, hence at a.e.\ $\lambda>0$ since $\Jn$ is
non-decreasing, all NAGS for $\lambda$, if any, have the same mass $2(\Jn)'(\lambda)$.

We shall use the following facts on Dini derivatives of a continuous function $\varphi:[t_1,t_2]\to\R$ (see for instance \cite[Appendix I]{RoHaLa}): for $m,K\in\R$,
\begin{equation}\label{eq:dini}
\begin{aligned}
&\liminf_{\eps\to0^+}\tfrac{\varphi(t+\eps)-\varphi(t)}{\eps}\ge m\ \ \forall t\in[t_1,t_2)\ \Rightarrow\ \varphi(t_2)-\varphi(t_1)\ge m(t_2-t_1),\\
&\liminf_{\eps\to0^-}\tfrac{\varphi(t+\eps)-\varphi(t)}{\eps}\le K\ \ \forall t\in(t_1,t_2]\ \Rightarrow\ \varphi(t_2)-\varphi(t_1)\le K(t_2-t_1).
\end{aligned}
\end{equation}

\begin{proof}[Proof of Theorem \ref{thm:masses}]
Fix $\mu\in(\underline\mu,\overline\mu)$. By the definitions of $\underline\mu$ and $\overline\mu$, there exist $\underline\lambda\in(a,b]$ with $D_+\Jn(\underline\lambda)<\frac\mu2$
and $\overline\lambda\in(b,c)$ with $D_-\Jn(\overline\lambda)>\frac\mu2$. In particular $a<\underline\lambda\le b<\overline\lambda<c$, so that $[\underline\lambda, \overline\lambda] \subset (a,c)$. Define the function $h_{\mu}: [\underline\lambda, \overline\lambda] \to \R$ as
\[
h_\mu(\lambda):=\Jn(\lambda)-\frac\mu2(\lambda-\underline\lambda).
\]
By Theorem \ref{thm:cont}, $h_\mu$ is continuous, hence it has a global minimum point $\tilde\lambda\in[\underline\lambda,\overline\lambda]$. 

Since $D_+\Jn(\underline{\lambda})<\frac{\mu}{2}$, by definition of the lower limit, there exists a sequence $\{\lambda_n\}_n\subset(\underline{\lambda},\overline{\lambda})$ with $\lambda_n\to\underline{\lambda}$ such that $\Jn(\lambda_n)-\Jn(\underline{\lambda})<\frac{\mu}{2}(\lambda_n-\underline{\lambda})$, that is, $h_{\mu}(\lambda_n)<h_{\mu}(\underline{\lambda})$. This shows that $\tilde{\lambda}\neq\underline{\lambda}$.

Since $D_-\Jn(\overline{\lambda})>\frac{\mu}{2}$, by definition of the lower limit, there exists $\delta\in(0,\overline{\lambda}-b)$ such that, for every $\varepsilon\in(-\delta,0)$,
\begin{equation*}
\frac{\Jn(\overline{\lambda}+\varepsilon)-\Jn(\overline{\lambda})}{\varepsilon}>\frac{\mu}{2}.
\end{equation*}
 
Multiplying by $\eps<0$, we get $h_\mu(\overline\lambda+\eps)<h_\mu(\overline\lambda)$, thus $\tilde\lambda\ne\overline\lambda$. Hence
$\tilde\lambda\in(\underline\lambda,\overline\lambda)\subset(a,c)$.

By minimality, $h_\mu(\tilde\lambda+\eps)\ge h_\mu(\tilde\lambda)$ for $|\eps|$ small, i.e.
$\Jn(\tilde\lambda+\eps)-\Jn(\tilde\lambda)\ge\frac\mu2\eps$. Dividing by $\eps>0$ and by $\eps<0$, we obtain
\begin{equation}\label{eq:minDini}
    \limsup_{\varepsilon \rightarrow0^-} \frac{\Jn(\tilde{\lambda}+\varepsilon)-\Jn(\tilde{\lambda})}{\varepsilon} \leq \frac{\mu}{2} \leq         \liminf_{\varepsilon \rightarrow 0^+} \frac{\Jn(\tilde{\lambda}+\varepsilon)-\Jn(\tilde{\lambda})}{\varepsilon}.
\end{equation}
As (H1$^{\mathrm{nod}}$) holds on $(a,c)$, a NAGS exists for $\tilde\lambda$, and Proposition \ref{prop:dini} together with \eqref{eq:minDini} gives
\begin{align*}
\frac{\mu}{2}
&\leq\liminf_{\varepsilon\to0^+}\frac{\Jn(\tilde{\lambda}+\varepsilon)-\Jn(\tilde{\lambda})}{\varepsilon}
\leq\limsup_{\varepsilon\to0^+}\frac{\Jn(\tilde{\lambda}+\varepsilon)-\Jn(\tilde{\lambda})}{\varepsilon}
\leq\frac12\inf Q^{\mathrm{nod}}(\tilde{\lambda})
\\
&\leq\frac12\sup Q^{\mathrm{nod}}(\tilde{\lambda})
\leq\liminf_{\varepsilon\to0^-}\frac{\Jn(\tilde{\lambda}+\varepsilon)-\Jn(\tilde{\lambda})}{\varepsilon}
\leq\limsup_{\varepsilon\to0^-}\frac{\Jn(\tilde{\lambda}+\varepsilon)-\Jn(\tilde{\lambda})}{\varepsilon}
\leq\frac{\mu}{2}.
\end{align*}
Therefore all these quantities are equal to $\frac\mu2$: so $\Jn$ is differentiable at
$\tilde\lambda$ with $(\Jn)'(\tilde\lambda)=\frac\mu2$, and $\Qn(\tilde\lambda)=\{\mu\}$, i.e.\ every NAGS for $\tilde\lambda$ has mass $\mu$. In particular $\mu\in\Mn$.
\end{proof}

\begin{proof}[Proof of Theorem \ref{thm:A0}]
Let
\[
\mu^*:=2\sup_{\lambda>0}D_-\Jn(\lambda)\in(0,+\infty],
\]
which is positive since, by Proposition \ref{prop:dini}, $D_-\Jn(\lambda)\ge\frac12\sup\Qn(\lambda)>0$ for every $\lambda>0$.

\emph{Step 1: $\Mn\subset(0,\mu^*]$.} Let $\mu\in\Qn(\lambda)$ for some $\lambda>0$. Then $\mu>0$, since NAGS are nonzero, and
$\mu\le2D_-\Jn(\lambda)\le\mu^*$ by Proposition \ref{prop:dini}.

\emph{Step 2: for every $b>0$, $\inf_{(0,b]}D_+\Jn=0$.} Assume by contradiction that there are $b>0$ and $m>0$ with $D_+\Jn\ge m$ on $(0,b]$. For
$0<\lambda'<\lambda\le b$, the first implication in \eqref{eq:dini} on $[\lambda',\lambda]$ gives $\Jn(\lambda)-\Jn(\lambda')\ge m(\lambda-\lambda')$. Letting $\lambda'\to0^+$ and using $\Jn\ge0$, we obtain
$\Jn(\lambda)\ge m\lambda$ for all $\lambda\in(0,b]$, so that $\liminf_{\lambda\to0^+}\Jn(\lambda)/\lambda\ge m>0$, which contradicts $(A_0^{\mathrm{nod}})$.

\emph{Step 3: $(0,\mu^*)\subset\Mn$.} Let $\mu\in(0,\mu^*)$. By definition of $\mu^*$, there exists $\overline\lambda>0$ such that
$2D_-\Jn(\overline\lambda)>\mu$. Fix $b\in(0,\overline\lambda)$ and apply Theorem \ref{thm:masses} with $a=0$ and $c=+\infty$: by Step 2,
$\underline\mu=2\inf_{(0,b]}D_+\Jn=0$, while $\overline\mu=2\sup_{(b,\infty)}D_-\Jn\ge2D_-\Jn(\overline\lambda)>\mu$. Hence $\mu\in(\underline\mu,\overline\mu)\subset\Mn$.

\emph{Step 4: $\mu^*\ge2\sup_{\lambda>0}\Jn(\lambda)/\lambda$.} We may assume $\mu^*<\infty$, so that $D_-\Jn\le\frac{\mu^*}2$ on
$(0,\infty)$. Recall that $(A_0^{\mathrm{nod}})$ implies $\Jn(0)=0$. For $0<\lambda'<\lambda$, the second implication in \eqref{eq:dini} on $[\lambda',\lambda]$ gives $\Jn(\lambda)-\Jn(\lambda')\le\frac{\mu^*}2(\lambda-\lambda')$, and letting $\lambda'\to0^+$ we get
$\Jn(\lambda)\le\frac{\mu^*}2\lambda$. The supremum is positive since $\Jn>0$ (Lemma \ref{lem:monotone}).

\emph{Step 5: the case $(A_\infty^{\mathrm{nod}})$.} If $(A_\infty^{\mathrm{nod}})$ holds, Step 4 gives $\mu^*\ge2\limsup_{\lambda\to\infty}\Jn(\lambda)/\lambda=+\infty$,
and Steps 1 and 3 give $\Mn=(0,+\infty)$.
\end{proof}

\begin{proof}[Proof of Theorem \ref{thm:Ainf}]
Let
\[
\mu_*:=2\inf_{\lambda>0}D_+\Jn(\lambda).
\]
By (H1$^{\mathrm{nod}}$) and Proposition \ref{prop:dini}, $0 \leq  \mu_* <\infty$.

\emph{Step 1: $\Mn\subset[\mu_*,\infty)$.} If $\mu\in\Qn(\lambda)$, Proposition \ref{prop:dini} gives $ \mu_* \leq 2 D_+\Jn(\lambda) \leq \mu$.

\emph{Step 2: for every $b>0$, $\sup_{(b,\infty)}D_-\Jn=+\infty$.} Assume by contradiction that there are $b>0$ and $K\ge0$ with $D_-\Jn\le K$ on $(b,\infty)$. For
$\lambda>b+1$, the second implication in \eqref{eq:dini} on $[b+1,\lambda]$ gives $\Jn(\lambda)\le\Jn(b+1)+K(\lambda-b-1)$. Hence $\limsup_{\lambda\to\infty}\Jn(\lambda)/\lambda\le K$,
which contradicts $(A_\infty^{\mathrm{nod}})$.

\emph{Step 3: $(\mu_*,\infty)\subset\Mn$.} Let $\mu>\mu_*$. By definition of $\mu_*$, there is $b>0$ with $2D_+\Jn(b)<\mu$. Apply
Theorem \ref{thm:masses} with $a=0$, this $b$, and $c=+\infty$: we have $\underline\mu=2\inf_{(0,b]}D_+\Jn\le2D_+\Jn(b)<\mu$, and $\overline\mu=2\sup_{(b,\infty)}D_-\Jn=+\infty$
by Step 2. Hence $\mu\in(\underline\mu,\overline\mu)\subset\Mn$.

\emph{Step 4: upper bound on $\mu_*$.} 
Since $D_+\Jn\ge\frac{\mu_*}2$ on $(0,\infty)$, the first implication in \eqref{eq:dini} on $[\lambda',\lambda]$ gives
$\Jn(\lambda)-\Jn(\lambda')\ge\frac{\mu_*}2(\lambda-\lambda')$ for $0<\lambda'<\lambda$. Letting $\lambda'\to0^+$, we obtain
$\Jn(\lambda)-\Jn(0)\ge\frac{\mu_*}2\lambda$ for every $\lambda>0$, which is the claimed bound.
\end{proof}

\begin{proof}[Proof of Corollary \ref{cor:all}]
By Theorem \ref{thm:A0}, $\Mn=(0,\infty)$; NAGS are sign-changing solutions by Proposition \ref{prop:critical}.
\end{proof}

%=====================================================================
\section{Continuity of the nodal level and existence of nodal action ground states}\label{sec:existence}
%==================================================

We first prove the continuity of $\Jn$, and then the existence of NAGS, that is, Theorem \ref{thm:existence}. Compactness comes from a different mechanism in each of its three cases: the decay of the nonlinearity at infinity under (f5); the radial symmetry under (f6), for radial NAGS; and, for autonomous nonlinearities in the whole space, a strict inequality between the nodal level and the sum of the one-sign levels, which gives compactness up to translations.

The continuity of $\Jn$ relies on the a priori bound \eqref{eq:F8}, and does not require any compactness assumption.

\begin{proposition}\label{prop:usc}
Assume (f1)--(f4). For every $\bar\lambda>0$, $\limsup_{\lambda\to\bar\lambda}\Jn(\lambda)\le\Jn(\bar\lambda)$. The same holds for $\Jn_r$.
\end{proposition}

\begin{proof}
Let $u\in\Nn_{\bar\lambda}$. By Corollary \ref{cor:proj} and Lemma \ref{lem:projcont},
\[
\Jn(\lambda)\le J_\lambda(\pi_\lambda(u))\longrightarrow J_{\bar\lambda}(\pi_{\bar\lambda}(u))=J_{\bar\lambda}(u)\qquad\text{as }\lambda\to\bar\lambda.
\]
Hence, $\limsup_{\lambda\to\bar\lambda}\Jn(\lambda)\le J_{\bar\lambda}(u)$, and the conclusion follows by taking the infimum over $u\in\Nn_{\bar\lambda}$.
\end{proof}

\begin{proof}[Proof of Theorem \ref{thm:cont}]
Let $\bar\lambda>0$. By
Proposition \ref{prop:usc}, it remains to prove that $$\Jn(\bar\lambda)\le\liminf_{\lambda\to\bar\lambda}\Jn(\lambda).$$
Let $\eps>0$ and let $\lambda>0$ be such that
$|\lambda-\bar\lambda|<\bar\lambda/\overline C$, where $\overline{C}$ is as in Proposition~\ref{prop:apriori}. Choose $u_\lambda\in\Nn_\lambda$ with $J_\lambda(u_\lambda)\le\Jn(\lambda)+\eps$. By Proposition
\ref{prop:fiber}-(4) applied in $\Nn_\lambda$, $J_\lambda(\pi_{\overline{\lambda}}(u_{\lambda}))\le J_\lambda(u_\lambda)$, and, by \eqref{eq:F8} applied in $\Nn_{\bar\lambda}$, $\bar\lambda\|\pi_{\overline{\lambda}}(u_{\lambda})\|_{L^2}^2\le\overline CJ_{\bar\lambda}(\pi_{\overline{\lambda}}(u_{\lambda}))$. Hence,
\[
J_{\bar\lambda}(\pi_{\overline{\lambda}}(u_{\lambda}))=J_\lambda(\pi_{\overline{\lambda}}(u_{\lambda}))+\frac{\bar\lambda-\lambda}2\|\pi_{\overline{\lambda}}(u_{\lambda})\|_{L^2}^2\le J_\lambda(u_\lambda)+\frac{|\bar\lambda-\lambda|}{2\bar\lambda}\,\overline C\,J_{\bar\lambda}(\pi_{\overline{\lambda}}(u_{\lambda})),
\]
and therefore,
\[
\Jn(\bar\lambda)\le J_{\bar\lambda}(\pi_{\overline{\lambda}}(u_{\lambda}))\le\Big(1-\frac{\overline C|\bar\lambda-\lambda|}{2\bar\lambda}\Big)^{-1}\big(\Jn(\lambda)+\eps\big).
\]
Letting $\lambda\to\bar\lambda$, we obtain $\Jn(\bar\lambda)\le\liminf_{\lambda\to\bar\lambda}\Jn(\lambda)+\eps$ for every $\eps>0$. The same proof applies in $X_r$, since $\pi_{\bar\lambda}$
preserves $X_r$.
\end{proof}

The following compactness property plays the role of condition (f7) of \cite{DGJO}:
\begin{enumerate}
\item[(f7)] if $\{u_n\}_n\subset X$ (resp.\ $\{u_n\}_n\subset X_r$) is such that $u_n\rightharpoonup u$ in $X$, then $F(u_n)\to F(u)$ and $f(u_n)u_n\to f(u)u$ in $L^s(\R^N)$.
\end{enumerate}
When (f7) holds, $\D(u_n)\to\D(u)$, $\G(u_n)\to\G(u)$ and, by Lemma \ref{lem:weaksigns}, $\G^\pm(u_n)\to\G^\pm(u)$, by \eqref{eq:HLS}.

\begin{lemma}\label{lem:F7}
Assume (f1)--(f2).
\begin{enumerate}[(1)]
\item If (f5) holds, then (f7) holds in $X$.
\item If $N\ge2$, then (f7) holds in $X_r$.
\end{enumerate}
\end{lemma}

\begin{proof}
Let $h(s):=|s|^{q_1}+|s|^{q_2}$, so that $|F(x,s)|+|f(x,s)s|\le2a_1h(s)$ by (f2).

(1) The decay assumption (f5) allows us to reduce the problem to a bounded domain, as in \cite[Lemma 3.1]{DGJO}. Let $u_n\rightharpoonup u$ in $X$, so
that $M:=\sup_n\|u_n\|+\|u\|<+\infty$, and let $\tilde h(s):=|s|^{p_1}+|s|^{p_2}$. By (f5), $|F(x,s)|+|f(x,s)s|\le2r(x)\tilde h(s)$ for a.e.\ $|x|\ge R_0$ and all
$s \in \R$. Given $\eps>0$, choose $R\ge R_0$ with $|r(x)|\le\eps$ for a.e.\ $|x|\ge R$. Since $sp_1,sp_2\in(2,2^*)$, the Sobolev embeddings give
\[
\|F(u_n)\|_{L^s(\{|x|\ge R\})}+\|F(u)\|_{L^s(\{|x|\ge R\})}\le2\eps\big(\|u_n\|_{L^{sp_1}}^{p_1}+\|u_n\|_{L^{sp_2}}^{p_2}+\|u\|_{L^{sp_1}}^{p_1}+\|u\|_{L^{sp_2}}^{p_2}\big)\le C_M\eps,
\]
with $C_M$ independent of $n$ and $\eps$. On the ball $B_R$, $u_n\to u$ in $L^{sq_1}(B_R)\cap L^{sq_2}(B_R)$ by the compact embedding of $H^1(B_R)$, since
$sq_i<2^*$, and the continuity of the Nemytskii operator $v\mapsto F(v)$ from $L^{sq_1}(B_R)\cap L^{sq_2}(B_R)$ into $L^s(B_R)$ (Lemma \ref{lem:nemytskii}) gives
$F(u_n)\to F(u)$ in $L^s(B_R)$. Hence, $$\limsup_n\|F(u_n)-F(u)\|_{L^s}\le C_M\eps \quad \text{for every } \varepsilon > 0,$$
that is, $F(u_n)\to F(u)$ in $L^s(\R^N)$. The same
argument applies to $f(u_n)u_n$.

(2) If $u_n\rightharpoonup u$ in $X_r$, then $u_n\to u$ in $L^q(\R^N)$ for every $q\in(2,2^*)$, by the compactness lemma of Strauss \cite{Str}, \cite[Corollary 1.26]{W}. As
$sq_1,sq_2\in(2,2^*)$, the continuity of the Nemytskii operators from $L^{sq_1}(\R^N)\cap L^{sq_2}(\R^N)$ into $L^s(\R^N)$ (Lemma \ref{lem:nemytskii}) gives (f7).
\end{proof}

\begin{lemma}\label{lem:bounded}
Assume (f1)--(f4). Let $K\subset(0,+\infty)$ be compact, $C>0$, $\lambda_n\in K$ and $u_n\in\Nn_{\lambda_n}$ with $J_{\lambda_n}(u_n)\le C$. Then $\|u_n\|^2\le\overline CC/m_K$, where
$m_K=\min\{1,\min K\}$.
\end{lemma}

\begin{proof}
By \eqref{eq:normeq} and \eqref{eq:F8}, $m_K\|u_n\|^2\le\|u_n\|_{\lambda_n}^2\le\overline CJ_{\lambda_n}(u_n)\le\overline CC$.
\end{proof}

In particular, minimizing sequences are bounded: this only uses \eqref{eq:AR}, which always holds with $\rho=2$.

The following lemma replaces \cite[Lemmas 4.1 and 4.3]{N}. In the local case, the proof relies on Fatou's lemma applied to pointwise nonnegative
integrands. For the nonlocal term no such pointwise inequality is available, and we use instead (f7) and the maximality of $(1,1)$ on the fibers.

\begin{lemma}\label{lem:weaklimit}
Assume (f1)--(f4) and that (f7) holds in $X$ (resp.\ in $X_r$). Let $\lambda_n\to\bar\lambda>0$ and $u_n\in\Nn_{\lambda_n}$ (resp.\ $u_n\in\Nn_{\lambda_n}\cap X_r$) be such that $u_n\rightharpoonup u$ in $X$.
Then $u^+\ne0$, $u^-\ne0$ and
\begin{equation}\label{eq:liminf}
\Jn(\bar\lambda)\le J_{\bar\lambda}(\pi_{\bar\lambda}(u))\le\liminf_{n\to\infty}J_{\lambda_n}(u_n)\qquad(\text{resp.\ }\Jn_r(\bar\lambda)\le J_{\bar\lambda}(\pi_{\bar\lambda}(u))\le\liminf_{n\to\infty}J_{\lambda_n}(u_n)).
\end{equation}
If moreover $\liminf_nJ_{\lambda_n}(u_n)\le\Jn(\bar\lambda)$ (resp.\ $\le\Jn_r(\bar\lambda)$), then, up to a subsequence, $u_n\to u$ in $X$, and $u$ is a NAGS (resp.\ a radial
NAGS) for $\bar\lambda$.
\end{lemma}

\begin{proof}
\emph{Step 1: non-vanishing of the parts.} Since $u_n\rightharpoonup u$ in $X$, the sequence $\{u_n\}_n$ is bounded in $X$, say $\|u_n\|\le M$, and,
since $\lambda_n\to\bar\lambda>0$, $\{\lambda_n\}_n$ lies in a compact set $K\subset(0,+\infty)$. By Lemma \ref{lem:weaksigns}, $u_n^\pm\rightharpoonup u^\pm$ in $X$. By (f7),
applied to $\{u_n\}_n$ and to $\{u_n^+\}_n$, $F(u_n)\to F(u)$ and $f(u_n^+)u_n^+\to f(u^+)u^+$ in $L^s(\R^N)$, so that $\G^+(u_n)\to\G^+(u)$ by \eqref{eq:HLS}. By
Proposition \ref{prop:apriori}-(2), $\G^+(u_n)\ge m_Kr_{K,M}^2$ for every $n$, hence $\G^+(u)\ge m_Kr_{K,M}^2>0$ and $u^+\ne0$. Similarly, $u^-\ne0$.

\emph{Step 2: passage to the limit on the fibers.} Let $\ell:=\liminf_nJ_{\lambda_n}(u_n)$, which is finite since $\{u_n\}_n$ is bounded in $X$. Passing to a subsequence, still denoted $\{u_n\}_n$, we may
assume that $J_{\lambda_n}(u_n)\to\ell$. Passing to further subsequences, which changes neither this limit nor the weak limit $u$, we may also assume that
the following limits exist
\[
\delta^\pm:=\lim_{n\to\infty}\|u_n^\pm-u^\pm\|_{\bar\lambda}^2\ge0.
\]
The numbers $\delta^\pm$ measure the loss of compactness of the positive and negative parts: $\delta^\pm=0$ if and only if $u_n^\pm\to u^\pm$ in $X$. Since
$\|\cdot\|_{\bar\lambda}$ is a Hilbert norm equivalent to $\|\cdot\|$, by \eqref{eq:normeq}, the weak convergence $u_n^\pm\rightharpoonup u^\pm$ also holds in the Hilbert space
$(X,(\cdot,\cdot)_{\bar\lambda})$, and therefore
\[
\|u_n^\pm\|_{\bar\lambda}^2=\|u^\pm\|_{\bar\lambda}^2+\|u_n^\pm-u^\pm\|_{\bar\lambda}^2+2\big(u_n^\pm-u^\pm,u^\pm\big)_{\bar\lambda}\longrightarrow\|u^\pm\|_{\bar\lambda}^2+\delta^\pm.
\]
Moreover, $\|u_n^\pm\|_{\lambda_n}^2-\|u_n^\pm\|_{\bar\lambda}^2=(\lambda_n-\bar\lambda)\|u_n^\pm\|_{L^2}^2\to0$, since $\{u_n\}_n$ is bounded in $L^2(\R^N)$, so that
\begin{equation}\label{eq:normdefect}
\|u_n^\pm\|_{\lambda_n}^2\longrightarrow\|u^\pm\|_{\bar\lambda}^2+\delta^\pm.
\end{equation}
Fix $(t,s)\in\Sigma$. By (f7), applied to $\{tu_n^+\}_n$ and $\{su_n^-\}_n$, and by Lemma \ref{lem:decomp},
\[
F(tu_n^++su_n^-)=F(tu_n^+)+F(su_n^-)\longrightarrow F(tu^+)+F(su^-)=F(tu^++su^-)\qquad\text{in }L^s(\R^N),
\]
hence $\D(tu_n^++su_n^-)\to\D(tu^++su^-)$ by \eqref{eq:HLS}. For $(t,s)\in\Sigma$, Proposition
\ref{prop:fiber}-(4) gives
\[
\ell=\lim_{n\to\infty}J_{\lambda_n}(u_n)\ge \lim_{n \to \infty} J_{\lambda_n}(tu_n^+ + su_n^-) = J_{\bar\lambda}(tu^++su^-)+\frac12\big(t^2\delta^++s^2\delta^-\big).
\]
Since $u^\pm\ne0$ by Step 1, Corollary \ref{cor:proj} provides $(\bar t,\bar s):=(t_{\bar\lambda}(u),s_{\bar\lambda}(u))\in(0,+\infty)^2$ with
$\bar tu^++\bar su^-\in\Nn_{\bar\lambda}$. With this choice of $(t,s)$, we obtain
\begin{equation}\label{eq:ellproj}
\ell\ge J_{\bar\lambda}(\bar t u^+ + \bar s u^-)+\frac12\big(\bar t^2\delta^++\bar s^2\delta^-\big)\ge\Jn(\bar\lambda)+\frac12\big(\bar t^2\delta^++\bar s^2\delta^-\big),
\end{equation}
which proves \eqref{eq:liminf}, since $\delta^\pm\ge0$. In the radial case, $ \bar t u^+ + \bar s u^- \in\Nn_{\bar\lambda}\cap X_r$, and $\Jn(\bar\lambda)$ can be replaced by $\Jn_r(\bar\lambda)$.

\emph{Step 3: strong convergence.} Assume now that $\ell\le\Jn(\bar\lambda)$ (resp.\ $\ell\le\Jn_r(\bar\lambda)$). Since $\bar t,\bar s>0$, \eqref{eq:ellproj} forces
$\delta^+=\delta^-=0$, that is, $u_n^\pm\to u^\pm$ in $X$, and therefore $u_n=u_n^++u_n^-\to u$ in $X$. As in Step 1, $\G^\pm(u_n)\to\G^\pm(u)$ and, by
\eqref{eq:normdefect}, $\|u_n^\pm\|_{\lambda_n}^2\to\|u^\pm\|_{\bar\lambda}^2$, so that
\[
0=J'_{\lambda_n}(u_n)[u_n^\pm]=\|u_n^\pm\|_{\lambda_n}^2-\G^\pm(u_n)\longrightarrow\|u^\pm\|_{\bar\lambda}^2-\G^\pm(u)=J'_{\bar\lambda}(u)[u^\pm].
\]
Since $u^\pm\ne0$, this means that $u\in\Nn_{\bar\lambda}$ (resp.\ $u\in\Nn_{\bar\lambda}\cap X_r$). Finally, $J_{\bar\lambda}(u)=\lim_nJ_{\lambda_n}(u_n)=\ell$, so that $u$ is a NAGS (resp.\ a radial NAGS) for $\bar\lambda$.
\end{proof}

We are now in a position to prove the existence of NAGS.
\begin{proof}[Proof of Theorem \ref{thm:existence}-(1) and (2)]
Assume (f5) (resp.\ (f6)). Let $\lambda>0$ and $\{u_n\}_n\subset\Nn_\lambda$ (resp.\ $\{u_n\}_n\subset\Nn_\lambda\cap X_r$) be such that $J_\lambda(u_n)\to\Jn(\lambda)$ (resp.\
$J_\lambda(u_n)\to\Jn_r(\lambda)$). By Lemma \ref{lem:bounded}, $\{u_n\}_n$ is bounded and, up to a subsequence, $u_n\rightharpoonup u$ in $X$ (resp.\ in $X_r$). By Lemma \ref{lem:F7},
(f7) holds in $X$ (resp.\ in $X_r$), and Lemma \ref{lem:weaklimit}, with $\lambda_n=\lambda$, shows that $u_n\to u$ and that $u$ is a NAGS (resp.\ a radial NAGS) for
$\lambda$. By Proposition \ref{prop:critical}, $u$ is a sign-changing solution of \eqref{eq:EL}.
\end{proof}

We now assume that $f$ does not depend on $x$, and we prove Theorem \ref{thm:existence}-(3). A minimizing sequence may then fail to be compact, even up to
translations, since the positive and the negative parts may concentrate at two points whose distance tends to $+\infty$. For $\lambda>0$, we set
\[
\J^\pm(\lambda):=\inf\Big\{\max_{\tau\ge0}J_\lambda(\tau v):\ v\in X\setminus\{0\},\ \pm v\ge0\Big\}.
\]
We follow the strategy of \cite{GVS} for pure powers: we prove that $\Jn(\lambda)<\J^+(\lambda)+\J^-(\lambda)$, and that this inequality prevents the two parts from
separating. See also the proof of \cite[Theorem 1.4]{Xia} for even nonlinearities. In a symmetric setting, and for the energy at prescribed mass, a strict
inequality of this type is proved in \cite[Proposition 3.1]{XZ}. The
exponential decay of all solutions is proved in \cite[Theorem 1.2]{Xia} for
$N\ge2$. We include a short proof for the one-sign minimizers, valid for $N\ge1$.

\begin{lemma}\label{lem:onesign}
Assume that $f$ does not depend on $x$ and that (f1)--(f4) hold. Let $\lambda>0$. Then, $\J^+(\lambda)>0$ and there exists a radial and radially non-increasing
function $U\in X\setminus\{0\}$, $U\ge0$, such that $J_\lambda(U)=\max_{\tau\ge0}J_\lambda(\tau U)=\J^+(\lambda)$. Moreover, $U$ is a weak solution of \eqref{eq:ELaut}, and
there exist $C,R_0>0$ such that $U(x)\le Ce^{-\frac{\sqrt\lambda}2|x|}$ for $|x|\ge R_0$. The same holds for $\J^-(\lambda)$, with a function $V\le0$ such that $-V$ is radially
non-increasing.
\end{lemma}

\begin{proof}
Replacing $f$ by $s\mapsto-f(-s)$, it is enough to consider $\J^+(\lambda)$.

\emph{Step 1: one-sign fibers.} Let $v\in X\setminus\{0\}$, $v\ge0$. As in the proof of Proposition \ref{prop:fiber}, $T\mapsto J_\lambda(\sqrt T\,v)$ is strictly concave on
$[0,+\infty)$, tends to $-\infty$ as $T\to+\infty$, and is positive for $T>0$ small. Hence, $\tau\mapsto J_\lambda(\tau v)$ has a unique maximum point $\tau(v)>0$, and
$\tau(v)=1$ if and only if $\|v\|_\lambda^2=\G(v)$. In this case, the proof of Proposition \ref{prop:apriori} gives $\|v\|_\lambda^2\le\overline CJ_\lambda(v)$ and
$\|v\|_\lambda\ge\alpha_0$, with $\alpha_0>0$ independent of $v$. In particular, $\J^+(\lambda)>0$.

\emph{Step 2: existence.} Let $v\ge0$ and let $v^*$ be its symmetric decreasing rearrangement. Then, $\|v^*\|_\lambda\le\|v\|_\lambda$ and, since $F$ is continuous and increasing on
$[0,+\infty)$ with $F(0)=0$, $F(\tau v)^*=F(\tau v^*)$. By the Riesz rearrangement inequality \cite[Theorem 3.7]{LL}, $\D(\tau v^*)\ge\D(\tau v)$, so that
$J_\lambda(\tau v^*)\le J_\lambda(\tau v)$ for every $\tau\ge0$. Hence, there exists a minimizing sequence $\{v_n\}_n$ for $\J^+(\lambda)$ made of radially non-increasing functions
and, multiplying $v_n$ by $\tau(v_n)$, we may assume that $\tau(v_n)=1$. By Step 1, $\{v_n\}_n$ is bounded in $X$ and, up to a subsequence, $v_n\rightharpoonup U$ in $X$ and a.e.,
where $U\ge0$ is radially non-increasing. Since a radially non-increasing function $v$ satisfies $v(x)\le C_N|x|^{-N/2}\|v\|_{L^2}$, for $p > 2$, we have
\begin{equation*}
    \int_{|x|\ge R}v_n^p\dd x \to 0, \quad\text{as } R\to +\infty, \quad \text{uniformly in } n,
\end{equation*}
and, then, $v_n\to U$ in $L^p(\R^N)$ for every $p\in(2,2^*)$. By Lemma \ref{lem:nemytskii}, $\D(\tau v_n)\to\D(\tau U)$ for
every $\tau\ge0$, and $\G(U)=\lim_n\G(v_n)=\lim_n\|v_n\|_\lambda^2\ge\alpha_0^2$, so that $U\ne0$. Moreover, for every $\tau\ge0$,
$J_\lambda(\tau U)\le\liminf_nJ_\lambda(\tau v_n)\le\liminf_nJ_\lambda(v_n)=\J^+(\lambda)$. Hence $\max_{\tau\ge0}J_\lambda(\tau U)=\J^+(\lambda)$ and, multiplying $U$ by $\tau(U)$, we may
assume that $\tau(U)=1$.

\emph{Step 3: equation.} For $w\in X$, let $J_{\lambda,+}(w):=\frac12\|w\|_\lambda^2-\frac12\D(w^+)$. Since $f(0)=0$, the function $f_+(s):=f(s^+)$ satisfies (f1)--(f2), and its primitive is $s\mapsto F(s^+)$.
Hence, $J_{\lambda,+}$ is the action functional associated with $f_+$ and, by Proposition \ref{prop:C1}, it is of class $\mathcal C^1$, with
\[
J_{\lambda,+}'(w)[\varphi]=(w,\varphi)_\lambda-\int_{\R^N}(I_\alpha*F(w^+))f(w^+)\varphi\dd x\qquad(w,\varphi\in X).
\]
If $w\in X$ and $w^+\ne0$, then $J_{\lambda,+}(\tau w)\ge J_\lambda(\tau w^+)$, and, as in Step 1, $\tau\mapsto J_{\lambda,+}(\tau w)$ has a unique
maximum point $\tau_+(w)>0$. Hence, $J_{\lambda,+}(\tau_+(w)w)\ge\J^+(\lambda)=J_{\lambda,+}(U)$. Let $\varphi\in X$ and, for $\eps>0$ small, $\tau_\eps:=\tau_+(U+\eps\varphi)$. We claim that $\tau_\eps\to\tau_+(U)=1$ as $\eps\to0^+$. Set $w_\eps:=U+\eps\varphi$. Since $w_\eps\to U$ in $X$, we have $\D(w_\eps^+)\to\D(U)>0$ and, by Lemma \ref{lem:F6}-(6), for $\tau\ge1$,
\[
J_{\lambda,+}(\tau w_\eps)\le\frac{\tau^2}2\|w_\eps\|_\lambda^2-\frac{\tau^{2\rho}}2\D(w_\eps^+).
\]
As $J_{\lambda,+}(\tau_\eps w_\eps)\ge J_{\lambda,+}(0)=0$ and $\rho\ge2$, $\tau_\eps$ is bounded for $\eps$ small. If $\tau_{\eps_k}\to\bar\tau$ along a sequence $\eps_k\to0^+$, then, letting $k\to\infty$ in $J_{\lambda,+}(\tau_{\eps_k}w_{\eps_k})\ge J_{\lambda,+}(\tau w_{\eps_k})$, we get $J_{\lambda,+}(\bar\tau U)\ge J_{\lambda,+}(\tau U)$ for every $\tau\ge0$, so that $\bar\tau=\tau_+(U)=1$, and the claim follows. Since $J_{\lambda,+}(\tau_\eps U)\le J_{\lambda,+}(U)$, there is $\theta_\eps\in(0,1)$ such that
\[
0\le\frac{J_{\lambda,+}(\tau_\eps(U+\eps\varphi))-J_{\lambda,+}(\tau_\eps U)}\eps=\tau_\eps J_{\lambda,+}'\big(\tau_\eps(U+\theta_\eps\eps\varphi)\big)[\varphi]\longrightarrow J_{\lambda,+}'(U)[\varphi].
\]
Replacing $\varphi$ by $-\varphi$, we obtain $J_{\lambda,+}'(U)[\varphi]=0$ for every $\varphi\in X$, that is, $J_{\lambda,+}'(U)=0$, and, since $U\ge0$, $U$ is a weak solution of \eqref{eq:ELaut}.

\emph{Step 4: decay.} We have $U(x)\le C|x|^{-N/2}$, and $F(U)\in L^1(\R^N)$, since $2<q_1\le q_2<2^*$. For $|x|\ge2$, we split the integral which defines $(I_\alpha*F(U))(x)$ into
$\{|x-y|<1\}$, where $|y|\ge1$ and $F(U)$ is bounded, and $\{|x-y|\ge1\}$, where $I_\alpha(x-y)\le A_\alpha$. Hence, $I_\alpha*F(U)$ is bounded on $\{|x|\ge2\}$. Since $U(x)\to0$ as
$|x|\to\infty$ and $f(s)=o(s)$ as $s\to0^+$, because $q_1>2$, there is $R_0\ge2$ such that $(I_\alpha*F(U))f(U)\le\frac{3\lambda}4U$ for $|x|\ge R_0$. Hence, $-\Delta U+\frac\lambda4U\le0$ weakly in
$\{|x|>R_0\}$. The function $\phi(x):=U(R_0)e^{-\frac{\sqrt\lambda}2(|x|-R_0)}$ satisfies $-\Delta\phi+\frac\lambda4\phi\ge0$ there and, testing with $(U-\phi)^+$, which belongs to
$H^1_0(\{|x|>R_0\})$, we obtain $U\le\phi$ in $\{|x|>R_0\}$.
\end{proof}

\begin{lemma}\label{lem:strict}
Assume that $f$ does not depend on $x$ and that (f1)--(f4) hold. Then, we have $\Jn(\lambda)<\J^+(\lambda)+\J^-(\lambda)$ for every $\lambda>0$.
\end{lemma}

\begin{proof}
Let $U$ and $V$ be given by Lemma \ref{lem:onesign}, $\chi\in\mathcal C^\infty_c(B_2)$ with $0\le\chi\le1$ and $\chi=1$ on $B_1$, and $e\in\R^N$ with $|e|=1$. For $R\ge R_0$, let
$U_R:=\chi(\cdot/R)U$, $V_R:=(\chi(\cdot/R)V)(\cdot-6Re)$ and $w_R:=U_R+V_R$, so that $w_R^+=U_R$ and $w_R^-=V_R$. We denote by $C,c>0$ constants independent of $R$. Testing the equation of $U$ with $\chi(\cdot/R)^2U$ gives
\[
\|U_R\|_\lambda^2=\int_{\R^N}(I_\alpha*F(U))f(U)U\chi(\tfrac xR)^2\dd x+\frac1{R^2}\int_{\R^N}U^2|\nabla\chi(\tfrac xR)|^2\dd x\le\|U\|_\lambda^2+Ce^{-cR}.
\]
Moreover, for every $T_0>0$ and all $t\in[0,T_0]$, $$\D(tU)-\D(tU_R)=B(F(tU)-F(tU_R),F(tU)+F(tU_R))\le C\|F(tU)\|_{L^s(\{|x|\ge R\})}\le Ce^{-cR},$$ 
with $C$ depending on $T_0$. Hence,
$J_\lambda(tU_R)\le J_\lambda(tU)+Ce^{-cR}\le\J^+(\lambda)+Ce^{-cR}$ for $t\in[0,T_0]$, and similarly for $V_R$.

Let $(t_R,s_R):=(t_\lambda(w_R),s_\lambda(w_R))$, so that $\pi_\lambda(w_R)=t_RU_R+s_RV_R\in\Nn_\lambda$. Since $U_R\to U$ in $X$ and $\D(U)>0$, Lemma \ref{lem:F6}-(6) shows that
$\max_{\tau\ge0}J_\lambda(\tau U_R)$ is bounded, and similarly for $V_R$. By Lemma \ref{lem:decomp}, $J_\lambda(\pi_\lambda(w_R))\le J_\lambda(t_RU_R)+J_\lambda(s_RV_R)\le C$, so that $\{\pi_\lambda(w_R)\}_R$ is bounded in $X$ by \eqref{eq:F8}. By Proposition
\ref{prop:apriori}-(2), $t_R\|U_R\|$ and $s_R\|V_R\|$ are bounded from below by a positive constant. Hence, $t_R,s_R\in[\delta_0,T_0]$ for some $0<\delta_0<T_0$ independent of $R$. Finally, if
$x\in\mathrm{supp}\,U_R$ and $y\in\mathrm{supp}\,V_R$, then $|x-y|\le10R$, so that
\[
B\big(F(t_RU_R),F(s_RV_R)\big)\ge\frac{A_\alpha}{(10R)^{N-\alpha}}\int_{B_{R_0}}F(\delta_0U)\dd x\int_{B_{R_0}}F(\delta_0V)\dd x\ge cR^{-(N-\alpha)},
\]
where, increasing $R_0$ if necessary, the integrals are positive. By Lemma \ref{lem:decomp},
\begin{align*}
\Jn(\lambda)\le J_\lambda(\pi_\lambda(w_R))&=J_\lambda(t_RU_R)+J_\lambda(s_RV_R)-B\big(F(t_RU_R),F(s_RV_R)\big)\\
&\le\J^+(\lambda)+\J^-(\lambda)+Ce^{-cR}-cR^{-(N-\alpha)},
\end{align*}
and the conclusion follows by taking $R$ large.
\end{proof}

\begin{lemma}\label{lem:PS}
Assume that $f$ does not depend on $x$ and that (f1)--(f4) hold. Let $\lambda>0$ and $\{u_n\}_n\subset\Nn_\lambda$ be such that $J_\lambda(u_n)\to\Jn(\lambda)$. Then, up to a subsequence, there exists
$\{v_n\}_n\subset X$ such that $\|v_n-u_n\|\to0$ and $J'_\lambda(v_n)\to0$ in $X'$.
\end{lemma}

\begin{proof}
By Lemma \ref{lem:bounded}, $\{u_n\}_n$ is bounded in $X$. By Proposition \ref{prop:apriori}-(2), $\G^\pm(u_n)$ is bounded from below by a positive constant, so that, by \eqref{eq:HLS} and \eqref{eq:Ls}, $u_n^\pm$ does not tend
to $0$ in the space $L^{sq_1}(\R^N)\cap L^{sq_2}(\R^N)$ along any subsequence. By Lions' lemma \cite[Lemma 1.21]{W}, there exist $m_0>0$ and $y_n^\pm\in\R^N$ such that, for $n$ large,
\begin{equation}\label{eq:nonvanishing}
\int_{B_1(y_n^\pm)}|u_n^\pm|^2\dd x\ge m_0.
\end{equation}

Let $D:=[\frac12,\frac32]^2$, $P_0:=(1,1)$, $\gamma_n(T,S):=\sqrt T\,u_n^++\sqrt S\,u_n^-$ and $g_n(T,S):=F(\sqrt T\,u_n^+)+F(\sqrt S\,u_n^-)$.

\emph{Step 1: uniform drop of the action.} We claim that, for every $r\in(0,\frac12)$, there exists $\eta_r>0$ such that, for $n$ large,
\begin{equation}\label{eq:drop}
J_\lambda(\gamma_n(P))\le J_\lambda(u_n)-\eta_r\qquad\text{for all }P\in D\text{ with }|P-P_0|\ge r.
\end{equation}
By the identity in the proof of Lemma \ref{lem:riesz}-(2), used as in the proof of Proposition \ref{prop:fiber}-(1) with $\theta=\frac12$,
\[
J_\lambda(u_n)\ge J_\lambda\big(\gamma_n(\tfrac{P+P_0}2)\big)\ge\frac12J_\lambda(\gamma_n(P))+\frac12J_\lambda(u_n)+\frac18\Q\big(g_n(P)-g_n(P_0)\big),
\]
that is, $J_\lambda(\gamma_n(P))\le J_\lambda(u_n)-\frac14\Q(g_n(P)-g_n(P_0))$. If \eqref{eq:drop} fails, then, up to a subsequence, there are $P_n\in D$ with $|P_n-P_0|\ge r$,
$P_n\to P=(T,S)$ and $\Q(g_n(P_n)-g_n(P_0))\to0$. Assume that $T\ne1$; otherwise $S\ne1$, and we argue with $y_n^-$. Up to a subsequence, $u_n(\cdot+y_n^+)\rightharpoonup w$ in $X$ and a.e., and
$w^+\ne0$ by \eqref{eq:nonvanishing}. The functions $(g_n(P_n)-g_n(P_0))(\cdot+y_n^+)$ are bounded in $L^s(\R^N)$ and converge a.e., hence weakly in $L^s(\R^N)$, to
$h:=F(\sqrt T\,w^+)-F(w^+)+F(\sqrt S\,w^-)-F(w^-)$, and $h\ne0$ on $\{w>0\}$. As $\Q$ is convex and continuous on $L^s(\R^N)$, and invariant under translations,
$0<\Q(h)\le\liminf_n\Q(g_n(P_n)-g_n(P_0))=0$, a contradiction.

\emph{Step 2: deformation.} Assume by contradiction that the statement is false. Then, up to a subsequence, there exist $\delta,\kappa>0$ such that $\|J'_\lambda(v)\|\ge\kappa$ for every $n$ and every
$v\in X$ with $\|v-u_n\|\le3\delta$, and we may assume that $\delta^2<\frac{m_0}2$. If $P\in D$, $\|v-\gamma_n(P)\|\le\delta$ and $v^+=0$, then $\gamma_n(P)^+\le|v-\gamma_n(P)|$ a.e., so
that $\frac{m_0}2\le\|\gamma_n(P)^+\|_{L^2}^2\le\delta^2$, a contradiction. Hence, $v^+\ne0$ and, similarly, $v^-\ne0$ whenever $\|v-\gamma_n(P)\|\le\delta$ for some $P\in D$. Let $r\in(0,\frac12)$ be such that
$\|\gamma_n(P)-u_n\|\le\delta$ for all $n$ and all $P\in D$ with $|P-P_0|\le r$, let $\eta_r$ be given by \eqref{eq:drop}, and let $0<\eps<\min\{\frac{\eta_r}4,\frac{\kappa\delta}8\}$. We fix $n$ such
that \eqref{eq:drop} holds and $J_\lambda(u_n)\le\Jn(\lambda)+\eps$. We apply \cite[Lemma 2.3]{W} at the level $c:=\Jn(\lambda)$ on the closed ball of center $u_n$ and radius $\delta$, as in the proof
of Proposition \ref{prop:critical}, and we obtain a map $\eta$ with the properties (i)--(iv) listed there. Let $\gamma:=\eta(1,\gamma_n(\cdot))$ on $D$. If $|P-P_0|\le r$, then
$J_\lambda(\gamma_n(P))\le J_\lambda(u_n)\le c+\eps$ and (ii) gives $J_\lambda(\gamma(P))\le c-\eps$. If $|P-P_0|\ge r$, then (iv) and \eqref{eq:drop} give
$J_\lambda(\gamma(P))\le c+\eps-\eta_r<c-3\eps$. Hence, $\max_DJ_\lambda\circ\gamma<c$. Moreover, $J_\lambda\circ\gamma_n<c-2\eps$ on $\partial D$, so that $\gamma=\gamma_n$ on $\partial D$ by
(i). Step 2 of the proof of Proposition \ref{prop:critical}, which only uses that $u_n\in\Nn_\lambda$, then provides $P\in D$ with $\gamma(P)\in\Nn_\lambda$, which contradicts
$J_\lambda(\gamma(P))<c=\Jn(\lambda)$.
\end{proof}

\begin{lemma}\label{lem:transl}
Assume that $f$ does not depend on $x$ and that (f1)--(f4) hold. Let $\lambda_n\to\lambda>0$, $u_n\in\Nn_{\lambda_n}$ and $v_n\in X$ be such that $J_{\lambda_n}(u_n)\to\Jn(\lambda)$, $\|v_n-u_n\|\to0$ and
$J'_{\lambda_n}(v_n)\to0$ in $X'$. Then, there exists $\{x_n\}_n\subset\R^N$ such that, up to a subsequence, $u_n(\cdot+x_n)\to u$ in $X$, where $u$ is a NAGS for $\lambda$.
\end{lemma}

\begin{proof}
As in the proof of Lemma \ref{lem:PS}, $\{u_n\}_n$ is bounded in $X$ and \eqref{eq:nonvanishing} holds.

\emph{Step 1: the two parts do not separate.} We claim that there exist $R>0$ and $x_n\in\R^N$ such that, up to a subsequence,
\begin{equation}\label{eq:together}
\inf_n\min\Big\{\int_{B_R(x_n)}|u_n^+|^2\dd x,\int_{B_R(x_n)}|u_n^-|^2\dd x\Big\}>0.
\end{equation}
Otherwise, for every $R>0$,
\begin{equation*}
\eps_n(R):=\sup_{x\in\R^N}\min\big\{\|u_n^+\|_{L^2(B_R(x))},\|u_n^-\|_{L^2(B_R(x))}\big\}\longrightarrow0.
\end{equation*}
Let $T_0>0$. We first show that $B(F(tu_n^+),F(su_n^-))\to0$, uniformly for $t,s\in[0,T_0]$. Since $F$ is monotone on each side of $0$, we may take $t=s=T_0$. We set $p_n:=F(T_0u_n^+)$ and
$h_n:=F(T_0u_n^-)$, which are bounded in $L^1(\R^N)$, as $2<q_1\le q_2<2^*$. Let $\varrho\ge1$. The contribution of $\{|x-y|\ge\varrho\}$ to $B(p_n,h_n)$ is at most
$C\varrho^{-(N-\alpha)}$. For the contribution of $\{|x-y|<\varrho\}$, let $\{Q_k\}_k$ be the cubes of side $1$ with vertices in $\Z^N$, and let $B_k$ be the ball with the same center as $Q_k$
and radius $\varrho+N$. By \eqref{eq:HLS}, this contribution is at most $C\sum_k\|p_n\|_{L^s(B_k)}\|h_n\|_{L^s(B_k)}$. By (f2) and by interpolation between $L^2(B_k)$ and $H^1(B_k)$, there is
$\sigma\in(0,1]$ such that, with $C$ depending on $\varrho$ but not on $n$ and $k$,
\[
\|p_n\|_{L^s(B_k)}\le C\|u_n^+\|_{L^2(B_k)}^\sigma\|u_n\|_{H^1(B_k)},\qquad\|h_n\|_{L^s(B_k)}\le C\|u_n^-\|_{L^2(B_k)}^\sigma\|u_n\|_{H^1(B_k)},
\]
where we used that $sq_i\in(2,2^*)$, that $q_i>2$ and that $\{u_n\}_n$ is bounded. Hence, each term of the sum is at most $C\eps_n(\varrho+N)^\sigma\|u_n\|_{H^1(B_k)}^2$ and, since the balls $B_k$ have
finite overlap, the sum is at most $C\eps_n(\varrho+N)^\sigma\|u_n\|^2$. Letting $n\to\infty$ and then $\varrho\to+\infty$ gives the claim.

Let $t_n,s_n>0$ be the maximum points of $\tau\mapsto J_\lambda(\tau u_n^+)$ and $\tau\mapsto J_\lambda(\tau u_n^-)$. By \eqref{eq:nonvanishing} and Fatou's lemma, $\D(u_n^\pm)$ is bounded from below by a
positive constant and, by Lemma \ref{lem:F6}-(6), $\{t_n\}_n$ and $\{s_n\}_n$ are bounded. Hence, by Proposition \ref{prop:fiber}-(4) applied in $\Nn_{\lambda_n}$, and by Lemma \ref{lem:decomp},
\begin{align*}
J_{\lambda_n}(u_n)&\ge J_{\lambda_n}(t_nu_n^++s_nu_n^-)=J_\lambda(t_nu_n^+)+J_\lambda(s_nu_n^-)-B\big(F(t_nu_n^+),F(s_nu_n^-)\big)+o(1)\\
&\ge\J^+(\lambda)+\J^-(\lambda)+o(1),
\end{align*}
which contradicts Lemma \ref{lem:strict}, since $J_{\lambda_n}(u_n)\to\Jn(\lambda)$.

\emph{Step 2: convergence.} Up to a subsequence, $u_n(\cdot+x_n)\rightharpoonup u$ in $X$, and $u^\pm\ne0$ by \eqref{eq:together}. We set $\tilde v_n:=v_n(\cdot+x_n)$, so that $\tilde v_n\rightharpoonup u$ in
$X$ and, up to a subsequence, a.e. For $\varphi\in\mathcal C^\infty_c(\R^N)$, $f(\tilde v_n)\varphi\to f(u)\varphi$ in $L^s(\R^N)$, by the proof of Lemma \ref{lem:nemytskii}, and
$F(\tilde v_n)\rightharpoonup F(u)$ weakly in $L^s(\R^N)$. Hence, $J'_\lambda(u)[\varphi]=\lim_nJ'_{\lambda_n}(\tilde v_n)[\varphi]=0$, so that $J'_\lambda(u)=0$ and, since $u^\pm\ne0$, $u\in\Nn_\lambda$. For
$v\in X$, let $$\mathcal P(v):=\G(v)-2\D(v)=\int_{\R^N}(I_\alpha*F(v))(f(v)v-2F(v))\dd x,$$
which is nonnegative by Lemma \ref{lem:F6}-(3). By Fatou's lemma, $\mathcal P(u)\le\liminf_n\mathcal P(\tilde v_n)$. Since
$$J_{\lambda_n}(\tilde v_n)-\frac14J'_{\lambda_n}(\tilde v_n)[\tilde v_n]=\frac14\|\tilde v_n\|_{\lambda_n}^2+\frac14\mathcal P(\tilde v_n),$$
we obtain
\[
4\Jn(\lambda)\le4J_\lambda(u)=\|u\|_\lambda^2+\mathcal P(u)\le\liminf_{n\to\infty}\|\tilde v_n\|_{\lambda_n}^2+\liminf_{n\to\infty}\mathcal P(\tilde v_n)\le\lim_{n\to\infty}4J_{\lambda_n}(v_n)=4\Jn(\lambda).
\]
Hence, all these inequalities are equalities. In particular, $u$ is a NAGS for $\lambda$ and, up to a subsequence, $\|\tilde v_n\|_{\lambda_n}\to\|u\|_\lambda$, so that $\tilde v_n\to u$ in $X$ and
$u_n(\cdot+x_n)\to u$ in $X$.
\end{proof}

\begin{proof}[Proof of Theorem \ref{thm:existence}-(3)]
Let $\lambda>0$ and let $\{u_n\}_n\subset\Nn_\lambda$ be a minimizing sequence for $\Jn(\lambda)$. By Lemma \ref{lem:PS} and Lemma \ref{lem:transl}, applied with $\lambda_n=\lambda$, there exists
$\{x_n\}_n\subset\R^N$ such that, up to a subsequence, $u_n(\cdot+x_n)$ converges in $X$ to a NAGS for $\lambda$.
\end{proof}

We end this section by showing that, in some cases, the conclusion of Theorem~\ref{thm:A0} can be made more precise. The next two results are the
counterparts of \cite[Propositions 4.7 and 4.8]{N}, and their proofs follow the same lines. In the present setting, the convergence of NAGS relies on Lemma \ref{lem:weaklimit} or, for autonomous nonlinearities, on Lemma \ref{lem:transl}, and the a priori bound on the masses, which is an assumption in \cite{N}, is provided by \eqref{eq:F8}.
\begin{proposition}\label{prop:closed}
Assume (f1)--(f4), and let $\lambda_n\to\lambda>0$.
\begin{enumerate}[(1)]
\item If (f7) holds in $X$ and $u_n$ is a NAGS for $\lambda_n$, then, up to a subsequence, $u_n\to u$ in $X$, where $u$ is a NAGS for $\lambda$.
\item If (f7) holds in $X_r$ and $u_n$ is a radial NAGS for $\lambda_n$, then, up to a subsequence, $u_n\to u$ in $X$, where $u$ is a radial NAGS for $\lambda$.
\item If $f$ does not depend on $x$ and $u_n$ is a NAGS for $\lambda_n$, then there exists $\{x_n\}_n\subset\R^N$ such that, up to a subsequence,
$u_n(\cdot+x_n)\to u$ in $X$, where $u$ is a NAGS for $\lambda$.
\end{enumerate}
In particular, in cases (1) and (3), if $\mu_n\in\Qn(\lambda_n)$ and $\mu_n\to\bar\mu$, then $\bar\mu\in\Qn(\lambda)$. In case (2), the same holds for the masses of
radial NAGS.
\end{proposition}

\begin{proof}
By Theorem \ref{thm:cont}, $J_{\lambda_n}(u_n)=\Jn(\lambda_n)\to\Jn(\lambda)$ in cases (1) and (3), and $J_{\lambda_n}(u_n)=\Jn_r(\lambda_n)\to\Jn_r(\lambda)$ in case (2). In
particular, $\{u_n\}_n$ is bounded in $X$ by Lemma \ref{lem:bounded}.

In cases (1) and (2), up to a subsequence, $u_n\rightharpoonup u$ in $X$, and the conclusion follows from Lemma \ref{lem:weaklimit}. In case (3), $J'_{\lambda_n}(u_n)=0$ by
Proposition \ref{prop:critical}, and we apply Lemma \ref{lem:transl} with $v_n=u_n$.

The last assertions follow, since the convergence in $X$ implies the convergence of the masses, and translations preserve the mass.
\end{proof}

\begin{proposition}\label{prop:endpoint}
Assume (f1)--(f4), (H1$^{\mathrm{nod}}$) and $(A_0^{\mathrm{nod}})$, and that either (f7) holds in $X$ or $f$ does not depend on $x$. If $\Theta_0:=\sup_{\lambda>0}\frac{\Jn(\lambda)}\lambda<+\infty$, then the number $\mu^*$ of
Theorem \ref{thm:A0} satisfies $\mu^*\le\overline C\Theta_0<+\infty$. If moreover
\begin{equation}\label{eq:endpoint}
\mu^*>\overline C\limsup_{\lambda\to+\infty}\frac{\Jn(\lambda)}\lambda\qquad\text{and}\qquad\mu^*>\overline C\limsup_{\lambda\to0^+}\frac{\Jn(\lambda)}\lambda,
\end{equation}
then $\Mn=(0,\mu^*]$. If (f7) holds in $X_r$, the same statement holds in the radial setting, with $\Jn_r$, radial NAGS and $\Mn_r$ in place of $\Jn$, NAGS and $\Mn$.
\end{proposition}

\begin{proof}
By Theorem \ref{thm:A0}, $(0,\mu^*)\subset\Mn\subset(0,\mu^*]$. By \eqref{eq:F8}, a NAGS $u$ for $\lambda$ satisfies $$\|u\|_{L^2}^2\le\overline C\Jn(\lambda)/\lambda\le\overline C\Theta_0,$$ 
which gives $\mu^*\le\overline C\Theta_0$, since $(0,\mu^*)\subset\Mn$. Let now $u_n$ be a NAGS for $\lambda_n$ with $\|u_n\|_{L^2}^2\to\mu^*$. By \eqref{eq:F8},
$\|u_n\|_{L^2}^2\le\overline C\Jn(\lambda_n)/\lambda_n$, so that the two inequalities in \eqref{eq:endpoint} prevent $\lambda_n\to+\infty$ and $\lambda_n\to0^+$ along a subsequence.
Hence, up to a subsequence, $\lambda_n\to\lambda>0$, and Proposition \ref{prop:closed} gives $\mu^*\in\Qn(\lambda)\subset\Mn$.
\end{proof}

%=====================================================================
\section{Behaviour of the nodal level at \texorpdfstring{$0$}{0} and at infinity}\label{sec:limits}
%=====================================================================

Recall the exponents $p_c$, $\vartheta_q$ and $p_c(d)$ introduced in Section \ref{sec:intro}, and set $\vartheta_{q,d}:=\vartheta_q-\frac d{q-1}$.
Note that $\frac{N+\alpha}N<p_c<\frac{N+\alpha}{N-2}$, that $q\mapsto\vartheta_q$ is decreasing with $\vartheta_q>0$ for
$q<\frac{N+\alpha}{N-2}$, and that
\[
\vartheta_q>1\iff q<p_c,\qquad\vartheta_q=1\iff q=p_c,\qquad\vartheta_{q,d}>1\iff q<p_c(d).
\]
We now study the consequences of the conditions (G1)--(G3) introduced in Section \ref{sec:intro}.

\begin{remark}\label{rem:G}
\begin{enumerate}[(1)]
\item The range of $d$ in (G1) is exactly the one for which $p_c(d)>2$, that is, $\alpha>N-2+2d$; in particular, $d<1$ and $\alpha>N-2$.
Condition (G2) also requires $\alpha>N-2$. Indeed, by Lemma \ref{lem:F6}-(2) and (G2), for
a.e.\ $x\in\R^N$ and all $|s|\ge1$,
\[
\min\{F(x,1),F(x,-1)\}\,|s|^\rho\le F(x,s)\le C|s|^r,
\]
where the minimum is positive. Letting $|s|\to+\infty$, we obtain $2\le\rho\le r<p_c$. A weight decaying at infinity makes the problem ``more
supercritical'' as $\lambda\to0^+$. The range of $q_\infty$ in (G3) is never empty.
\item For autonomous nonlinearities, (G1) is only relevant with $d=0$, and (G3) holds on every ball as soon as it holds on one. For nonautonomous
ones, the behaviour as $\lambda\to+\infty$ is governed by the best \emph{local} behaviour of $F$, since the test functions concentrate, while the behaviour as
$\lambda\to0^+$ is governed by $F(x,s)$ for small $|s|$ and large $|x|$, since the test functions spread over regions of size $\lambda^{-1/2}$.
\end{enumerate}
\end{remark}

For $\lambda>0$ and $w\in X\setminus\{0\}$, let $m_\lambda(w):=\sup_{\tau\ge0}J_\lambda(\tau w)$. By Lemma \ref{lem:decomp} and Proposition
\ref{prop:minimax}, applied in $X$ and in $X_r$ respectively, we have
\begin{equation}\label{eq:upperm}
\begin{aligned}
\Jn(\lambda)&\le\max_{(t,s)\in\Sigma}J_\lambda(tv^++sv^-)\le m_\lambda(v^+)+m_\lambda(v^-)&&\text{for all }v\in X\text{ with }v^\pm\ne0,\\
\Jn_r(\lambda)&\le\max_{(t,s)\in\Sigma}J_\lambda(tv^++sv^-)\le m_\lambda(v^+)+m_\lambda(v^-)&&\text{for all }v\in X_r\text{ with }v^\pm\ne0.
\end{aligned}
\end{equation} We fix $\chi\in C^\infty_c((\frac12,5))$ with $|\chi|\le1$, $\chi=1$ on $[1,2]$ and $\chi=-1$ on
$[3,4]$, and let $\psi(x):=\chi(|x|)$. Then $\psi$ is radial, $\psi^\pm\ne0$, $\mathrm{supp}\,\psi\subset B_5$, $|\psi^\pm|\le1$, and each of $\psi^+$ and $|\psi^-|$
equals $1$ on a ball of radius $\frac12$. Using rescaled copies of $\psi$ in \eqref{eq:upperm}, we obtain the following upper bounds on the nodal level.

\begin{proposition}\label{prop:upper}
Assume (f1)--(f4).
\begin{enumerate}[(1)]
\item Let $d\in[0,1+\frac\alpha2)$ and $q_0>1$ be such that $\vartheta_{q_0,d}>0$, and assume that there exist $c_0,\delta>0$ such that, for a.e.\
$x\in\R^N$ and all $0<|s|<\delta$, $F(x,s)\ge c_0(1+|x|)^{-d}|s|^{q_0}$. Then, there exists $C>0$ such that
\[
\Jn(\lambda)\le C\lambda^{\vartheta_{q_0,d}}\qquad\text{for all }\lambda\in(0,1].
\]
\item Let $q_\infty>1$ be such that $\vartheta_{q_\infty}>0$, and assume that there exist $x_0\in\R^N$ and $r_0,c_\infty,T>0$ such that, for a.e.\
$x\in B_{r_0}(x_0)$ and all $|s|>T$, $F(x,s)\ge c_\infty|s|^{q_\infty}$. Then, there exists $C>0$ such that
\[
\Jn(\lambda)\le C\lambda^{\vartheta_{q_\infty}}\qquad\text{for all }\lambda\ge1.
\]
\end{enumerate}
In particular, (1) applies under (G1), with $\vartheta_{q_0,d}>1$, and (2) applies under (G3), with $0<\vartheta_{q_\infty}<1$. If (f6) holds (with
$x_0=0$ in (2)), the same bounds hold for $\Jn_r$.
\end{proposition}

\begin{proof}
We first observe that, for $\lambda>0$, $v\in X\setminus\{0\}$ and $\hat t>0$, if $\D(\hat tv)\ge\hat t^2\|v\|_\lambda^2$, then, we have 
\begin{equation}
\label{eq:2}
    m_\lambda(v)\le\frac{\hat{t}^2}{2} \|v\|_\lambda^2.
\end{equation}
Indeed, for $\tau\in[0,\hat t]$, since $\D\ge0$,
$$J_\lambda(\tau v)\le\frac{\tau^2}{2}\|v\|_\lambda^2\le \frac{\hat{t}^2}{2} \|v\|_\lambda^2,$$
and, for $\tau\ge\hat t$, Lemma \ref{lem:F6}-(6) gives
$$\D(\tau v)\ge \left(\frac{\tau}{\hat t} \right)^{2\rho}\D(\hat tv)\ge \left(\frac{\tau}{\hat t} \right)^{2\rho}\hat t^2\|v\|_\lambda^2\ge\tau^2\|v\|_\lambda^2,$$ 
so that $J_\lambda(\tau v)\le0$. We set $A:=\max\{\|\psi^+\|^2,\|\psi^-\|^2\}$.

(1) For $\lambda\in(0,1]$, let $v_\lambda:=\psi(\sqrt\lambda\,\cdot)$, so that $v_\lambda^\pm= \psi^{\pm}(\sqrt\lambda\,\cdot)$. A change of variables gives
\begin{equation}
\label{eq:1}
    \|v_{\lambda}^{\pm}\|_\lambda^2=\lambda^{1-\frac N2}\|\psi^{\pm}\|^2\le\lambda^{1-\frac N2}A.
\end{equation} 
For $0<t<\delta$, we have $|tv_\lambda^{\pm}|<\delta$. By the assumption on $F$, the fact that $I_\alpha>0$ and by $I_\alpha(z/\sqrt\lambda)=\lambda^{\frac{N-\alpha}2}I_\alpha(z)$, we obtain
\[
\D(tv_\lambda^{\pm})\ge c_0^2t^{2q_0}\iint_{\R^N\times\R^N}\frac{I_\alpha(x-y)|v_\lambda^{\pm}(x)|^{q_0}|v_\lambda^{\pm}(y)|^{q_0}}{(1+|x|)^d(1+|y|)^d}\dd x\dd y\ge c_0^2t^{2q_0}\lambda^{d-\frac{N+\alpha}2}\D_{q_0,d}(\psi^{\pm}),
\]
where
\[
\D_{q_0,d}(\psi^{\pm}):=\iint_{\R^N\times\R^N}\frac{I_\alpha(x-y)|\psi^{\pm}(x)|^{q_0}|\psi^{\pm}(y)|^{q_0}}{(1+|x|)^d(1+|y|)^d}\dd x\dd y\in(0,+\infty).
\]
Let $D_0:=\min\{\D_{q_0,d}(\psi^+),\D_{q_0,d}(\psi^-)\}$ and
\[
\hat t_\lambda:=\Big(\frac A{c_0^2D_0}\Big)^{\frac1{2q_0-2}}\lambda^{\frac{2+\alpha-2d}{4(q_0-1)}},
\]
so that $c_0^2\hat t_\lambda^{2q_0-2}\lambda^{d-\frac{N+\alpha}2}D_0=\lambda^{1-\frac N2}A$, and therefore, by \eqref{eq:1}, we have $$\D(\hat t_\lambda v_\lambda^{\pm})\ge\hat t_\lambda^2\lambda^{1-\frac N2}A\ge\hat t_\lambda^2\|v_\lambda^{\pm}\|_\lambda^2.$$
Since $d<1+\frac\alpha2$, $\hat t_\lambda\to0$ as $\lambda\to0^+$, so that $\hat t_\lambda<\delta$ for $\lambda\in(0,\lambda_0]$, for some $\lambda_0\in(0,1]$. For such
$\lambda$, \eqref{eq:2} gives
\[
m_\lambda(v_\lambda^{\pm})\le\frac{\hat t_\lambda^2}{2}\lambda^{1-\frac N2}A=C\lambda^{\frac{2+\alpha-2d}{2(q_0-1)}+1-\frac N2}=C\lambda^{\vartheta_{q_0,d}},
\]
and \eqref{eq:upperm} gives $\Jn(\lambda)\le2C\lambda^{\vartheta_{q_0,d}}$ for $\lambda\in(0,\lambda_0]$. For $\lambda\in[\lambda_0,1]$, by the monotonicity of $\Jn$ (Lemma
\ref{lem:monotone}), $\Jn(\lambda)\le\Jn(1)\le\Jn(1)\lambda_0^{-\vartheta_{q_0,d}}\lambda^{\vartheta_{q_0,d}}$, since $\vartheta_{q_0,d}>0$. Under (G1), $q_0<p_c(d)$, that is, $\vartheta_{q_0,d}>1$.

(2) Let $\beta:=\frac{2+\alpha}{4(q_\infty-1)}$, so that $2\beta(q_\infty-1)=1+\frac\alpha2$, and, for $\lambda\ge\max\{1,25/r_0^2\}$, let $v_\lambda:=\lambda^\beta\psi(\sqrt\lambda(\cdot-x_0))$, so
that $v_\lambda^\pm= \lambda^\beta \psi^{\pm}(\sqrt\lambda(\cdot-x_0))$. Then,
\begin{equation*}
    \mathrm{supp}\,v_\lambda^{\pm}\subset B_{5/\sqrt\lambda}(x_0)\subset B_{r_0}(x_0) \quad \text{and} \quad \|v_\lambda^{\pm}\|_\lambda^2\le\lambda^{2\beta+1-\frac N2}A=\lambda^{\vartheta_{q_\infty}}A.
\end{equation*}
Let $B_{1/2}(z)$ be a ball on which $|\psi^{\pm}|=1$. On $\Omega_\lambda:=B_{1/(2\sqrt\lambda)}(x_0+z/\sqrt\lambda)$,
we have $|v^{\pm}_\lambda|=\lambda^\beta$. If $t\lambda^\beta>T$, the assumption on $F$, together with $F\ge0$ (Lemma \ref{lem:F6}-(2)) and $I_\alpha>0$, gives
\begin{align*}
\D(tv^{\pm}_\lambda)&\ge\iint_{\Omega_\lambda\times\Omega_\lambda}I_\alpha(x-y)F(x,tv^{\pm}_\lambda(x))F(y,tv^{\pm}_\lambda(y))\dd x\dd y\\
&\ge c_\infty^2c_Bt^{2q_\infty}\lambda^{2q_\infty\beta-\frac{N+\alpha}2}=c_\infty^2c_Bt^{2q_\infty}\lambda^{\vartheta_{q_\infty}},
\end{align*}
where $c_B:=\iint_{B_{1/2}\times B_{1/2}}I_\alpha(x-y)\dd x\dd y$. With $\hat t:=(A/(c_\infty^2c_B))^{\frac1{2q_\infty-2}}$, which depends neither on $\lambda$ nor on $\psi^{\pm}$, we have $\hat t\lambda^\beta>T$ for
$\lambda\ge\lambda_1$, for some $\lambda_1\ge\max\{1,25/r_0^2\}$, and then, $$\D(\hat tv^{\pm}_\lambda)\ge\hat t^2A\lambda^{\vartheta_{q_\infty}}\ge\hat t^2\|v^{\pm}_\lambda\|_\lambda^2.$$ 
By \eqref{eq:2},
$m_\lambda(v^{\pm}_\lambda)\le\frac{\hat t^2}{2}A\lambda^{\vartheta_{q_\infty}}$, and \eqref{eq:upperm} gives $\Jn(\lambda)\le\hat t^2A\lambda^{\vartheta_{q_\infty}}$ for $\lambda\ge\lambda_1$. For
$\lambda\in[1,\lambda_1]$, by the monotonicity of $\Jn$, $\Jn(\lambda)\le\Jn(\lambda_1)\le\Jn(\lambda_1)\lambda^{\vartheta_{q_\infty}}$, since $\vartheta_{q_\infty}>0$. Under (G3), $p_c<q_\infty<\frac{N+\alpha}{N-2}$, that is, $0<\vartheta_{q_\infty}<1$.

Finally, $\psi$ is radial, so that $v_\lambda\in X_r$ in (1), and in (2) when $x_0=0$. Hence, the same proof gives the bounds for $\Jn_r$, using
\eqref{eq:upperm} in $X_r$ and the monotonicity of $\Jn_r$.
\end{proof}

We can now establish the following result, which provides lower bounds for the nodal level.
\begin{proposition}\label{prop:lower}
Assume (f1)--(f4) and that there exist $2<q_0\le q_\infty<\frac{N+\alpha}{N-2}$ and $C>0$ such that $F(x,s)\le C(|s|^{q_0}+|s|^{q_\infty})$ for a.e.\ $x \in \R^N$ and all $s \in \R$. Then, there exists $c>0$ such that
\[
\Jn_r(\lambda)\ge\Jn(\lambda)\ge c\min\{\lambda^{\vartheta_{q_0}},\lambda^{\vartheta_{q_\infty}}\}\qquad\text{for all }\lambda>0.
\]
\end{proposition}

\begin{proof}
Since $0\le F(x,s)\le C(|s|^{q_0}+|s|^{q_\infty})$ (Lemma \ref{lem:F6}-(2)), \eqref{eq:HLS} and the Minkowski inequality give, for all $u\in X$,
\[
\D(u)\le C_{\mathrm{HLS}}\|F(u)\|_{L^s}^2\le C_{\mathrm{HLS}}C^2\big(\|u\|_{L^{sq_0}}^{q_0}+\|u\|_{L^{sq_\infty}}^{q_\infty}\big)^2
\le C'\big(\|u\|_{L^{sq_0}}^{2q_0}+\|u\|_{L^{sq_\infty}}^{2q_\infty}\big),
\]
with $C':=2C_{\mathrm{HLS}}C^2$. For $q\in(2,\frac{N+\alpha}{N-2})$, there exists $K_q>0$ such that
\begin{equation}\label{eq:scaleSob}
\|u\|_{L^{sq}}^{2q}\le K_q\lambda^{-\vartheta_q(q-1)}\|u\|_\lambda^{2q}\qquad\text{for all }u\in X,\ \lambda>0.
\end{equation}
Indeed, writing $u(x)=v(\sqrt\lambda x)$, we have $\|u\|_\lambda^2=\lambda^{1-\frac N2}\|v\|_1^2$ and, by the Sobolev embedding,
$\|u\|_{L^{sq}}^{2q}=\lambda^{-\frac{N+\alpha}2}\|v\|_{L^{sq}}^{2q}\le K_q\lambda^{-\frac{N+\alpha}2}\|v\|_1^{2q}$, while $-\frac{N+\alpha}2-(1-\frac N2)q=-\vartheta_q(q-1)$.

Let $\lambda>0$, $u\in\Nn_\lambda$ and $\sigma>0$. By Proposition \ref{prop:fiber}-(4), applied with $t=s=\sigma/\|u\|_\lambda$, and by \eqref{eq:scaleSob},
\[
J_\lambda(u)\ge J_\lambda\Big(\frac{\sigma u}{\|u\|_\lambda}\Big)\ge\frac{\sigma^2}2-\frac{C'}2\sum_{q\in\{q_0,q_\infty\}}K_q\sigma^{2q}\lambda^{-\vartheta_q(q-1)}
=\frac{\sigma^2}2\Big(1-C'\sum_{q\in\{q_0,q_\infty\}}K_q\big(\sigma^2\lambda^{-\vartheta_q}\big)^{q-1}\Big).
\]
Choosing $\sigma^2:=\eps\min\{\lambda^{\vartheta_{q_0}},\lambda^{\vartheta_{q_\infty}}\}$, with $\eps>0$ small enough and independent of $\lambda$, we obtain $J_\lambda(u)\ge\frac{\sigma^2}4$, and the
conclusion follows by taking the infimum over $u\in\Nn_\lambda$.
\end{proof}

Next we present a result that guarantees that $(A_{\infty}^{\text{nod}})$ holds. Let $$E(u):=\frac12\|\nabla u\|_{L^2}^2-\frac12\D(u) \quad \text{and} \quad \E(\mu):=\inf\{E(u):\ u\in X,\ \|u\|_{L^2}^2=\mu\}.$$
\begin{lemma}\label{lem:E}
Assume (f1)--(f4). For all $\lambda,\mu>0$ and $u\in\Nn_\lambda$, $J_\lambda(u)\ge\E(\mu)+\frac{\lambda\mu}2$. Consequently, $\Jn(\lambda)\ge\E(\mu)+\frac{\lambda\mu}2$ and, if $\E(\mu)>-\infty$ for every
$\mu>0$, then $\Jn(\lambda)/\lambda\to+\infty$ as $\lambda\to+\infty$.
\end{lemma}

\begin{proof}
Let $m:=\|u\|_{L^2}^2$ and $\sigma:=\sqrt{\mu/m}$. By Proposition \ref{prop:fiber}-(4), applied with $t=s=\sigma$,
$$J_\lambda(u)\ge J_\lambda(\sigma u)=E(\sigma u)+\frac{\lambda\mu}2\ge\E(\mu)+\frac{\lambda\mu}2.$$
Taking the infimum over $u\in\Nn_\lambda$, $$\Jn(\lambda)/\lambda\ge\E(\mu)/\lambda+\mu/2,$$ so that
$$\liminf_{\lambda\to+\infty}\Jn(\lambda)/\lambda\ge\mu/2,$$ 
for every $\mu>0$, when $\E(\mu)>-\infty$.
\end{proof}

The following result summarizes the different asymptotic behaviours of the nodal level under the assumptions stated above.
\begin{proposition}\label{prop:A0Ainf} 
Assume (f1)--(f4).
\begin{enumerate}[(1)]
\item If (G1) holds, then $\Jn(\lambda)/\lambda\to0$ as $\lambda\to0^+$. In particular $(A_0^{\mathrm{nod}})$ holds.
\item If (G2) holds, then $\E(\mu)>-\infty$ for every $\mu>0$, and $\Jn(\lambda)/\lambda\to+\infty$ as $\lambda\to+\infty$. In particular $(A_\infty^{\mathrm{nod}})$ holds.
\item If (G3) holds, then $\Jn(\lambda)/\lambda\to0$ as $\lambda\to+\infty$, and $\E(\mu)=-\infty$ for every $\mu>0$.
\end{enumerate}
If (f6) holds (with $x_0=0$ in (G3)), the same is true for $\Jn_r$.
\end{proposition}

\begin{proof}
(1) This follows from Proposition \ref{prop:upper}-(1), since $\vartheta_{q_0,d}>1$.

(2) Let $r_0:=\frac{N+\alpha}N$ and $\bar r:=\max\{r,r_0\}<p_c$. By (f2) and Lemma \ref{lem:F6}-(2), for $|s|\le1$,
$$ 0\le F(x,s)\le2a_1|s|^{q_1}\le2a_1|s|^{r_0},$$ and, for $|s|\ge1$, 
$$F(x,s)\le C|s|^r\le C|s|^{\bar r}.$$ 
Hence, $F(x,s)\le C'(|s|^{r_0}+|s|^{\bar r})$ and, by \eqref{eq:HLS} and $sr_0=2$,
$\D(u)\le C''(\|u\|_{L^2}^{2r_0}+\|u\|_{L^{s\bar r}}^{2\bar r})$, with $2\le s\bar r<2^*$. By the Gagliardo--Nirenberg inequality,
\[
\|u\|_{L^{s\bar r}}^{2\bar r}\le C\|\nabla u\|_{L^2}^{N\bar r-N-\alpha}\|u\|_{L^2}^{2\bar r-(N\bar r-N-\alpha)},
\]
and $N\bar r-N-\alpha<2$ since $\bar r<p_c$. Thus, on $\{\|u\|_{L^2}^2=\mu\}$, $E(u)\ge\frac12\|\nabla u\|_{L^2}^2-C_\mu(1+\|\nabla u\|_{L^2}^{N\bar r-N-\alpha})$ is bounded from below, and
Lemma \ref{lem:E} concludes.

(3) By Proposition \ref{prop:upper}-(2), $\Jn(\lambda)/\lambda\le C\lambda^{\vartheta_{q_\infty}-1}\to0$, and Lemma \ref{lem:E} gives $$\E(\mu)\le\lambda\big(\frac{\Jn(\lambda)}\lambda-\frac\mu2\big)\to-\infty \quad \text{as } \lambda\to+\infty.$$
In the radial setting, the same proofs apply, since the test functions are radial and Lemma \ref{lem:E} holds for $u\in\Nn_\lambda\cap X_r$.
\end{proof}

We are now in a position to prove Theorems \ref{thm:aut} and \ref{thm:final}.

\begin{proof}[Proof of Theorem \ref{thm:final}]
We write the proof in case (a). In case (b), the same arguments apply with $\Jn_r$, radial NAGS and $\Mn_r$ in place of $\Jn$, NAGS and $\Mn$, since
all the results used below hold in the radial setting under (f6), with $x_0=0$ in (G3).

By Theorem \ref{thm:existence}, (H1$^{\mathrm{nod}}$) holds on $(0,+\infty)$, and, by Lemma \ref{lem:F7}, (f7) holds. Moreover, $\Jn$ is continuous on
$(0,+\infty)$ by Theorem \ref{thm:cont}.

(1) By Proposition \ref{prop:A0Ainf}-(1)--(2), $(A_0^{\mathrm{nod}})$ and $(A_\infty^{\mathrm{nod}})$ hold, and the conclusion is Corollary \ref{cor:all}.

(2) By Proposition \ref{prop:A0Ainf}-(2), $(A_\infty^{\mathrm{nod}})$ holds, and the conclusion follows from Theorem \ref{thm:Ainf}.

(3) By Proposition \ref{prop:A0Ainf}-(1), $(A_0^{\mathrm{nod}})$ holds, and the conclusion follows from Theorem \ref{thm:A0}.

(4) Let $\Theta_0:=\sup_{\lambda>0}\frac{\Jn(\lambda)}\lambda$, which is positive since $\Jn>0$. By Proposition \ref{prop:A0Ainf}-(1) and (3),
\begin{equation}\label{eq:bothends}
\lim_{\lambda\to0^+}\frac{\Jn(\lambda)}\lambda=0\qquad\text{and}\qquad\lim_{\lambda\to+\infty}\frac{\Jn(\lambda)}\lambda=0.
\end{equation}
Hence, there exist $0<\lambda_1<\lambda_2$ such that $\Jn(\lambda)/\lambda\le1$ for every $\lambda\in(0,\lambda_1]\cup[\lambda_2,+\infty)$. As
$\lambda\mapsto\Jn(\lambda)/\lambda$ is continuous, it is also bounded on $[\lambda_1,\lambda_2]$, and therefore $\Theta_0<+\infty$.

Let $\mu^*$ be the number given by (3), so that $\mu^*\ge2\Theta_0>0$. Since (f7), (H1$^{\mathrm{nod}}$) and $(A_0^{\mathrm{nod}})$ hold and
$\Theta_0<+\infty$, the first part of Proposition \ref{prop:endpoint} gives
\[
\mu^*\le\overline C\,\Theta_0=\frac{2\rho}{\rho-1}\,\Theta_0<+\infty,
\]
which completes the proof of the estimates on $\mu^*$. Finally, by \eqref{eq:bothends}, the right-hand sides of the two inequalities in
\eqref{eq:endpoint} are equal to $0$. As $\mu^*>0$, \eqref{eq:endpoint} is satisfied, and the second part of Proposition \ref{prop:endpoint} gives
$\Mn=(0,\mu^*]$.
\end{proof}

\begin{proof}[Proof of Theorem \ref{thm:aut}]
As $F$ does not depend on $x$, the lower bound in (G3) holds for every $x\in\R^N$, so that we can take $x_0=0$ in (G3). If $N\ge2$, (f6) holds, and the statement on $\Mn_r$ is Theorem
\ref{thm:final}-(1) and (4), in case (b).

For $\Mn$, we argue as in the proof of Theorem \ref{thm:final}. By Theorem \ref{thm:existence}-(3), (H1$^{\mathrm{nod}}$) holds, and Proposition \ref{prop:A0Ainf} does not require any compactness
assumption. If (G1) and (G2) hold, $(A_0^{\mathrm{nod}})$ and $(A_\infty^{\mathrm{nod}})$ hold, and Corollary \ref{cor:all} gives $\Mn=(0,+\infty)$. If (G1) and (G3) hold, the proof of Theorem
\ref{thm:final}-(4) applies without changes, since Proposition \ref{prop:endpoint} holds for autonomous nonlinearities, and gives $\Mn=(0,\mu^*]$ with $\mu^*\in(0,+\infty)$.
\end{proof}

%=====================================================================
\section{Two applications}\label{sec:someapplications}
%=====================================================================

In this section, two selected applications of the results developed in Sections \ref{sec:structure}--\ref{sec:limits} are discussed. They have
been chosen to illustrate features of the method which are difficult to reach by constrained approaches. In both cases, no Poho\v{z}aev identity is used, the Lagrange multiplier $\lambda$ is positive by construction, and the solutions change sign.

\subsection{Choquard equations with decaying weights}\label{subsec:weights}

We consider the equation
\begin{equation}\label{eq:weighted}
-\Delta u+\lambda u=\frac1q\big(I_\alpha*(a|u|^q)\big)a(x)|u|^{q-2}u\qquad\text{in }\R^N,
\end{equation}
which is \eqref{eq:EL} with $F(x,s)=a(x)\frac{|s|^q}q$. Our goal is to analyze how the decay of the weight $a$ at infinity affects the range of
$\mu>0$ such that \eqref{eq:weighted} possesses a NAGS $u$ with $\|u\|_{L^2}^2=\mu$ for some $\lambda>0$.

For $d\in[0,1+\frac\alpha2)$, we set
\[
q_d^*:=\frac{N+\alpha-2d}{N-2}\quad\text{if }N\ge3,\qquad q_d^*:=+\infty\quad\text{if }N\in\{1,2\},
\]
so that $q_d^*\le\frac{N+\alpha}{N-2}$ and, for $q\in(2,\frac{N+\alpha}{N-2})$, $\vartheta_{q,d}>0$ if and only if $q<q_d^*$. We make the following
assumption on the weight:
\begin{enumerate}
\item[(W)] there exist $d\in(0,\frac\alpha2]$ and $0<c_w\le C_w$ such that, for a.e.\ $x\in\R^N$,
\[
c_w(1+|x|)^{-d}\le a(x)\le C_w(1+|x|)^{-d},
\]
\end{enumerate}
and we take $q\in(2,\frac{N+\alpha}{N-2})$.

Under (W), the interval $(2,q_d^*)$ is nonempty if and only if $\alpha-2d>N-4$. No regularity of $a$ is required: for instance,
$a(x)=(1+|x|)^{-d}(2+\chi_E(x))$, with $E\subset\R^N$ an arbitrary measurable set, satisfies (W).

Under (W), $f(x,s)=a(x)|s|^{q-2}s$ satisfies (f1)--(f4), \eqref{eq:AR} with $\rho=q$ (Remark \ref{rem:aut}-(2)), and (f5) with $p_1=p_2=q$ and
$r(x)=\frac{C_w}2(1+|x|)^{-d}$, which tends to $0$ at infinity since $d>0$. Moreover, $f(x,s)s=qF(x,s)$, so that $\G=q\D$. Recall that $p_c(d)<p_c$,
since $d>0$, and that $\vartheta_{q,d}>1$ if and only if $q<p_c(d)$.

The upper bounds on $\Jn$ given by Proposition \ref{prop:upper} only use the lower bound on $a$. The additional ingredient is the following estimate,
based on the Stein--Weiss inequality, which takes into account the decay of $a$ in the upper bound on $\D$.

\begin{lemma}\label{lem:SW}
Let $d\in[0,\frac\alpha2]$ and $q\in(2,q_d^*)$, and assume that $0\le a(x)\le C_w(1+|x|)^{-d}$ for a.e.\ $x\in\R^N$. There exists $K_1>0$, depending only on $N$, $\alpha$, $d$, $q$ and $C_w$, such that, for all $u\in X$ and
$\lambda>0$,
\begin{gather}
\D(u)\le K_1\|\nabla u\|_{L^2}^{N(q-p_c(d))+2}\,\|u\|_{L^2}^{2\vartheta_{q,d}(q-1)},\label{eq:SW1}\\
\D(u)\le K_1\lambda^{-\vartheta_{q,d}(q-1)}\|u\|_\lambda^{2q}.\label{eq:SW2}
\end{gather}
\end{lemma}

\begin{proof}
Let $r_d:=\frac{2N}{N+\alpha-2d}$. Since $a(x)\le C_w(1+|x|)^{-d}\le C_w|x|^{-d}$ for a.e.\ $x\in\R^N$,
\[
\D(u)=\frac{A_\alpha}{q^2}\iint_{\R^N\times\R^N}\frac{a(x)|u(x)|^q\,a(y)|u(y)|^q}{|x-y|^{N-\alpha}}\dd x\dd y\le\frac{A_\alpha C_w^2}{q^2}
\iint_{\R^N\times\R^N}\frac{|u(x)|^q\,|u(y)|^q}{|x|^d|x-y|^{N-\alpha}|y|^d}\dd x\dd y.
\]
We use the Stein--Weiss inequality \cite{SW58} (see also \cite{Lie83}): if $0<\nu<N$, $\beta_1+\beta_2\ge0$ and $1<p,t<+\infty$ satisfy
$\frac1p+\frac1t+\frac{\nu+\beta_1+\beta_2}N=2$, $\frac1p+\frac1t\ge1$, $\beta_1<\frac N{p'}$ and $\beta_2<\frac N{t'}$, then there exists $C>0$ such that
\[
\Big|\iint_{\R^N\times\R^N}\frac{g(x)h(y)}{|x|^{\beta_1}|x-y|^\nu|y|^{\beta_2}}\dd x\dd y\Big|\le C\|g\|_{L^p}\|h\|_{L^t}\qquad\text{for all }g\in
L^p(\R^N),\ h\in L^t(\R^N).
\]
We take $\nu=N-\alpha$, $\beta_1=\beta_2=d$ and $p=t=r_d$: then $\frac2{r_d}+\frac{N-\alpha+2d}N=2$, $\frac2{r_d}\ge1$ since $2d\le\alpha$, $r_d>1$ since
$\alpha-2d<N$, and $d<\frac N{r_d'}=\frac{N-\alpha+2d}2$ since $\alpha<N$. Hence, $\D(u)\le C\|u\|_{L^{qr_d}}^{2q}$. As $q>2>\frac{N+\alpha-2d}N$ and
$q<q_d^*$, we have $2<qr_d<2^*$, and the Gagliardo--Nirenberg inequality \cite{Ni59} gives
\[
\|u\|_{L^{qr_d}}^{2q}\le C\|\nabla u\|_{L^2}^{2q\theta}\|u\|_{L^2}^{2q(1-\theta)},\qquad\theta:=N\Big(\frac12-\frac1{qr_d}\Big)\in(0,1).
\]
Since $Np_c(d)=N+2+\alpha-2d$, we have $2q\theta=Nq-(N+\alpha-2d)=N(q-p_c(d))+2$ and $2q(1-\theta)=N+\alpha-2d-q(N-2)=2\vartheta_{q,d}(q-1)$, which
gives \eqref{eq:SW1}. Finally, \eqref{eq:SW2} follows from $\D(u)\le C\|u\|_{L^{qr_d}}^{2q}$ by scaling, as in the proof of \eqref{eq:scaleSob}.
\end{proof}

We first determine the behaviour of the nodal level.

\begin{proposition}\label{prop:weightlevel}
Assume (W) and let $q\in(2,q_d^*)$. There exist $0<c\le C$ such that
\begin{equation}\label{eq:weightlevel}
c\max\{\lambda^{\vartheta_{q,d}},\lambda^{\vartheta_q}\}\le\Jn(\lambda)\le C\max\{\lambda^{\vartheta_{q,d}},\lambda^{\vartheta_q}\}\qquad\text{for all }\lambda>0.
\end{equation}
In particular, $\Jn(0)=0$ and, as $\lambda\to0^+$, $\Jn(\lambda)/\lambda$ tends to $0$ if $q<p_c(d)$, and
tends to $+\infty$ if $q>p_c(d)$. As $\lambda\to+\infty$, it tends to $+\infty$ if $q<p_c$, and tends to $0$ if $q>p_c$.
\end{proposition}

\begin{proof}
Since $\vartheta_{q,d}<\vartheta_q$, the maximum in \eqref{eq:weightlevel} is $\lambda^{\vartheta_{q,d}}$ on $(0,1]$ and $\lambda^{\vartheta_q}$ on $[1,+\infty)$.

\emph{Upper bound.} By (W), $F(x,s)\ge\frac{c_w}q(1+|x|)^{-d}|s|^q$ for a.e.\ $x\in\R^N$ and all $s\in\R$, and $F(x,s)\ge\frac{c_w}q2^{-d}|s|^q$ for
a.e.\ $x\in B_1(0)$ and all $s\in\R$. As $q<q_d^*$, we have $\vartheta_q>\vartheta_{q,d}>0$. Hence, Proposition \ref{prop:upper}-(1), with $q_0=q$, and Proposition
\ref{prop:upper}-(2), with $q_\infty=q$, $x_0=0$ and $r_0=1$, give the upper bound in \eqref{eq:weightlevel}. Since $\vartheta_{q,d}>0$, it gives $\Jn(0)=0$.

\emph{Lower bound.} By (W), $F(x,s)\le\frac{C_w}q|s|^q$, and Proposition \ref{prop:lower}, with $q_0=q_\infty=q$, gives $\Jn(\lambda)\ge c\lambda^{\vartheta_q}$ for
all $\lambda>0$. Let now $\lambda>0$, $u\in\Nn_\lambda$ and $\sigma>0$. By Proposition \ref{prop:fiber}-(4), applied with $t=s=\sigma/\|u\|_\lambda$, and by
\eqref{eq:SW2},
\[
J_\lambda(u)\ge J_\lambda\Big(\frac{\sigma u}{\|u\|_\lambda}\Big)\ge\frac{\sigma^2}2-\frac{K_1}2\sigma^{2q}\lambda^{-\vartheta_{q,d}(q-1)}
=\frac{\sigma^2}2\Big(1-K_1\big(\sigma^2\lambda^{-\vartheta_{q,d}}\big)^{q-1}\Big).
\]
Choosing $\sigma^2:=\eps\lambda^{\vartheta_{q,d}}$, with $\eps>0$ such that $K_1\eps^{q-1}\le\frac12$, we obtain $J_\lambda(u)\ge\frac\eps4\lambda^{\vartheta_{q,d}}$, and
taking the infimum over $u\in\Nn_\lambda$ gives $\Jn(\lambda)\ge\frac\eps4\lambda^{\vartheta_{q,d}}$ for all $\lambda>0$.

The last assertions follow from \eqref{eq:weightlevel}, since $\vartheta_{q,d}>1$ if $q<p_c(d)$, and $\vartheta_q>1$ if $q<p_c$.
\end{proof}

The previous estimates determine the order of magnitude of the masses of NAGS, as $\lambda\to0^+$ and as $\lambda\to+\infty$.

\begin{proposition}\label{prop:weightmass}
Assume (W) and let $q\in(2,q_d^*)$. There exist $0<c\le C$ such that, for every $\lambda>0$, every NAGS $u$ for $\lambda$ satisfies
\begin{equation*}
\begin{aligned}
c\lambda^{\vartheta_{q,d}-1}&\le\|u\|_{L^2}^2\le C\lambda^{\vartheta_{q,d}-1}&&\text{if }\lambda\le1,\\
c\lambda^{\vartheta_q-1}&\le\|u\|_{L^2}^2\le C\lambda^{\vartheta_q-1}&&\text{if }\lambda\ge1.
\end{aligned}
\end{equation*}
\end{proposition}

\begin{proof}
Let $u$ be a NAGS for $\lambda$, $m:=\|u\|_{L^2}^2$ and $M:=\|u\|_\lambda^2$. Since $\G=q\D$, we have $M=q\D(u)$ and $\Jn(\lambda)=J_\lambda(u)=\frac12\big(1-\frac1q\big)M$. We set $e:=d$ if
$\lambda\le1$, and $e:=0$ if $\lambda\ge1$. By Proposition \ref{prop:weightlevel}, $c\lambda^{\vartheta_{q,e}}\le M\le C\lambda^{\vartheta_{q,e}}$, where $c$ and $C$ denote positive constants, independent of
$\lambda$ and $u$, which may change from line to line. The upper bound follows from $\lambda m\le M$.

By (W), $a(x)\le C_w(1+|x|)^{-e}$ for a.e.\ $x\in\R^N$, and $q<q_d^*\le q_e^*$, so that Lemma \ref{lem:SW} applies with $e$ in place of $d$. Let $k:=N(q-p_c(e))+2=Nq-(N+\alpha-2e)>0$. Since
$\|\nabla u\|_{L^2}^2\le M$, \eqref{eq:SW1} gives
\[
M=q\D(u)\le qK_1M^{\frac k2}m^{\vartheta_{q,e}(q-1)},
\]
that is, 
\begin{equation*}
    m^{\vartheta_{q,e}(q-1)}\ge cM^{-\frac{N(q-p_c(e))}2}\ge c\lambda^{-\vartheta_{q,e}\frac{N(q-p_c(e))}2}.
\end{equation*}
As $\vartheta_{q,e}>0$ and $\vartheta_{q,e}-1=-\frac{N(q-p_c(e))}{2(q-1)}$, this is the lower bound.
\end{proof}

The key step is the following uniform lower bound on the masses, which holds when $q$ lies between the two critical exponents $p_c(d)$ and $p_c$.

\begin{proposition}\label{prop:nosmall}
Assume (W) and let $q\in[p_c(d),p_c]$ with $q>2$. There exists $\mu_q>0$, depending only on $N$, $\alpha$, $q$ and $C_w$, such that $\|u\|_{L^2}^2\ge\mu_q$ for
every $u\in\Nn_\lambda$, $\lambda>0$, and for every nontrivial weak solution $u\in X$ of \eqref{eq:weighted} with $\lambda\ge0$.
\end{proposition}

\begin{proof}
Let $d':=\frac{N(p_c-q)}2$, so that $p_c(d')=q$. As $p_c(d)\le q\le p_c$, we have $0\le d'\le d\le\frac\alpha2$ and, by (W),
$a(x)\le C_w(1+|x|)^{-d'}$ for a.e.\ $x\in\R^N$. Moreover, $q=p_c(d')<q_{d'}^*$, since $\alpha-2d'\ge0$. Hence, Lemma \ref{lem:SW} applies with $d'$ in place of
$d$ and, as $q=p_c(d')$ and $\vartheta_{q,d'}=1$, \eqref{eq:SW1} reads
\[
\D(u)\le K_1\|\nabla u\|_{L^2}^2\,\|u\|_{L^2}^{2(q-1)}\qquad\text{for all }u\in X.
\]
Let $\lambda\ge0$ and let $u\in X\setminus\{0\}$ be such that $\|\nabla u\|_{L^2}^2+\lambda\|u\|_{L^2}^2=\G(u)$. By Lemma \ref{lem:decomp}, this is the case if $u\in\Nn_\lambda$, and,
testing \eqref{eq:weighted} with $u$, if $u$ is a nontrivial weak solution. Since $\G=q\D$, we obtain
\[
\|\nabla u\|_{L^2}^2\le\G(u)=q\D(u)\le qK_1\|\nabla u\|_{L^2}^2\,\|u\|_{L^2}^{2(q-1)}.
\]
As $\|\nabla u\|_{L^2}>0$, this gives $\|u\|_{L^2}^2\ge\mu_q:=(qK_1)^{-\frac1{q-1}}$.
\end{proof}

We now state our main result concerning the set $\Mn$ for \eqref{eq:weighted}.

\begin{theorem}\label{thm:weighted}
Assume (W) and let $q\in(2,\frac{N+\alpha}{N-2})$. Then, for every $\lambda>0$, every minimizing sequence for $\Jn(\lambda)$ is relatively compact in $X$, and NAGS for
$\lambda$ exist. Moreover, in the range $q\le p_c$, the following holds:
\begin{enumerate}[(1)]
\item if $q<p_c(d)$, then $\Mn=(0,+\infty)$: for every $\mu>0$, there exist $\lambda>0$ and a sign-changing solution of \eqref{eq:weighted} with mass
$\mu$ which is a NAGS for $\lambda$;
\item if $p_c(d)\le q<p_c$, then there exists $\mu_*$ with
\begin{equation*}
    0<\mu_q\le\mu_*\le2\inf_{\lambda>0}\frac{\Jn(\lambda)-\Jn(0)}\lambda<+\infty,
\end{equation*}
where $\mu_q$ is given by Proposition \ref{prop:nosmall} and $\Jn(0)=0$ if $q<q_d^*$, such that $(\mu_*,+\infty)\subset\Mn\subset[\mu_*,+\infty)$. If, in addition, $p_c(d)<q<q_d^*$, then
$\Mn=[\mu_*,+\infty)$;
\item if $q=p_c$, then $\emptyset\ne\Mn\subset[\mu_q,+\infty)$.
\end{enumerate}
Moreover, if $p_c(d)\le q\le p_c$, then \eqref{eq:weighted} has no nontrivial weak solution, of any sign, with $\lambda\ge0$ and mass smaller than $\mu_q$.
\end{theorem}

\begin{proof}
The first assertion is Theorem \ref{thm:existence}-(1), since (f5) holds.

(1) As $q<p_c(d)$, (G1) holds with $q_0=q$ and the exponent $d$ of (W), and (G2) holds with $r=q<p_c$. Hence, Theorem \ref{thm:final}-(1) gives
$\Mn=(0,+\infty)$. 

(2) As $q<p_c$, (G2) holds with $r=q$, and Theorem \ref{thm:final}-(2), together with Theorem \ref{thm:Ainf}, provides
$\mu_*\le2\inf_{\lambda>0}(\Jn(\lambda)-\Jn(0))/\lambda$ such that $(\mu_*,+\infty)\subset\Mn\subset[\mu_*,+\infty)$. By Proposition \ref{prop:nosmall}, $\Mn\subset[\mu_q,+\infty)$ and, as $(\mu_*,+\infty)\subset\Mn$, $\mu_*\ge\mu_q$. If $q<q_d^*$, then $\Jn(0)=0$ by Proposition \ref{prop:weightlevel}.

Assume now that $p_c(d)<q<q_d^*$. Since $(\mu_*,+\infty)\subset\Mn$, there are $\lambda_n>0$ and NAGS $u_n$ for $\lambda_n$ such that $\|u_n\|_{L^2}^2\to\mu_*$. As
$\vartheta_{q,d}<1<\vartheta_q$, Proposition \ref{prop:weightmass} shows that the masses of NAGS for $\lambda$ tend to $+\infty$ as $\lambda\to0^+$ and as $\lambda\to+\infty$. Hence, up to a
subsequence, $\lambda_n\to\lambda>0$ and, since (f7) holds by Lemma \ref{lem:F7}, Proposition \ref{prop:closed} gives $\mu_*\in\Mn$.

(3) NAGS exist, and $\Mn\subset[\mu_q,+\infty)$ by Proposition \ref{prop:nosmall}.

The last assertion is Proposition \ref{prop:nosmall}.
\end{proof}

\begin{remark}\label{rem:weighted}
\begin{enumerate}[(1)]
\item \emph{Role of the decay.} Theorem \ref{thm:weighted} shows that, in the range $q\le p_c$, the exponent $p_c(d)$ is a sharp threshold for small masses. If $q<p_c(d)$, every
mass is reached by NAGS. If $p_c(d)\le q<p_c$, there is a gap $(0,\mu_*)$ in the set of masses, which is due to the decay of the weight: for $a\equiv1$ and the same values of $q$,
every mass is reached by NAGS, by Theorem \ref{thm:aut}. For instance, if $N=3$ and $\alpha=2$, then $p_c=\frac73$ and
$p_c(d)=\frac{7-2d}3$, so that the first case occurs if and only if $d<\frac12$.
\item \emph{The endpoint $\mu_*$.} If $p_c(d)<q<p_c$ and $N\le3$, the condition $q<q_d^*$ always holds, so that $\mu_*$ is the smallest mass of a NAGS.
\item \emph{The range $q\ge p_c$.} If $p_c\le q<q_d^*$, neither $(A_0^{\mathrm{nod}})$ nor $(A_\infty^{\mathrm{nod}})$ holds, by \eqref{eq:weightlevel}, so that Theorems \ref{thm:A0} and \ref{thm:Ainf} do not
apply. If $q>p_c$, small masses are reached again: by \eqref{eq:F8} and Proposition \ref{prop:upper}-(2), the masses of NAGS for $\lambda$ tend to $0$ as $\lambda\to+\infty$.
\item \emph{Related results.} In the local case, the existence of solutions of small mass under a condition relating the exponent and the decay of the weight goes back to Stuart
\cite{Stu82}, see \cite[Remark 3.8]{DGJO}. We do not consider solutions with $\lambda<0$, which are not excluded by Theorem \ref{thm:weighted}.
\end{enumerate}
\end{remark}

In Theorem \ref{thm:weighted}, small masses are lost because of the decay of the weight. The same phenomenon occurs for autonomous nonlinearities, when the
exponents of the positive and of the negative parts lie on both sides of $p_c$.

\begin{proposition}\label{prop:asym}
Let $2<p<p_c<q<\frac{N+\alpha}{N-2}$ and $F(s)=\frac1p(s^+)^p+\frac1q|s^-|^q$. Then, $0<\vartheta_q<1<\vartheta_p$ and there exist $0<c\le C$ such that, for every $\lambda>0$,
\begin{equation}\label{eq:asymlevel}
c\max\{\lambda^{\vartheta_q},\lambda^{\vartheta_p}\}\le\Jn(\lambda)\le C\max\{\lambda^{\vartheta_q},\lambda^{\vartheta_p}\},
\end{equation}
and every NAGS $u$ for $\lambda$ satisfies
\begin{equation}\label{eq:asymmass}
c\max\{\lambda^{\vartheta_q-1},\lambda^{\vartheta_p-1}\}\le\|u\|_{L^2}^2\le C\max\{\lambda^{\vartheta_q-1},\lambda^{\vartheta_p-1}\}.
\end{equation}
Moreover, there exists $\mu_*>0$ such that $\Mn=[\mu_*,+\infty)$. If $N\ge2$, the same holds for radial NAGS, with $\Jn_r$ and $\Mn_r$ in place of $\Jn$ and $\Mn$, and with a possibly different number $\mu_*$.
\end{proposition}

\begin{proof}
By Remark \ref{rem:aut}-(2), (f1)--(f4) hold. In what follows, $c$ and $C$ denote positive constants, independent of $\lambda$ and $u$, which may change from line to line.
Since $\vartheta_q<\vartheta_p$, the maximum in \eqref{eq:asymlevel} is $\lambda^{\vartheta_q}$ if $\lambda\le1$, and $\lambda^{\vartheta_p}$ if $\lambda\ge1$.

\emph{Step 1: the level.} We have $F(s)\ge\frac1q|s|^q$ for $|s|\le1$ and $F(s)\ge\frac1q|s|^p$ for $|s|\ge1$. Hence, the upper bound in \eqref{eq:asymlevel} follows from Proposition \ref{prop:upper}-(1), with $d=0$
and $q_0=q$, and from Proposition \ref{prop:upper}-(2), with $q_\infty=p$ and $x_0=0$. For the lower bound, let $(r,w)\in\{(p,u^+),(q,u^-)\}$, where $u\in\Nn_\lambda$. Then, $F(w)=\frac1r|w|^r$ and, by \eqref{eq:HLS} and \eqref{eq:scaleSob},
\begin{equation}\label{eq:asymD}
\D(w)\le C\lambda^{-\vartheta_r(r-1)}\|w\|_\lambda^{2r}.
\end{equation}
Let $\sigma^2:=\eps\lambda^{\vartheta_r}$, with $\eps>0$. By Proposition \ref{prop:fiber}-(4), applied with one of the numbers $t$, $s$ equal to $0$ and the other one equal to $\sigma/\|w\|_\lambda$, and by \eqref{eq:asymD},
\[
J_\lambda(u)\ge J_\lambda\Big(\frac{\sigma w}{\|w\|_\lambda}\Big)\ge\frac{\sigma^2}2\Big(1-C\big(\sigma^2\lambda^{-\vartheta_r}\big)^{r-1}\Big)=\frac{\eps\lambda^{\vartheta_r}}2\big(1-C\eps^{r-1}\big).
\]
Taking $\eps$ small enough, and then the infimum over $u\in\Nn_\lambda$, we obtain the lower bound in \eqref{eq:asymlevel}.

\emph{Step 2: the masses.} Let $u$ be a NAGS for $\lambda$. The upper bound in \eqref{eq:asymmass} follows from \eqref{eq:F8} and \eqref{eq:asymlevel}. For the lower bound, let $(r,w):=(q,u^-)$ if $\lambda\le1$, and
$(r,w):=(p,u^+)$ if $\lambda\ge1$. Set $E:=\lambda^{\vartheta_r}$, $A:=\|w\|_\lambda^2$ and $m:=\|w\|_{L^2}^2$. By \eqref{eq:F8}, \eqref{eq:asymlevel} and Lemma \ref{lem:F6}-(5), $A\le\|u\|_\lambda^2\le CE$ and $\D(u)\le\G(u)=\|u\|_\lambda^2\le CE$. Since $f(w)w=rF(w)$
and $u\in\Nn_\lambda$, Lemma \ref{lem:riesz}-(1) gives
\begin{equation*}
A=B\big(F(u),f(w)w\big)=rB\big(F(u),F(w)\big)\le r\D(u)^{1/2}\D(w)^{1/2},
\end{equation*}
so that $A^2\le CE\,\D(w)$. By \eqref{eq:asymD}, $\D(w)\le CE^{1-r}A^r$. Hence, $A^2\le CE^{2-r}A^r$ and, as $r>2$, $A\ge cE$. Moreover, \eqref{eq:SW1}, with $d=0$, $a\equiv1$ and $r$ in place of $q$, gives
$\D(w)\le CA^{\frac k2}m^{\vartheta_r(r-1)}$, with $k:=N(r-p_c)+2$. As $cE\le A\le CE$, the inequality $A^2\le CE\,\D(w)$ yields
\[
m^{\vartheta_r(r-1)}\ge cE^{-1}A^{2-\frac k2}\ge cE^{1-\frac k2}=c\lambda^{-\vartheta_r\frac{N(r-p_c)}2}.
\]
Since $\vartheta_r>0$ and $\vartheta_r-1=-\frac{N(r-p_c)}{2(r-1)}$, we obtain $\|u\|_{L^2}^2\ge m\ge c\lambda^{\vartheta_r-1}$, which is the lower bound in \eqref{eq:asymmass}.

\emph{Step 3: conclusion.} By \eqref{eq:asymlevel}, $\Jn(\lambda)/\lambda\ge c\lambda^{\vartheta_p-1}\to+\infty$ as $\lambda\to+\infty$, that is, $(A_\infty^{\mathrm{nod}})$ holds. By Theorem \ref{thm:existence}-(3),
(H1$^{\mathrm{nod}}$) holds, and Theorem \ref{thm:Ainf} provides $\mu_*\ge0$ such that $(\mu_*,+\infty)\subset\Mn\subset[\mu_*,+\infty)$. Let $u_n$ be a NAGS for $\lambda_n$ with $\|u_n\|_{L^2}^2\to\mu_*$. As
$\vartheta_q<1<\vartheta_p$, \eqref{eq:asymmass} prevents $\lambda_n\to0^+$ and $\lambda_n\to+\infty$ along a subsequence. Hence, up to a subsequence, $\lambda_n\to\lambda>0$, and Proposition \ref{prop:closed}-(3) gives
$\mu_*\in\Mn$. In particular, $\mu_*>0$. If $N\ge2$, the same proof applies in $X_r$, with Theorem \ref{thm:existence}-(2) and Proposition \ref{prop:closed}-(2), since (f7) holds in $X_r$ by Lemma \ref{lem:F7}-(2).
\end{proof}

\begin{remark}\label{rem:asym}
The gap in Proposition \ref{prop:asym} is specific to NAGS. Indeed, let $U\ge0$ be given by Lemma \ref{lem:onesign} for $\lambda=1$. As $F(s)=\frac1ps^p$ for $s\ge0$ and $p\ne p_c$, the scaling recalled in Section
\ref{sec:intro} shows that \eqref{eq:ELaut} has nonnegative solutions of every mass. Similarly, as $q\ne p_c$, it has nonpositive solutions of every mass.
\end{remark}

\subsection{Choquard equations with competing powers}\label{subsec:competing}
Let $N\ge2$ and $\alpha\in(N-2,N)$, so that $2<p_c<\frac{N+\alpha}{N-2}$. We fix exponents
\[
2<q_1<p_c<q_2<\frac{N+\alpha}{N-2},
\]
radial weights $a_1,a_2\in L^\infty(\R^N)$, that is, $a_i(Ax)=a_i(x)$ for all $A\in O(N)$ and a.e.\ $x\in\R^N$, such that $c_a\le a_i\le C_a$ a.e.\ for
some $0<c_a\le C_a$, and a parameter $\kappa>0$. We consider
\begin{equation}\label{eq:competing}
-\Delta u+\lambda u=\big(I_\alpha*F_\kappa(x,u)\big)\big(a_1(x)|u|^{q_1-2}u+\kappa a_2(x)|u|^{q_2-2}u\big)\qquad\text{in }\R^N,
\end{equation}
where
\[
F_\kappa(x,s):=a_1(x)\frac{|s|^{q_1}}{q_1}+\kappa a_2(x)\frac{|s|^{q_2}}{q_2}.
\]
For $a_1\equiv a_2\equiv1$, \eqref{eq:competing} is the Choquard counterpart of the nonlinear Schr\"odinger equation with combined nonlinearities
studied by Soave \cite{So}. We denote by $\Jn_{r,\kappa}$ the radial nodal action ground state level of \eqref{eq:competing} and by $\Mn_r(\kappa)$ the
set of masses of its radial NAGS. Our goal is to describe the dependence of $\Mn_r(\kappa)$ on $\kappa$.

The function $f_\kappa:=\partial_sF_\kappa$ satisfies (f1)--(f4), \eqref{eq:AR} with $\rho=q_1$ (Remark \ref{rem:aut}-(2)), and (f6). Moreover, (G1) holds with $d=0$
and $q_0=q_1$, since $F_\kappa(x,s)\ge c_a\frac{|s|^{q_1}}{q_1}$, and (G3) holds with $x_0=0$, $q_\infty=q_2$ and any $r_0,T>0$, since
$F_\kappa(x,s)\ge\kappa c_a\frac{|s|^{q_2}}{q_2}$. Hence Theorem \ref{thm:final}-(4), in case (b), shows that, for every $\kappa>0$,
\begin{equation}\label{eq:competingTheta}
\Mn_r(\kappa)=(0,\mu^*(\kappa)],\qquad2\Theta(\kappa)\le\mu^*(\kappa)\le\frac{2q_1}{q_1-1}\Theta(\kappa),
\end{equation}
where
\[
\Theta(\kappa):=\sup_{\lambda>0}\frac{\Jn_{r,\kappa}(\lambda)}\lambda\in(0,+\infty).
\]
We set $\vartheta_i:=\vartheta_{q_i}$, $i\in\{1,2\}$, so that $\vartheta_2<1<\vartheta_1$, and
\[
\gamma:=\frac{2N(p_c-q_1)}{(2+\alpha)(q_2-q_1)}>0.
\]
For $q\in(2,\frac{N+\alpha}{N-2})$, we denote by $A_q>0$ the value at $\lambda=1$ of the radial nodal level associated with $F(s)=\frac{|s|^q}q$.

\begin{lemma}\label{lem:purecoef}
Let $q\in(2,\frac{N+\alpha}{N-2})$ and $b>0$. The radial nodal level associated with $F(s)=b\frac{|s|^q}q$ is $\lambda\mapsto b^{-\frac2{q-1}}A_q\lambda^{\vartheta_q}$.
\end{lemma}

\begin{proof}
Let $\beta:=\frac{2+\alpha}{4(q-1)}$ and, for $v\in X$, $(Tv)(x):=b^{-\frac1{q-1}}\lambda^\beta v(\sqrt\lambda x)$. The map $T$ is a linear bijection of $X$ which
preserves $X_r$, and $(Tv)^\pm=T(v^\pm)$, so that $(Tv)^\pm\ne0$ if and only if $v^\pm\ne0$. We denote by $\D^{(b)}$, $\G^{(b)\pm}$ and $J^{(b)}_\lambda$ the
functionals associated with $b\frac{|s|^q}q$, and set $c:=b^{-\frac2{q-1}}\lambda^{\vartheta_q}$.

By a change of variables, $\|Tv^\pm\|_\lambda^2=b^{-\frac2{q-1}}\lambda^{2\beta+1-\frac N2}\|v^\pm\|_1^2$, and
\[
2\beta+1-\frac N2=\frac{2+\alpha+(2-N)(q-1)}{2(q-1)}=\vartheta_q,\quad\text{so that}\quad\|Tv^\pm\|_\lambda^2=c\|v^\pm\|_1^2 .
\]
As $2\beta(q-1)=1+\frac\alpha2$, we have $2\beta q-\frac{N+\alpha}2=2\beta+1-\frac N2=\vartheta_q$. Since $I_\alpha(z/\sqrt\lambda)=\lambda^{\frac{N-\alpha}2}I_\alpha(z)$, the bilinearity of $B$
yields $\D^{(b)}(Tv)=c\,\D^{(1)}(v)$ and $\G^{(b)\pm}(Tv)=c\,\G^{(1)\pm}(v)$. Moreover, by \eqref{eq:X2}, we have $\|Tv\|_\lambda^2=\|Tv^+\|_\lambda^2+\|Tv^-\|_\lambda^2$. Combining this, we obtain
\[
J^{(b)}_\lambda(Tv)=c\,J^{(1)}_1(v)\quad\text{and}\quad(J^{(b)}_\lambda)'(Tv)[(Tv)^\pm]=\|Tv^\pm\|_\lambda^2-\G^{(b)\pm}(Tv)=c\,(J^{(1)}_1)'(v)[v^\pm].
\]
Hence $T$ maps the radial nodal Nehari set associated with $\frac{|s|^q}q$ at frequency $1$ onto the radial nodal Nehari set associated with
$b\frac{|s|^q}q$ at frequency $\lambda$, and multiplies the action by $c$. Taking the infimum, the radial nodal level associated with $b\frac{|s|^q}q$ at
frequency $\lambda$ is $c\,A_q=b^{-\frac2{q-1}}A_q\lambda^{\vartheta_q}$.
\end{proof}

\begin{lemma}\label{lem:competingbounds}
There exists $c>0$, depending only on $N$, $\alpha$, $q_1$, $q_2$ and $C_a$, such that, for all $\kappa>0$ and $\lambda>0$,
\begin{equation}\label{eq:competingbounds}
c\min\big\{\lambda^{\vartheta_1},\kappa^{-\frac2{q_2-1}}\lambda^{\vartheta_2}\big\}\le\Jn_{r,\kappa}(\lambda)\le\min\big\{c_a^{-\frac2{q_1-1}}A_{q_1}\lambda^{\vartheta_1},
(\kappa c_a)^{-\frac2{q_2-1}}A_{q_2}\lambda^{\vartheta_2}\big\}.
\end{equation}
\end{lemma}

\begin{proof}
\emph{Upper bound.} Since $F_\kappa(x,s)\ge c_a\frac{|s|^{q_1}}{q_1}$ and $F_\kappa(x,s)\ge\kappa c_a\frac{|s|^{q_2}}{q_2}$, Lemma \ref{lem:comparison} and
Lemma \ref{lem:purecoef} give the upper bound.

\emph{Lower bound.} Let $\D_\kappa$ be the functional $\D$ associated with $F_\kappa$. Since $\Q$ is convex and $2$-homogeneous (Lemma
\ref{lem:riesz}-(2)), $\Q(g+h)=4\Q(\frac{g+h}2)\le2\Q(g)+2\Q(h)$. Hence, by \eqref{eq:HLS} and \eqref{eq:scaleSob}, there exists $K>0$, depending only on $N$,
$\alpha$, $q_1$, $q_2$ and $C_a$, such that, for all $u\in X$ and $\lambda>0$,
\[
\D_\kappa(u)\le2\Q\Big(a_1\frac{|u|^{q_1}}{q_1}\Big)+2\kappa^2\Q\Big(a_2\frac{|u|^{q_2}}{q_2}\Big)\le K\Big(\lambda^{-\vartheta_1(q_1-1)}\|u\|_\lambda^{2q_1}
+\kappa^2\lambda^{-\vartheta_2(q_2-1)}\|u\|_\lambda^{2q_2}\Big).
\]
Let $\lambda>0$, $u\in\Nn_\lambda$ and $\sigma>0$. By Proposition \ref{prop:fiber}-(4), applied with $t=s=\sigma/\|u\|_\lambda$,
\[
J_\lambda(u)\ge J_\lambda\Big(\frac{\sigma u}{\|u\|_\lambda}\Big)\ge\frac{\sigma^2}2\Big(1-K\big(\sigma^2\lambda^{-\vartheta_1}\big)^{q_1-1}
-K\kappa^2\big(\sigma^2\lambda^{-\vartheta_2}\big)^{q_2-1}\Big).
\]
We choose $\sigma^2:=\eps\min\{\lambda^{\vartheta_1},\kappa^{-\frac2{q_2-1}}\lambda^{\vartheta_2}\}$, with $\eps>0$ such that $K(\eps^{q_1-1}+\eps^{q_2-1})\le\frac12$.
Then $(\sigma^2\lambda^{-\vartheta_1})^{q_1-1}\le\eps^{q_1-1}$ and $\kappa^2(\sigma^2\lambda^{-\vartheta_2})^{q_2-1}\le\eps^{q_2-1}$, so that $J_\lambda(u)\ge\frac{\sigma^2}4$. Taking
the infimum over $u\in\Nn_\lambda$, and recalling that $\Jn_{r,\kappa}$ is not smaller than the nodal level in $X$, we obtain the lower bound with
$c=\frac\eps4$.
\end{proof}

We now state our main result concerning the sets $\Mn_r(\kappa)$.

\begin{theorem}\label{thm:competing}
Under the assumptions and with the notation of this subsection, the following holds.
\begin{enumerate}[(1)]
\item For every $\kappa>0$, $\Mn_r(\kappa)=(0,\mu^*(\kappa)]$, and there exist $0<m_1\le m_2$, depending only on $N$, $\alpha$, $q_1$, $q_2$, $c_a$
and $C_a$, such that
\[
m_1\kappa^{-\gamma}\le\mu^*(\kappa)\le m_2\kappa^{-\gamma}\qquad\text{for every }\kappa>0.
\]
\item If $a_1\equiv a_2\equiv1$, let $\Mn(\kappa)$ be the set of masses of the NAGS of \eqref{eq:competing}. Then, for every $\kappa>0$,
\[
\Mn(\kappa)=\kappa^{-\gamma}\Mn(1)=(0,\kappa^{-\gamma}\bar\mu]\qquad\text{and}\qquad\Mn_r(\kappa)=\kappa^{-\gamma}\Mn_r(1)=(0,\kappa^{-\gamma}\mu^*(1)],
\]
where $\bar\mu:=\max\Mn(1)\in(0,+\infty)$. Consequently, for $\mu>0$, \eqref{eq:competing} has a NAGS (resp.\ a radial NAGS) with mass $\mu$, for some
$\lambda>0$, if and only if $\kappa\le(\bar\mu/\mu)^{1/\gamma}$ (resp.\ $\kappa\le(\mu^*(1)/\mu)^{1/\gamma}$). Moreover,
\[
2\Theta(1) \leq \mu^*(1) \le\frac{2q_1}{q_1-1}A_{q_1}^{\frac{1-\vartheta_2}{\vartheta_1-\vartheta_2}}A_{q_2}^{\frac{\vartheta_1-1}{\vartheta_1-\vartheta_2}}.
\]
\end{enumerate}
\end{theorem}

\begin{proof}
(1) By \eqref{eq:competingTheta}, it suffices to prove that $\Theta(\kappa)$ is bounded from above and from below by positive constants times
$\kappa^{-\gamma}$. Let $e_1:=\vartheta_1-1>0$ and $e_2:=1-\vartheta_2>0$. For $P,R>0$, the function $\lambda\mapsto P\lambda^{e_1}$ is increasing, and the function
$\lambda\mapsto R\lambda^{-e_2}$ is decreasing. Hence,
\begin{equation}\label{eq:supmin}
\sup_{\lambda>0}\min\big\{P\lambda^{e_1},R\lambda^{-e_2}\big\}=P^{\frac{e_2}{e_1+e_2}}R^{\frac{e_1}{e_1+e_2}}.
\end{equation}
Dividing \eqref{eq:competingbounds} by $\lambda$ and applying \eqref{eq:supmin}, we obtain that $\Theta(\kappa)$ lies between two positive constants, depending only
on $N$, $\alpha$, $q_1$, $q_2$, $c_a$ and $C_a$, times $\kappa^{-\frac{2e_1}{(q_2-1)(e_1+e_2)}}$. Since $e_1=\frac{N(p_c-q_1)}{2(q_1-1)}$ and
$e_2=\frac{N(q_2-p_c)}{2(q_2-1)}$, and since, by expanding, $(p_c-q_1)(q_2-1)+(q_2-p_c)(q_1-1)=(p_c-1)(q_2-q_1)$, we have
\[
\frac{2e_1}{(q_2-1)(e_1+e_2)}=\frac{2(p_c-q_1)}{(p_c-q_1)(q_2-1)+(q_2-p_c)(q_1-1)}=\frac{2N(p_c-q_1)}{(2+\alpha)(q_2-q_1)}=\gamma.
\]

(2) Let $a_1\equiv a_2\equiv1$, and denote by $J^\kappa_\lambda$ the action functional of \eqref{eq:competing}. Let $\beta_1:=\frac{2+\alpha}{4(q_1-1)}$ and,
for $\lambda>0$, $(T_\lambda v)(x):=\lambda^{\beta_1}v(\sqrt\lambda x)$ and $\kappa_\lambda:=\kappa\lambda^{\beta_1(q_2-q_1)}$. As in the proof of Lemma \ref{lem:purecoef},
$(T_\lambda v)^\pm=T_\lambda(v^\pm)$, $\|T_\lambda v\|_\lambda^2=\lambda^{\vartheta_1}\|v\|_1^2$, $\|T_\lambda v\|_{L^2}^2=\lambda^{\vartheta_1-1}\|v\|_{L^2}^2$. Since $2\beta_1q_1-\frac{N+\alpha}2=\vartheta_1$, we obtain $J^\kappa_\lambda(T_\lambda v)=\lambda^{\vartheta_1}J^{\kappa_\lambda}_1(v)$ and
$(J^\kappa_\lambda)'(T_\lambda v)[(T_\lambda v)^\pm]=\lambda^{\vartheta_1}(J^{\kappa_\lambda}_1)'(v)[v^\pm]$. Hence, $T_\lambda$ maps the radial nodal Nehari set of \eqref{eq:competing}
with parameter $\kappa_\lambda$ at frequency $1$ onto the one with parameter $\kappa$ at frequency $\lambda$, and radial NAGS onto radial NAGS. Denoting by
$\Qn_r(\kappa;\lambda)$ the set of masses of radial NAGS of \eqref{eq:competing} for $\lambda$, we get $\Qn_r(\kappa;\lambda)=\lambda^{\vartheta_1-1}\Qn_r(\kappa_\lambda;1)$. As
$\lambda\mapsto\kappa_\lambda$ is a bijection of $(0,+\infty)$ and $\frac{\vartheta_1-1}{\beta_1(q_2-q_1)}=\gamma$, we have $\lambda^{\vartheta_1-1}=(\kappa_\lambda/\kappa)^\gamma$, and
\[
\Mn_r(\kappa)=\bigcup_{\lambda>0}\Qn_r(\kappa;\lambda)=\kappa^{-\gamma}\bigcup_{\kappa'>0}\kappa'^{\,\gamma}\,\Qn_r(\kappa';1).
\]
The last union does not depend on $\kappa$. Taking $\kappa=1$, it is equal to $\Mn_r(1)$, and therefore $\Mn_r(\kappa)=\kappa^{-\gamma}\Mn_r(1)$. By (1), this gives
$\mu^*(\kappa)=\kappa^{-\gamma}\mu^*(1)$, and $\mu\in\Mn_r(\kappa)$ if and only if $\mu\le\kappa^{-\gamma}\mu^*(1)$. The same argument in $X$, with NAGS in place of radial
NAGS, gives $\Mn(\kappa)=\kappa^{-\gamma}\Mn(1)$, and, by Theorem \ref{thm:aut}, $\Mn(1)=(0,\bar\mu]$ with $\bar\mu\in(0,+\infty)$. Finally, the lower bound on $\mu^*(1)$ is
\eqref{eq:competingTheta}, and the upper bound follows from \eqref{eq:competingTheta}, from the upper bound in \eqref{eq:competingbounds} with $c_a=\kappa=1$, and from
\eqref{eq:supmin}.
\end{proof}

\begin{remark}\label{rem:competing}
Theorem \ref{thm:competing} is a nodal and nonlocal counterpart of the results of Soave \cite{So}, where normalized solutions are obtained under a smallness
condition involving the mass and the coefficient of the supercritical term. Here, for constant coefficients, this condition is sharp, both among NAGS and among radial NAGS, and
the endpoints are reached, by Proposition \ref{prop:endpoint}. For nonconstant weights, the scaling invariance is lost and is replaced by the
comparison principle of Lemma \ref{lem:comparison}. 
\end{remark}

\section*{Acknowledgments}
This work has been carried out in the framework of the Project NQG (ANR-23-CE40-0005-01), funded by the French National Research Agency (ANR).
T. Oitaben Santos thanks the ANR for its support.

\section*{Declaration on the use of AI}

The mathematical ideas, the overall proof strategies, and the selection of the material presented are due to the author. The AI assistant Claude (Anthropic; models Claude Opus 5.5 and Claude Fable 5.1) was extensively used to implement these strategies—developing the technical details of the proofs—and to draft the bulk of the manuscript.  The author takes full responsibility for the content of this manuscript.

\bibliographystyle{amsplain}
\bibliography{References_choquard_nodal}

\end{document}